\documentclass[11pt, a4paper, final]{article}
\usepackage[utf8]{inputenc}
\usepackage[T1]{fontenc}
\usepackage{mathtools}
\usepackage{amsthm}
\usepackage[linesnumbered,ruled,vlined]{algorithm2e}
\usepackage{algorithmic}
\RestyleAlgo{ruled}
\SetKwInput{KwInput}{Input}
\SetKwInput{KwOutput}{Output}
\usepackage{amssymb}
\usepackage{dsfont}
\usepackage{bbm}
\usepackage{enumitem}
\usepackage{parskip}
\usepackage{caption}
\usepackage{bm}
\usepackage{subcaption}
\usepackage{siunitx}
\usepackage{epsfig}
\usepackage[colorlinks, citecolor=hanblue,linkcolor=mordantred19,urlcolor=darkgreen]{hyperref}
\usepackage{authblk}
\mathtoolsset{showonlyrefs}

\usepackage{stackengine}
\mathtoolsset{showonlyrefs}
\usepackage{todonotes}
\usepackage{xcolor}
\usepackage[a4paper, margin=2.5cm]{geometry}
\usepackage{comment}
\usepackage{bbm}
\usepackage{mathrsfs}
\usepackage{float}
\usepackage{tikz, pgfplots}
\usetikzlibrary{decorations.pathreplacing,calligraphy}
\pgfplotsset{compat=1.18}
\usepackage[export]{adjustbox}
\DeclareMathOperator*{\argmax}{arg\,max}
\DeclareMathOperator*{\argmin}{arg\,min}
\usepackage{multirow}
\usepackage{setspace}

\newcommand{\mres}{\mathbin{\vrule height 1.4ex depth 0pt width
0.13ex\vrule height 0.13ex depth 0pt width 1.0ex}}

\usepackage{color}
\definecolor{hanblue}{rgb}{0.27, 0.42, 0.81}
\definecolor{mordantred19}{rgb}{0.68, 0.05, 0.0}
\definecolor{darkgreen}{rgb}{0.0, 0.38, 0.12}
\definecolor{red}{rgb}{0.8, 0.0, 0.0}
\definecolor{green}{rgb}{0.0, 0.5, 0.0}

\newcommand{\B}{\mathcal{B}}

\newcommand{\weakstar}{\stackrel{*}{\rightharpoonup}}

\newcommand{\st}{%
  \ifx\left\undefined 
    \;|\;
  \else
    \;\middle|\;
  \fi
}

\newcommand{\e}{\varepsilon}

\DeclareTextSymbol{\PolishL}{T1}{138}
\DeclarePairedDelimiter{\mnorm}  {\lVert}{\rVert_{\mathcal{M}}}
\DeclarePairedDelimiter{\cnorm}  {\lVert}{\rVert_{\mathcal{C}}}

\DeclareMathOperator{\sign}{sign}

\DeclareMathOperator{\supp}{supp}

\DeclarePairedDelimiter{\seq}()

\newcommand{\R}{\mathbb{R}}
\newcommand{\A}{\mathcal{A}}

\newcommand{\C}{\mathcal{C}}
\newcommand{\Ncal}{\mathcal{N}}
\newcommand{\Zcal}{\mathcal{Z}}
\newcommand{\E}{\mathcal{E}}
\newcommand{\D}{\mathcal{D}}
\newcommand{\J}{\mathcal{J}}
\newcommand{\I}{\mathcal{I}}

\newcommand{\Olandau}{\mathcal{O}}
\newcommand{\N}{\mathbb{N}}
\newcommand{\Pprob}{\mathbb{P}}
\newcommand{\Eprob}{\mathbb{E}}
\newcommand{\Pcal}{\mathcal{P}}
\renewcommand{\L}{\mathcal{L}}
\newcommand{\cC}{\mathcal{C}}

\renewcommand{\S}{\mathcal{S}}
\newcommand{\T}{\mathcal{T}}
\newcommand{\V}{\mathcal{V}}
\newcommand{\F}{\mathcal{F}}
\renewcommand{\H}{\mathcal{H}}

\newcommand{\dd}{\, \mathrm{d}}
\newcommand{\W}{\mathcal{W}}

\newcommand{\Mm}{\mathcal{M}(\mathcal{D})}
\newcommand{\M}[1]{\mathcal{M}(#1)}
\newcommand{\set}[1]{\left\{#1\right\}}
\newcommand{\norm}[1]{\left\Vert#1\right\Vert}

\DeclarePairedDelimiterX\dual[2]{\langle}{\rangle}{#1,#2}

\newcommand\restr[2]{{
  \left.\kern-\nulldelimiterspace 
  #1 
  \vphantom{\big|} 
  \right|_{#2} 
  }}

\numberwithin{equation}{section}

\theoremstyle{plain}

\newtheorem{theorem}{Theorem}[section]

\newtheorem{lemma}[theorem]{Lemma}
\newtheorem{proposition}[theorem]{Proposition}

\newtheorem{assumption}{Assumption}

\newtheorem{remark}[theorem]{Remark}

\theoremstyle{definition}

\definecolor{hanblue}{rgb}{0.27, 0.42, 0.81}

\usepackage{scalerel}

\title{Sparse minimization over continuous dictionaries via randomized point insertion}
\author[1]{Arsen Hnatiuk}
\author[2]{Daniel Walter}

\affil[1]{Institut für Mathematik, Humboldt-Universität zu Berlin\\
\texttt{arsen.hnatiuk@hu-berlin.de}}

\affil[2]{Institut für Numerische Mathematik, Johannes Kepler Universität Linz\\
\texttt{daniel.walter@jku.at}}

\begin{document}
\maketitle
\pagestyle{myheadings}

\begin{abstract}
Solutions to sparse minimization problems over Radon measures on a continuous parameter space can be approximated via greedy point insertion algorithms. These rely on iterates represented by finite linear combinations of Dirac-Deltas, as well as alternating between local refinement of coefficient/position pairs and adding new atoms via maximizing an associated dual certificate over the parameter space. Naturally, the latter represents a computational bottleneck and often necessitates heuristics in practice. In this paper, we replace this point insertion with a lazy, random sampling oracle that approximates the global maximum up to an error at a given probability. Similar to their deterministic counterparts, the resulting randomized methods are interpreted as accelerated, lazy conditional gradient methods for which we establish global, sublinear rates of convergence in expectation. Using these, we further show that accelerated variants retain their asymptotic, faster rates of convergence with high probability. Two explicit constructions of sampling oracles are presented, and we compare the randomized as well as deterministic algorithms on a signal reconstruction task and Gaussian mixture models. 
\end{abstract}


\section{Introduction} \label{sec:intorduction}
Inverse problems concern the recovery of unknown quantities from indirect, scarce, and potentially noisy observations. To counteract the resulting ill-posedness, one typically assumes additional a priori structure on the unknown, such as sparsity, i.e., its representation as a finite linear combination of simple atoms. In many cases, the latter are taken from a continuous dictionary which is indexed by a lower-dimensional parameter space $\D$. Assuming that the observation operator acts linearly on sums of atoms, the original inverse problem can thus be recast as the identification of a sparse Radon measure
\begin{equation}
    u^\dagger=\sum^{N^\dagger}_{j=1} \lambda^\dagger_j \delta_{x^\dagger_j} \quad \text{with}~~ x^\dagger_j \in \D,~~\lambda^\dagger_j \in \R
\end{equation}
whose support points $x^\dagger_j$ correspond to elements in the dictionary, while the $\lambda^\dagger_j$ encode the weights of the linear combination. We refer, e.g., to \cite{PieperKonstantin2021Lcoa,wachsmuth2024nogapsecondorderconditionsminimization,Huynh,Trautmann02062024} and the references contained therein for applications.

Given a convex fidelity functional $F$ as well as a regularization parameter $\alpha>0$, we obtain a reconstruction of $u^\dagger$ by solving   
\begin{equation}
    \tag{$\mathfrak{P}$}
    \label{eq: problem setting}
    \min_{u\in\Mm}J(u)= \left \lbrack F(Ku)+\alpha\mnorm{u} \right \rbrack,
\end{equation}
where we minimize over the linear space of Radon measures on $\D$ instead of finite linear combinations of Dirac-Delta functionals of unknown length. Here, the forward operator
\begin{equation*}
    K \colon \Mm \to Y,\quad u\mapsto\int_\D\kappa(x)u(dx)
\end{equation*}
describes the measurements obtained from $u$ through a given continuous kernel $\kappa \in \mathcal{C}(\D,Y)$. Moreover, the use of the Radon norm $\mnorm{\cdot}$ as a variational regularizer favours sparse minimizers, hence resulting in a nonsmooth but convex infinite-dimensional minimization problem.

The present paper revisits greedy methods for \eqref{eq: problem setting}, which generate a sequence of sparse iterates via alternating between proposing new candidate points and optimizing existing coefficients and positions. More in detail, all considered algorithms follow the same template: Given the current sparse iterate $u_k\in\Mm$, we compute a greedy descent direction $v_k$ via
\begin{equation*}
v_k=\begin{cases}M\sign(p_k(\widehat{x}^k))\delta_{\widehat{x}^k},&\vert p_k(\widehat{x}^k)\vert\geq\alpha\\
                0&\text{else}
            \end{cases},~~   \widehat{x}^k \in \argmax_{x \in \D} |p_k(x)|,~~p_k(x)=-(\kappa(x), \nabla F(Ku_k))_Y
\end{equation*}
for a constant $M>0$, and subsequently update
\begin{equation*}
    J(u_{k+1})\leq J(u_{k,+}),~~    u_{k,+}=(1-\eta_k)u_k+ \eta_k v_k
\end{equation*}
where $\eta_k\in[0,1]$. Identifying $p_k=-K_* \nabla F(Ku_k)$, $v_k$ is a minimizer of the partially linearized problem
\begin{equation*}
\min_{\mnorm{v} \leq M} \left\lbrack \int_\D K_* \nabla F(Ku_k)~\mathrm{d}v(x)+ \alpha \mnorm{v} \right \rbrack,
\end{equation*}
which connects the intermediate update $u_{k,+}$ to a generalized conditional gradient method (GCG) step, \cite{BrediesInverseroblems,BrediesKristian2009Agcg,Mine81,KK21}. In contrast, the final choice of $u_{k+1}$ is left deliberately open. On the one hand, algorithms like the Primal-Dual-Active-Point method (PDAP), \cite{PieperKonstantin2021Lcoa}, fix the support of $u_k$ and construct the weights of $u_{k+1}$ by solving a finite-dimensional, convex minimization problem
\begin{equation} \label{eq:pdapintro}
    \min_{ \boldsymbol{\lambda}\in \R^{\# \A^+_k} } \left\lbrack F\left( \sum_{x_j \in \A^+_k} \lambda_j\kappa(x_j) \right)+ \alpha \|\boldsymbol{\lambda}\|_1 \right \rbrack~~\text{where}~~ \A^+_k=\supp u_k \cup \{\widehat{x}^k\} .
\end{equation}

On the other, assuming sufficient regularity of $\kappa$, sliding-type methods, \cite{Schiebinger, DenoyelleQuentin2020TsFa}, optimize both weights and positions of Dirac-Deltas in $u_{k+1}$ by approximately solving
\begin{equation} \label{eq:movingintro}
    \min_{\mathbf{x} \in \D^{N_k}, \boldsymbol{\lambda}\in \R^{N_k} } \left\lbrack F\left( \sum^{N_k}_{j=1} \lambda_j\kappa(x_j) \right)+ \alpha \|\boldsymbol{\lambda}\|_1 \right \rbrack. 
\end{equation}
Here, $N_k$ is fixed, and the weight/position parametrization of $u_k$ together with $\widehat{x}^k$ provides a promising starting point for a local optimization routine such as  Newton's method; see, e.g., the Newton Lazified GCG (NLGCG) method of \cite{hnatiuk2025lazifyingpointinsertionalgorithms}. In addition, for both ansatzes, regularly pruning Dirac-Delta functionals with zero weights mitigates unbounded growth of the support size and keeps the dimension of the subproblems as small as possible.

Naturally, the computational bottleneck of this framework is the greedy selection of the new candidate point 
\begin{equation} \label{eq:pointinintro}
\widehat{x}^k \in \argmax_{x \in \D} |p_k(x)|,~~p_k(x)=-(\kappa(x), \nabla F(Ku_k))_Y
\end{equation}
by computing global extrema of the dual variable $p_k$. While this is sometimes possible if the application of $K$ requires further discretization, e.g., in the context of inverse problems with linear PDE constraints \cite{LeykekhmanDmitriy2020Naos}, exact resolution of \eqref{eq:pointinintro} is in general computationally intractable. We also refer to the discussion in \cite{Bach17} regarding the conditional gradient update for the training of two-layer networks. As a consequence, \eqref{eq:pointinintro} is often tackled via heuristics. On the one hand, this is, e.g., done by covering $\D$ with a uniform grid whose nodes serve as starting points for local optimization routines. Running the latter in parallel, $\widehat{x}^k$ is subsequently chosen by maximizing $|p_k|$ over their outcome. However, these additional steps are usually not accounted for in the convergence analysis of the overall procedure. On the other hand, selecting $\widehat{x}_k$ among a randomly sampled set of points has proven viable in practice, see, e.g., \cite{shao2025solvingnonlinearpdessparse}, but also lacks theoretical convergence guarantees.

In this work, we aim at bridging this gap by proposing, analyzing, and testing randomized versions of the (lazy) GCG, \cite{BrediesKristian2009Agcg,hnatiuk2025lazifyingpointinsertionalgorithms}, PDAP \cite{PieperKonstantin2021Lcoa}, and NLGCG \cite{hnatiuk2025lazifyingpointinsertionalgorithms} methods, where we replace $\widehat{x}_k$ by a randomly sampled point $x^k_{\operatorname{O}}$ from  $\D$. Throughout this paper, we assume that convex, finite-dimensional minimization problems of the form \eqref{eq:pdapintro} can be solved up to global optimality; see also the discussion below. In practice, we realize this by employing a warm-started semismooth Newton method as described, e.g., in \cite{PieperKonstantin2021Lcoa}.

\paragraph{Contributions}
Our contributions are threefold:
\begin{itemize}
    \item First, we consider the vanilla GCG update
    \begin{equation*}
    J(u_{k+1})\leq J(u_{k,+}),~~    u_{k,+}=(1-\eta_k)u_k+ \eta_k v_k,~~ v_k=\begin{cases}M\sign(p_k(x^k_{\operatorname{O}}))\delta_{x^k_{\operatorname{O}}},&\vert p_k(x^k_{\operatorname{O}})\vert\geq\alpha\\
                0&\text{else}
            \end{cases},
    \end{equation*}
where $\eta_k \in [0,1]$ is a suitably chosen step size and $x^k_{\operatorname{O}}$ is provided by a sampling routine on $\D$.
    
We provide global worst-case convergence rates in expectation for the residual
    \begin{equation*}
        r_J(u_k)=J(u_k)-\min_u J(u)
    \end{equation*}
    under different assumptions on the sampling procedure.
    More in detail, denoting by $\F=\seq{\F_k}$ the filtration generated by the oracle outputs, we prove $\Eprob \lbrack r_J(u_k) \rbrack= \mathcal{O}(k^{-1})$ assuming inexact sampling guarantees
        \begin{equation} \label{eq:inexactintro}
        \Pprob\left[\vert p_k(x^k_{\operatorname{O}})\vert\geq\cnorm{p_k}-\e_k/2M\st \F_k\right]\geq\Pcal,~~\text{where}~~\Pcal\in(0,1)
\end{equation}
is a fixed probability and the threshold $\e_k \to 0$ is adaptively chosen throughout iterations, see Theorem \ref{thm:randomgcgsub}. Similarly, in Theorem \ref{thm:lazyrandomgcgsub}, we establish $\Eprob \lbrack r_J(u_k) \rbrack= \mathcal{O}(k^{-1/2})$ for lazy sampling oracles satisfying
\begin{equation} \label{eq:lazysamplingintro}
  \Pprob\left[ \left(\vert p_k(x^k_{\operatorname{O}})\vert\geq\cnorm{p_k}-\e_k/2M \right) \lor \left( \varphi(u_k,x^k_{\operatorname{O}}) \geq \e_k \right) \st \F_k\right]\geq\Pcal_k
\end{equation}
with adaptive choices of $\Pcal_k$ and $\e_k\rightarrow 0$. Here, similar to deterministic lazy methods, sequential sampling routines can terminate early once they have found a point satisfying the lazy update principle. Finally, in Section \ref{subsec:singlesample}, we briefly consider single-sample oracles, i.e., $x^k_{\operatorname{O}}$ is drawn from a sequence of i.i.d. random variables, and prove a dimension-dependent convergence rate, $\Eprob \lbrack r_J(u_k) \rbrack= \mathcal{O}(k^{-1/(d+1)})$, for the resulting GCG method.  
\item Using these global convergence results, we subsequently establish improved rates of convergence under second-order conditions, cf. \cite{wachsmuth2024nogapsecondorderconditionsminimization}. In this context, we prove linear convergence of randomized PDAP, Theorem \ref{thm:asymptoticlinear},
\begin{equation*}
   r_J(u_{k+1}) \leq \zeta r_J(u_{k}),~~\|u_{k}-\bar u\|_{\operatorname{BL}} \leq C^u_{\operatorname{PDAP}}  \zeta^{\frac{k-\bar k}{2}}~~\text{for some}~~\zeta \in (0,1),
\end{equation*}
as well as quadratic convergence of randomized NLGCG, Theorem \ref{thm:asymptoticquadratic},
\begin{equation*}
 r_J(u_{k+1}) \leq C^r_{\operatorname{Newt}} r_J(u_{k})^{2^T},~~\|u_{k+1}-\bar u\|_{\operatorname{BL}} \leq C^u_{\operatorname{Newt}} \|u_{k}-\bar u\|_{\operatorname{BL}}^{2^T},
\end{equation*}
where $T$ denotes the number of Newton steps spent on the finite-dimensional problem \eqref{eq:movingintro} per outer iteration. Here, convergence of iterates is quantified by the bounded Lipschitz norm. Both results hold asymptotically, i.e., for all $k\geq \bar k$, with probability $1-\mathcal{O}(\bar{k}^{-1/2})$. In both cases, these results stem back to deterministic, improved per-iteration descent estimates for their respective algorithms, assuming that $r_J(u_k)$ is sufficiently small, followed by an application of Markov's inequality.   
\item We present two sampling procedures that satisfy both \eqref{eq:inexactintro} and \eqref{eq:lazysamplingintro}, and choose $x^k_{\operatorname{O}}$ by maximizing $|p_k|$ over a finite set of sampled points $\mathcal{S}$: A first variant, which obtains $\S$ by i.i.d. realizations of a $\D$-valued random variable, as well as a second, sequential ansatz in which we sample from progressively smaller balls around promising candidates while discarding points based on a Lipschitz test.
\end{itemize}

While reminiscent of the deterministic derivations in \cite{hnatiuk2025lazifyingpointinsertionalgorithms}, assuming exact resolution of coefficient update problems gives leeway for a refined analysis, stronger results, and less reliance on hyperparameters. For PDAP, per-iteration linear decrease is obtained via a similar construction as in \cite{PieperKonstantin2021Lcoa} by complementing the global sampling-based exploration of $\D$ with a local exploitation step realized by performing Newton steps on the dual variable initialized at the current support points. Similarly, we discuss (parameter-free) versions of the merging procedure introduced in \cite{hnatiuk2025lazifyingpointinsertionalgorithms} and establish a quantitative estimate of the incurred merging error as well as a Polyak-\PolishL{}ojasiewicz-Kurdyka inequality along the iterates $\seq{u_k}$ to show quadratic convergence of NLGCG.

\paragraph{Limitations}
A major argument against discretization-based heuristics for the approximation of the point insertion problem is the curse of dimensionality, i.e., covering a general domain $\D$ with a uniform grid leads to exponential growth of the number of candidates as $d$ increases. This strong dimension dependence is directly visible in various prior works regarding the algorithmic treatment of \eqref{eq: problem setting}. This covers, e.g., the assumption of a sufficiently dense initialization on $\D$, \cite{ChizatLenaic2022Soom,decastro2025fastpartoverparameterizedstochasticgradient}, or explicitly dimension-dependent convergence results in \cite{Flinth,decastro2026fastspawnprunefspglobal}. We want to stress that the present work does not remove this limitation, as our ansatz merely shifts exponential dependence on the spatial dimension to the required number of samples per iteration.

In contrast, the essence of this manuscript is to underline that the greedy introduction of new Dirac-Delta functionals, as well as the implied worst-case descent promised by GCG, should merely be interpreted as a globalization on $\M{\D}$, while the position and/or weight updates eventually ensure fast local convergence. From this perspective, our results establish (lazy) sampling oracles as a practical, robust alternative for problems in moderate dimensions without sacrificing theoretical, fast convergence guarantees.
 
Similarly, our results heavily rely on the exact resolution of convex, finite-dimensional coefficient optimization problems; see also the earlier works \cite{PieperKonstantin2021Lcoa,Flinth,DenoyelleQuentin2020TsFa} where this is a standing assumption. For example, the quantification of the merging error in Lemma \ref{lem:quantmerging} exploits that $|p_k|$ is constant on $\supp u_k$, while the main step in establishing quadratic convergence of NLGCG, Proposition \ref{prop:PLKharder}, constructs an element of $\alpha\partial \mnorm{u_k}$ by pointwise projection of $p_k$. While \cite{hnatiuk2025lazifyingpointinsertionalgorithms} discusses PDAP incorporating inexact solvers, we postpone a discussion of inexactness in the context of the present work to the future. From a practical perspective, the fast resolution of the coefficient problems via semismooth Newton methods never posed any issues in our experiments. We attribute this, in particular, to warm starts that reuse information from prior iterates, as well as the various sparsification steps that keep the dimension of these subproblems as small as possible and mitigate clustering, hence avoiding badly conditioned Hessians.


\paragraph{Related work}
We give a potentially nonexhaustive list of related ideas for dealing with the update rule \eqref{eq:pointinintro} from a theoretical and practical perspective. We also draw some parallels to the related fields of configuration problems, in particular reduced basis and empirical methods, as well as boosting-type and matching pursuit algorithms, where similar update mechanisms appear. Compared to the latter, the main difference in our setting is constituted by the nonsmooth, sparsity-inducing penalty in the objective functional that requires additional care.

First, we focus on the relation of greedy point insertion algorithms to abstract conditional gradient methods. In this context, lazy conditional gradient updates, see \cite{BraunGabor2016LCGA}, occasionally allow us to skip the exact computation of $\widehat{x}_k$. For the problem at hand, this idea was adapted in \cite{hnatiuk2025lazifyingpointinsertionalgorithms}, where the authors accept a point $x^k_{\operatorname{O}}$ if it satisfies
\begin{equation} \label{eq:lazyintro}
    \varphi(u_k,x^k_{\operatorname{O}})= M\left(|p_k(x^k_{\operatorname{O}})|-\alpha\right)_+ +\alpha\mnorm{u_k}-\langle p_k,u_k\rangle \geq \e_k>0
\end{equation}
where $\e_k \rightarrow 0$ is chosen adaptively throughout iterations. For example, $x^k_{\operatorname{O}}$ can be obtained as an intermediate iterate of an optimization method applied to maximizing $|p_k|$. Loosely speaking, \eqref{eq:lazyintro} guarantees per-iteration descent that is polynomial in $\e_k$. Hence, controlling the latter allows us to establish typical convergence guarantees. Nevertheless, if $\e_k$ is too large, no point in $\D$ satisfies \eqref{eq:lazyintro}; the algorithm falls back to $\widehat{x}_k$ and decreases $\e_k$ accordingly. 

A related but conceptually different ansatz to lazy updates is to allow for quantifiable inexactness in the computation of the conditional gradient step; see, e.g., \cite{yusparsity,pmlr-v28-jaggi13}. For the problem under consideration, we can, e.g., require
\begin{equation} \label{eq:weakgreedy}
    |p_k(x^k_{\operatorname{O}})| \geq \gamma_k \max_{x \in \D}|p_k(x)|,
\end{equation}
for a sequence $\gamma_k \in (0,1)$, which is often referred to as a weak greedy update \cite{ConvergenceKolmogorovPoly,XuXu25}. Naturally, verifying \eqref{eq:weakgreedy} in practice is challenging in itself since it still requires the global maximum of $|p_k|$ or a computable upper bound. However, weak greedy selection can often be guaranteed with high probability if $x^k_{\operatorname{O}}$ is obtained from a sampling oracle; see \cite{ConvergenceKolmogorovPoly,XuXu25}. We follow similar ideas in this work; see Theorem \ref{thm:randomgcgsub}.

Next, we point out earlier work on randomized Frank-Wolfe methods. For example, \cite{kerdreux2018frank} establishes typical Frank-Wolfe convergence guarantees if the admissible set is replaced by a randomly drawn subset in the linearized subproblem. In \cite{thekumparampil2024comparingrankmanyactive}, the authors deal with human preference learning, which is cast as an optimal design problem formulated over probability measures on large, but finite sets of subsets of items to be ranked. While this is closest to the current manuscript, many of its ideas are tied to specifics of the D-optimal design problem. Vice versa, many of our results exploit additional regularity of $p_k$ on $\D \subset \R^d$ and thus do not carry over directly as well.

Focusing again on \eqref{eq: problem setting}, we note that earlier works like \cite{Schiebinger,DenoyelleQuentin2020TsFa, BrediesInverseroblems,PieperKonstantin2021Lcoa, Flinth} treat \eqref{eq:pointinintro} as a black box within their theoretical analysis and resort to heuristics regarding its implementation. As an alternative, several works consider discretizations of \eqref{eq: problem setting} by replacing $\D$ with a finite set of points. This encompasses, e.g., adaptive refinement algorithms, \cite{Flinth25}, which alternate between solving \eqref{eq: problem setting} on a sequence of dyadic partitions of $\D$ and refining the latter based on a branch-and-bound approach. However, the derived linear convergence relies on the assumption of using nested grids, i.e., coarsening is not possible. Hence, this ansatz leads to convex, nonsmooth problems of rapidly increasing dimension. Relatedly, we also mention, e.g. \cite{Tuomo1,Tuomo2}, which resort to branch-and-bound for the resolution of similar subproblems in the context of proximal gradient-type algorithms for \eqref{eq: problem setting}.

Similarly, for configuration problems, a common assumption is the availability of a finite, sufficiently rich training set $\D_{\operatorname{train}}\subset \D$ onto which the greedy search is restricted. Since the latter is realized by the evaluation of a, usually costly, error estimator over all elements in $\D_{\operatorname{train}}$, a substantial part of the literature addresses screening and ranking heuristics to narrow down the potential candidates, e.g., based on saturation assumptions, \cite{GridWithDrop}, or by Cholesky decomposition of an error Gramian, \cite{SubGridCholesky}. Simultaneously, the training set can be enriched by adding promising candidates,    
e.g., by comparison to elements in a validation set, \cite{AdaGridValidation,GridWithDrop}, greedy updates, \cite{ConvergenceKolmogorovWidth}, and/or (randomized) refinement strategies; see, e.g., the Polytopal Division Method, \cite{olivertse,PolytopeDivision}. At this point, we also stress that, as far as we can see, none of the algorithms presented in this paper fit into the general convergence template of \cite{olivertse}. 

A second class of discretization-based methods is constituted of overparametrized particle descent-type algorithms. These tackle \eqref{eq: problem setting} via gradient descent on \eqref{eq:movingintro} for a large, fixed $N_k=N$, see \cite{ChizatLenaic2022Soom} and the FastPart algorithm in \cite{decastro2025fastpartoverparameterizedstochasticgradient}, but lack both point insertion as well as pruning possibilities. As a consequence, a sufficiently densely supported initial iterate, as well as stepsize restrictions between coefficient and position updates are required to ensure global convergence. However, we also point to the recent contribution \cite{decastro2026fastspawnprunefspglobal}, which alleviates these difficulties by combining gradient steps on \eqref{eq:movingintro} with a birth-death mechanism, see also the earlier work \cite{Rotskoff19}, allowing for the removal of Dirac-Deltas with small coefficients or wrong signs as well as the introduction of one freshly sampled point per iteration. As a result, the authors obtain sublinear convergence rates with explicit dimension-dependent exponents. While this work is close to the idea of a randomized sliding as pursued in the present manuscript, several differences remain. First, our results hold for a general class of convex fidelity terms $F$, not only quadratics, and deal with signed measures directly rather than requiring a symmetrization trick. Second, while both the current work and \cite{decastro2026fastspawnprunefspglobal} rely on sampling for the global exploration of $\D$, the assumptions on the sampling oracle as well as the treatment of the inserted point differ. On one hand, \cite{decastro2026fastspawnprunefspglobal} samples one potential candidate from a uniform distribution on $\D$ following every gradient step. Based on the sign of a suitable dual variable at the new point, the latter is either rejected or the associated Dirac-Delta functional is added to the current iterate, multiplied by an asymptotically vanishing weight. On the other hand, we use the sampled point to construct a GCG update direction. Adopting stronger assumptions on the sampling oracle, we show that the latter guarantees quantifiable descent estimates, which we eventually use to prove asymptotic, fast convergence of randomized, accelerated variants and to establish computational termination criteria. A derivation of similar results is absent from \cite{decastro2026fastspawnprunefspglobal}. Vice versa, we also point out that \cite{decastro2026fastspawnprunefspglobal} allows for stochastic gradients in addition to randomized sampling. While this would represent an interesting addition to the results of the current manuscript, we postpone its discussion to the future. We further discuss the relation between \cite{decastro2026fastspawnprunefspglobal} and the current work in Section \ref{subsec:singlesample}, where we combine its sampling ansatz with the GCG update, leading to improved, sublinear rates.

Finally, we mention that \eqref{eq: problem setting} is the convex dual problem of
\begin{equation} \label{eq:semiinfinite}
\min_{y\in Y} F^*(-y)~~\text{s.t.}~~\left|(\kappa(x),y)_Y\right| \leq \alpha~~\text{for all}~~x \in \D,
\end{equation}
where $F^*$ denotes the convex conjugate of $F$.
If $Y$ is finite-dimensional, this is a semi-infinite minimization problem, a connection which was previously drawn in, e.g., \cite{Eftekhari,Flinth}, and minimizers of \eqref{eq: problem setting} correspond to optimal Lagrange multipliers of the inequality constraint. In this case, it is well-known that $\eqref{eq: problem setting}$ admits a solution $\bar u$ with $\bar{N} \leq \operatorname{dim} Y$ support points. From this dual perspective, the computation of $\widehat{x}_k$ corresponds to a cut generation problem; algorithms in the spirit of PDAP are related to exchange-type methods, while sliding-type ansatzes, like NLGCG, mirror local reduction ideas; see, e.g., \cite{hettich}. Solution methods for \eqref{eq:semiinfinite} based on replacing $\D$ by a fixed random discretization are, e.g., discussed in \cite{calafiore}. Moreover, \cite{haskell2020} proposes a variant of the CoMirror algorithm that alternates between random sampling for cut generation and subgradient steps. Similar to the present manuscript, the authors consider both i.i.d. sampling from a fixed distribution on $\D$, as well as an adaptive ansatz which considers single samples from a Gibbs measure updated based on the dual variable $p_k$. Sublinear rates of convergence for the dual objective functional value as well as the constraint violation are proven. While we have tested sampling from adaptive Gibbs measures in the earlier stages of the present manuscript, our proposed adaptive sampling algorithm turned out to be more robust in practice. Moreover, it always converges after finitely many inner steps, while Gibbs sampling in \cite{haskell2020} is realized via a fixed number of Metropolis-Hastings steps, hence introducing further approximation error. Finally, we also mention \cite{Souvik22}, which picks up on the local reduction idea, fixes $N=N_k=\operatorname{dim} Y$, and alternates between evolving the support vector $\mathbf{x} \in \D^N$ via simulated annealing and solving coefficient optimization problems of the form \eqref{eq:pdapintro}. 

\paragraph{Outline}
After collecting the notation in Section~\ref{section: notation}, we give a brief overview of the theory behind problems of the form \eqref{eq: problem setting} in Section~\ref{section: problem setting}. In particular, we present our standing assumptions and the properties of solutions $\bar u$. In Sections~\ref{section: algos} and \ref{sec:acceleration}, we present randomized modifications of four different greedy point insertion algorithms and show that they maintain the convergence properties of their deterministic counterparts. In Section~\ref{subsection: sampling oracle}, we introduce the sampling methods used by the randomized algorithms. Lastly, in Section~\ref{sect: numerics}, we present numerical experiments that compare the randomized and deterministic algorithms.

\section{Notation}\label{section: notation}

Throughout this paper, $Y$ denotes a separable Hilbert space with inner product $(\cdot,\cdot)_Y$ and associated induced norm $\Vert\cdot\Vert_Y= \sqrt{(\cdot,\cdot)_Y}$.

We fix a compact set $\D\subset\R^d$, $d\geq1$, with $\D=\overline{\operatorname{int} \D}$. We further assume that $\operatorname{int}\D$ is uniformly locally quasiconvex, following \cite{wachsmuth2024nogapsecondorderconditionsminimization}.


For a set $\D'\subseteq\D$ with $\overline{\D'}=\overline{\operatorname{int} \D'}$, let $\C^n(\overline{\D'})$ denote the space of $n$ times continuously differentiable functions on $\operatorname{int}\D'$, whose derivatives can be continuously extended to $\overline{\D'}$. With $\C^{n,\nu}(\overline{\D'})$ we denote the space of such functions with $\nu$-Hölder continuous $n$-th derivatives. In all these spaces, we use the canonical norms. If $\D'=\D$, we drop it from the notation. The spaces of functions taking values in separable Hilbert spaces are defined analogously.

Abbreviating $\C=\C(\D)$ and $\|\cdot\|_{\C} =\|\cdot\|_{\C( \D)}$, we introduce the space of Radon measures $\Mm$ on $\D$ as the topological dual space of $\C$ with duality pairing $\dual{\cdot}{\cdot}$ and induced norm
\begin{equation*}
    \dual{\psi}{u}=\int_\D \psi(x)~\mathrm{d}u(x)\quad\text{for all}\quad\psi\in\C,  u\in\Mm, \quad  \mnorm{u}= \sup_{\|\psi\|_{\C}\leq 1} \dual{\psi}{u},
\end{equation*}
making it a Banach space. 

We call $u \in \Mm$ \textit{sparse} if its support is finite, that is, if there exists a set $\A_u=\{x^u_i\}^{N_u}_{i=1}$ with $\#\A_u=N_u<\infty$ and a $\boldsymbol{\lambda}^u\in(\R \setminus\{0\})^{N_u}$ such that
\begin{equation*}
    u= \sum^{N_u}_{i=1} \lambda^u_i \delta_{x^u_i}, \quad \text{where} \quad \mnorm{u}=\norm{\boldsymbol{\lambda}^u}_1,
\end{equation*}
and, given a point $x \in \D$, $\delta_x$ denotes the associated Dirac-Delta functional, i.e., $\dual{\psi}{\delta_x}=\psi(x)$ for all $\psi \in \C$. Thus, for sparse $u\in\Mm$, it holds $\A_u=\supp(u)$. Associated to a finite, ordered set of distinct points $\mathcal{A}=\{x_1, \dots,x_N\}$, we further define the gauge function
\begin{equation*}
G_{\mathcal{A}}(u)= \begin{cases}
  \mnorm{u}  & u \in \operatorname{span}\set{\delta_{x_j}\st j=1,\dots,N}   \\+ \infty & \text{else}
\end{cases},
\end{equation*}
for which we note
\begin{equation} \label{eq:gauge}
 G_{\mathcal{A}}(u)=\inf\set{\norm{\boldsymbol{\lambda}}_{1}\st u= \sum^N_{j=1} \lambda_j \delta_{x_j}}~~\text{for all}~~u \in \M{\D} 
\end{equation}
due to $\inf \emptyset=+\infty$.

Throughout this work, many objects depend on measures $u\in\Mm$, such as $\A_u$ or $\boldsymbol \lambda^u$. We will apply this subscript and superscript notation to all such objects. In the case that $u_k$ has an index $k$, we will use the index as the subscript or superscript and write, e.g., $\A_k$ and $\boldsymbol\lambda^k$ instead of $\A_{u_k}$ and $\boldsymbol\lambda^{u_k}$. Other notation on $u$, such as overlines, will also be transferred to the dependent objects.

Given measurable spaces $(V,\mathcal{V}),(W,\mathcal{W})$ and a random variable $X: (V,\mathcal{V})\rightarrow(W,\mathcal{W})$, we denote with $\sigma(X)$ the smallest $\sigma$-algebra in $\V$ such that $X$ is $\sigma(X)-\W$ measurable. The product $\sigma$-algebra on $V \times W$ is $\V\otimes\W$. Furthermore, if $V$ is a topological space, $\B(V)$ denotes the Borel $\sigma$-algebra on $V$.

Consider a probability space $(\Omega, \H, \Pprob)$. Unless otherwise specified, the probability is to be taken over any stochastic term in the argument of $\Pprob$ or $\Eprob$. With $\mathds{1}_{\{\cdot\}}$ we denote the stochastic indicator function.

Throughout this work, sequences are written as indexed elements inside parentheses $\seq{\cdot}$, where the index is not further specified unless necessary. Elements of $\D^n$ for $n\in\N$ are denoted in boldface, i.e. $\mathbf{x}=(x_1,\cdots,x_n)$, where $x_i\in\D$ for all $i\leq n$. The same goes for vectors of coefficients $\boldsymbol{\lambda}\in\R^n$. For a radius $\rho\geq 0$ and a point $x\in \R^d$, $B_\rho(x)$ and $\bar B_\rho(x)$ denote the open and closed balls with radius $\rho$ around $x$. Recall that $B_0(x)=\emptyset$ and $\bar{B}_0(x)=\{x\}$. The expression $(\cdot)_+$ means $\max\{\cdot,0\}$. Lastly, we equip $\D$ with the Borel $\sigma$-algebra and denote the restriction $u\left(\cdot\cap B\right)$ of a measure $u\in\Mm$ to a Borel set $B$ in $\D$ by $u\mres B$.

\section{Sparse minimization problems}\label{section: problem setting}

In this section, we briefly summarize our standing assumptions for Problem \eqref{eq: problem setting} and collect known results regarding the existence and characterization of its minimizers, cf. also \cite{PieperKonstantin2021Lcoa,dissertationWalter}.



\begin{assumption} \label{ass:functions}
    We assume that:
    \begin{enumerate}
        \item It holds $\kappa \in \C^{2,1}(\D;Y)$.
        \item The fidelity measure $F:Y\rightarrow\mathbb{R}$ is of class $\mathcal{C}^{3}$, lower bounded, i.e.,
        \begin{equation*}
            F(y) \geq -c_{\operatorname{low}}~~\text{for all}~~y \in Y
        \end{equation*}
        for some $c_{\operatorname{low}} \geq 0$, as well as strictly convex on $Y$.
        \item There is an $L_{\nabla F}\geq0$ such that
        \begin{align*}
            \|\nabla F(y_1)-\nabla F(y_2)\|_Y \leq L_{\nabla F} \|y_1-y_2\|_Y \quad \text{for all} \quad y_1, y_2 \in Y.
        \end{align*}
    \end{enumerate}
\end{assumption}

For the rest of this work, let us silently assume that Assumption~\ref{ass:functions} holds.

Assumption \ref{ass:functions} implies that $K \colon \M{\D} \to Y$ is sequentially weak*-to-strong continuous, see \cite[Lemma 3.2]{wachsmuth2024nogapsecondorderconditionsminimization}, and the sublevel sets of $J$ are bounded, i.e.
\begin{equation*}
    \mnorm{v} \leq \frac{J(u)+c_{\operatorname{low}}}{\alpha}~~\text{whenever}~~v \in  E_{J}(u)=\left\{ v \in \M{\D}\;|\;J(v)\leq J(u) \right\}.
\end{equation*}
As a consequence, the existence of minimizers follows immediately by the direct method.

\begin{proposition}\label{pro:existenceglobal}
Problem \eqref{eq: problem setting} admits at least one minimizer $\bar u$. For two minimizers $\bar{u}_1 \neq \bar u_2$, we have $K\bar{u}_1 =K \bar u_2$.
\end{proposition}

We silently exclude the trivial case where the zero measure minimizes \eqref{eq: problem setting}. We will refer to $\bar y \coloneqq K \bar u$ as the optimal observation in the following and define the residual
\begin{equation*}
 r_J(u)=J(u)-\min_{u\in\Mm}J(u).
\end{equation*}
Given an arbitrary but fixed sparse measure $u_1$, we further set
\begin{equation*}
M=\frac{J(u_1)+c_{\operatorname{low}}}{\alpha}
\end{equation*}
for the remainder of the paper and denote with $\mathcal{M}_M$ the subset of $\Mm$ composed of measures $u$ with $\mnorm{u}\leq M$.

Assumption \ref{ass:functions} also guarantees the existence of a linear continuous pre-adjoint operator $K_* \colon Y \to \cC^{2,1}(\D) $ s.t.
\begin{equation*}
    [K_*y](x)=(\kappa(x),y)_Y,~~(Ku, y)_Y= \langle K_* y ,u \rangle~~\text{for all}~~y\in Y.
\end{equation*}
Introducing the dual variable
\begin{equation*}
    p_u=-K_*\nabla F(Ku)\in\C^{2,1}(\D)~~\text{for}~~u \in \M{\D}
\end{equation*}
as well as the Frank-Wolfe gap
\begin{equation*}
    \Phi(u)=\sup_{\mnorm{v}\leq M}\langle p_u,v-u \rangle+ \alpha \mnorm{u}-\alpha\mnorm{v}= M\left(\cnorm{p_u}-\alpha\right)_+ +q_u
\end{equation*}
for $q_u=\alpha\mnorm{u}-\langle p_u,u\rangle$, we can derive qualitative as well as quantitative first-order optimality conditions. 
\begin{proposition} \label{prop:firstorderqual}
Let~$\bar{u} \in \M{\D}$ be given and set~$\bar{p}=p_{\bar{u}}$. Then~$\bar{u}$ is a minimizer of Problem~\eqref{eq: problem setting} if and only if $\cnorm{\bar{p}} \leq \alpha$
and one of the following (equivalent) conditions holds:
\begin{itemize}
    \item It holds~$\langle \bar{p}, \bar{u} \rangle= \alpha \mnorm{\bar{u}}$.
    \item The Jordan decomposition~$\bar{u}=\bar{u}_+ -\bar{u}_{-}$ satisfies
    \begin{align*}
        \supp(\bar{u}_{\pm}) \subset \left\{ x \in \D\;|\;\bar{p}(x)=\pm \alpha \right\}.
    \end{align*}
\end{itemize}
\end{proposition}
\begin{proposition}\label{prop:firstorderquant}
It holds $r_J(u) \leq \Phi(u)$. Moreover, $\bar{u}$ is a minimizer of Problem~\eqref{eq: problem setting} if and only if $\Phi(\bar u)=0$.
\end{proposition}
By $\bar{p}=-K_* \nabla F(\bar y)$, we refer to the unique, optimal dual variable.

At various points we will approximate $\Phi(u)$ from below via 
\begin{equation*}
    \varphi:\Mm\times\D\rightarrow\R,\quad(u,x)\mapsto M\bigl(\vert p_u(x)\vert-\alpha\bigr)_++q_u.
\end{equation*}
Fixing $u\in \M{\D}$, it clearly holds that
\begin{equation*}
\varphi(u,x)\leq \Phi(u)~~\text{for all}~~x \in \D,~~\varphi(u,\widehat x)=\Phi(u)~~\text{for}~~\widehat x\in\argmax_{x\in\D}\vert p_u(x)\vert.
\end{equation*}
Throughout the paper, we will further consider auxiliary problems in which the support of the candidate measures is restricted to a finite set $\A$. We formalize this using the associated gauge function from \eqref{eq:gauge}.
\begin{theorem}\label{thm:optigauge}
Let $\A=\{x_1, \dots, x_N\} \subset \D$ consist of $N$ distinct points and consider
\begin{equation*}
\widehat{u} \in \M{\D},~~\supp \widehat{u} \subset \A,~~\widehat{p}=-K_* \nabla F(K\widehat{u}) \in \mathcal{C}^{2,1}(\D),~~\widehat{\boldsymbol{\lambda}}= \left(\widehat{u}(\{x_1\}), \dots, \widehat{u}(\{x_N\}) \right)\in \R^N.
\end{equation*}
The following statements are equivalent:
\begin{itemize}
    \item We have
    \begin{equation*}
        \widehat{u} \in \argmin_{u \in \M{\D}} \left\lbrack F(Ku)+ \alpha G_{\mathcal{A}}(u) \right \rbrack.
    \end{equation*}
    \item We have
    \begin{equation*}
        \widehat{\boldsymbol{\lambda}} \in \argmin_{\boldsymbol{\lambda} \in \R^N} \left\lbrack F\left(\sum^N_{j=1} \lambda_j\kappa(x_j)\right)+ \alpha \|\boldsymbol{\lambda}\|_1 \right \rbrack.
    \end{equation*}
    \item We have
    \begin{equation*}
    \widehat{p}(x_j) \in \begin{cases}
        \{+\alpha\} & \widehat{\lambda}_j >0 \\
[-\alpha,+\alpha] & \widehat{\lambda}_j =0 \\
\{-\alpha\} & \widehat{\lambda}_j <0
    \end{cases}~~\text{for all}~~j=1, \dots,N.
    \end{equation*}
\end{itemize}
    
\end{theorem}


\section{Randomized lazy conditional gradient methods}\label{section: algos}

As a starting point, we briefly recap the deterministic, generalized conditional gradient method for \eqref{eq: problem setting}; see, e.g., \cite{BrediesKristian2009Agcg}. Given a sparse iterate $u_k$, its associated dual variable $p_k=-K_* \nabla F(Ku_k)$, and a norm bound $M>0$ on elements in $E_{J}(u_1)$, the latter updates
\begin{equation} \label{eq:GCGabstract}
u_{k,+}= (1-\eta_k) u_k+ \eta_k v_k,    
\end{equation}
where we choose
\begin{equation} \label{eq:GCGabstractstuff}
\eta_k \in [0,1],~~v_k=\begin{cases}M\sign(p_k(\widehat{x}^k))\delta_{\widehat{x}^k},&\vert p_k(\widehat{x}^k)\vert\geq\alpha\\
                0&\text{else}
            \end{cases},~\widehat{x}^k \in \argmax_{x\in\D}|p_k(x)|.~ 
\end{equation}
Finally, the algorithm selects a sparse $u_{k+1}$ with $J(u_{k+1}) \leq J(u_{k,+})$. 

Conceptually, \eqref{eq:GCGabstract} and \eqref{eq:GCGabstractstuff}, equipped with a proper choice of $\eta_k$, guarantee per-iteration descent and global sublinear convergence, $r_J(u_k)=\Olandau(k^{-1})$, while the non-ascent condition on $u_{k+1}$ allows us to incorporate acceleration steps. In particular, all iterates $u_k$ are sparse by construction and satisfy $u_k \in E_J(u_1)$, meaning $\mnorm{u_k} \leq M$.
 
Recalling that
\begin{equation*}
    \varphi(u_k, \widehat{x}^k )= \Phi(u_k)~~\text{if}~~\widehat{x}^k \in \argmax_{x\in\D}|p_k(x)|,
\end{equation*}
lazy GCG steps, introduced in \cite{BraunGabor2016LCGA,hnatiuk2025lazifyingpointinsertionalgorithms}, sometimes avoid the computational bottleneck of computing the global maximizer $\widehat{x}^k$ by merely requiring a candidate point $x_{\operatorname{lazy}}^k$ with
\begin{equation*}
\varphi(u_k, x_{\operatorname{lazy}}^k) \geq \e_k~~\text{for some}~~\e_k >0.
\end{equation*} 
If $\e_k$ is too large, that is, if no such point $x_{\operatorname{lazy}}^k$ exists, lazy GCG falls back to exact updates \eqref{eq:GCGabstract}-\eqref{eq:GCGabstractstuff} and decreases $\e_k$ for the next iteration.       

In this section, we replace the deterministic selection of $\widehat{x}^k$ and $x_{\operatorname{lazy}}^k$, respectively, by realizations of a random variable, a (lazy) sampling oracle $x_{\operatorname{O}}^k$ defined on a probability space $(\Omega, \H, \Pprob)$, and derive global convergence rates in expectation for the resulting algorithms. We give explicit constructions of suitable sampling oracles in Section \ref{subsection: sampling oracle}.

Since the only source of randomness in our algorithms is represented by the sampling oracle, we define the filtration $\F=\bigl(\mathcal{F}_k\bigr)_{k\in\mathbb{N}}$ in $\H$ by $\mathcal{F}_k=\sigma\left(\left\{x^{n}_{\operatorname{O}}\st n<k\right\}\right)$.



\subsection{Inexact sampling oracles }\label{sec:exact}

We first provide a randomized version of the update presented in \eqref{eq:GCGabstractstuff} relying on a sampling oracle with inexactness guarantees. More in detail, given some probability $\Pcal\in(0,1)$, we require that the sampling oracle defines an $\H$-measurable random variable $x^k_{\operatorname{O}}$ that satisfies
\begin{equation}\label{eq:samplinginexact}
        \Pprob\left[\vert p_k(x^k_{\operatorname{O}})\vert\geq\cnorm{p_k}-\e_k/2M\st \F_k\right]\geq\Pcal~~\text{for all}~~k \geq 1,
\end{equation}
where $\e_k>0$ is a threshold adapted throughout the iterations. We will see in Section~\ref{subsection: sampling oracle} how such a sampling oracle can be constructed.

The procedure is summarized in Algorithm \ref{alg: RGCG}.
\begin{algorithm}
    \caption{Randomized Inexact Generalized Conditional Gradient (RGCG)}
    \label{alg: RGCG}
    \SetKw{Break}{break}
    \KwIn{Sparse measure $u_1$, threshold $\e_1>0$, sampling probability $\Pcal\in (0,1)$, and a $\operatorname{SamplingOracle}$ that satisfies \eqref{eq:samplinginexact}.}
    \For{$k=1,2,\cdots$}{
        $x^{k}_{\operatorname{O}}\leftarrow\operatorname{SamplingOracle}(p_k, \e_k, \Pcal)$\\
        Choose $x^{k}_+$ with $\vert p_{k}(x^k_+)\vert\geq \vert p_{k}(x^{k}_{\operatorname{O}})\vert$\label{line: improve point}\\
        $v_{k}\leftarrow\begin{cases}
            M\sign(p_{k}(x^k_+))\delta_{x^k_+},&\vert p_k(x^k_+)\vert\geq\alpha\\
            0&\text{else}
        \end{cases}$\\
        $\eta_{k}\leftarrow\min\left\{1,\frac{\max\{\varphi(u_k, x^k_+),0\}}{4M^2L_k}\right\}$ with \eqref{eq:firstorderLk}\label{line: step size}\\
        $u_{k,+}\leftarrow (1-\eta_{k})u_{k}+\eta_{k}v_{k}$\\
        Choose $u_{k+1}$ with $J(u_{k+1})\leq J(u_{k,+})$\\
        \If{$\varphi(u_{k},x^k_+)<\e_k$}{
            $\e_{k+1}\leftarrow\e_k/2$\\
        }
        \Else{
            $\e_{k+1}\leftarrow \e_k$
        }
    }    
\end{algorithm}

Compared to \eqref{eq:GCGabstract}-\eqref{eq:GCGabstractstuff}, we add an additional step, line~\ref{line: improve point}, which allows us to improve on the sampled point $x^k_{\operatorname{O}}$. While this does not impact the worst-case results of Theorem \ref{thm:randomgcgsub} and Theorem \ref{thm:lazyrandomgcgsub}, respectively, it will play a central role for the analysis of the accelerated variants in Section \ref{sec:acceleration}.  

Concerning the choice of the step size, we find $L_a \leq L_k \leq L_b $, where $L_a, L_b >0 $ are fixed, $k$-independent constants, and assume that 
\begin{equation} \label{eq:firstorderLk}
J(u_k+ \eta_k (v_k-u_k))-J(u_k) \leq - \frac{\max\{\varphi(u_k, x^k_+),0\}}{2} \min\left\{1, \frac{\max\{\varphi(u_k, x^k_+),0\}}{4M^2L_k}\right\},
\end{equation}
where we choose
\begin{equation} \label{eq:stepsizechoiceKL}
v_k=\begin{cases}M\sign(p_k(x^k_+))\delta_{x^k_+},&\vert p_k(x^k_+)\vert\geq\alpha\\
                0&\text{else}
            \end{cases},~~\eta_k=\min\left\{1,\frac{\max\{\varphi(u_k, x^k_+),0\}}{4M^2L_k}\right\}.
\end{equation}
If $L_k \geq L_{\nabla F} \norm{\kappa}^2_{\mathcal{C}(\D;Y)}$, this corresponds to the usual short-step, but it also allows us to incorporate backtracking procedures for $L_k$ that exploit the local geometry of $J$. For instance, we can use the measurable backtracking procedure in \cite[Remark~3.7]{wachsmuth2025proximalgradientmethodsbanach}.

Note that Algorithm \ref{alg: RGCG} is a descent method by construction, hence 
\begin{equation*}
    \max\left\{\mnorm{u_k}, \mnorm{v_k}\right\} \leq M~~\text{for all}~~k\geq 1.
\end{equation*}
Consequently, we interpret $u_k$ and $v_k$ as mappings from the probability domain $\Omega$ to $\mathcal{M}_M$, where the latter is equipped with the weak* $\sigma$ algebra $\mathcal{W}^*_M$.  

Throughout the following, we silently assume that for every $k \geq 1$, $u_k$ is $\F_k-\mathcal{W}^*_M$-measurable, $x^k_+$ and $L_k$ are $\F_{k+1}$-measurable, and $\operatorname{SamplingOracle}(p_k,\e_k,\Pcal)$ is $\H$-measurable. As a consequence, since $K$ is weak*-to-strong sequentially continuous and $J$ as well as $\Phi$ are weak*-lower semicontinuous, $p_k$, $r_J(u_k)$ as well as $\Phi(u_k)$ are $\F_k$-measurable. Similarly, we note that the threshold update implies that $\e_k$ is $\F_k$-measurable. Finally, we obtain that
\begin{equation*}
    \varphi(u_k,x^k_+)=M \left( |p_k(x^k_+)|-\alpha \right)_+ + \alpha \mnorm{u_k}- \dual{p_k}{u_k}
\end{equation*}
is $\F_{k+1}$-measurable.

We will discuss these assumptions in detail for the specific accelerated variants in Appendix~\ref{section: measurability} and for the SamplingOracle in Section~\ref{subsection: sampling oracle}, but briefly prove measurability of $u_{k,+}$ and thus cover the case of pure GCG updates, $u_{k+1}=u_{k,+}$. 

\begin{proposition} \label{prop:measofvk}
Assume that $u_k$ is $\F_k-\mathcal{W}^*_M$-measurable and $x^k_+$ as well as $L_k$ are $\F_{k+1}$-measurable. Then $u_{k,+}$ is $\F_{k+1}-\mathcal{W}^*_M$-measurable.
\end{proposition}
\begin{proof}
By construction, $\eta_k$ is $\F_{k+1}$-measurable. Consider the sets
\begin{equation*}
I^{\pm}_u= \set{z \in \D \st  \pm p_u(z) \geq \alpha}
\end{equation*}
as well as the mapping
\begin{equation*}
\chi \colon \mathcal{M}_M \times \D \to \R,~~\chi(u,x)= M\mathbbm{1}_{I^+_u}(x)-M\mathbbm{1}_{I^-_u}(x)= \begin{cases}
            M\sign(p_u(x))&\vert p_u(x)\vert\geq\alpha\\
            0&\text{else}
        \end{cases}.
\end{equation*}
Since the mapping $u \mapsto p_u$ is weak*-to-strong sequentially continuous, $\chi$ is $\mathcal{W}^*_M\otimes \mathcal{B}(\D) $-measurable using \cite[Theorem 8.2.9]{SetValuedAnalysis}. As a consequence, 
\begin{equation*}
\dual{\varphi}{u_{k,+}}= (1-\eta_k) \dual{\varphi}{u_k}+ \eta_k \chi(u_k,x^k_+) \varphi(x^k_+)
\end{equation*}
is $\F_{k+1}$-measurable for every $\varphi \in C(\D)$ and we conclude by the characterization of $\F_{k+1}-\mathcal{W}^*_M$ measurability.
\end{proof}
We have the following global convergence guarantee:

\begin{theorem} \label{thm:randomgcgsub}
    Let $\seq{u_k}$ be generated by Algorithm \ref{alg: RGCG}. Then we have
    \begin{equation}
        \Eprob\left[r_J(u_k)\right] \leq \frac{r_J(u_1)+\e_1}{1+ c_1(k-1) (r_J(u_1)+\e_1)},
    \end{equation}
where
\begin{equation*}
    c_1=\min\left\{ \frac{1}{18} \min\left\{\frac{1}{\e_1}, \frac{1}{4M^2L_b}\right\} , \frac{\Pcal}{4} \min\left\{\frac{1}{r_J(u_1)+\e_1}, \frac{1}{8M^2L_b} \right\}\right\}.
\end{equation*}
\end{theorem}
\begin{proof}
    For abbreviation, write $\mathcal{V}_k=r_J(u_k)+\e_k$. First-order descent \eqref{eq:firstorderLk} implies
    \begin{equation*}
        J(u_{k+1})- J(u_k) \leq J(u_{k,+})-J(u_k) \leq - \frac{\max\{\varphi(u_k, x^k_+),0\}}{2} \min\left\{1, \frac{\max\{\varphi(u_k, x^k_+),0\}}{4M^2L_b}\right\} 
    \end{equation*}
    and thus
    \begin{equation*}
        \mathcal{V}_{k+1}- \mathcal{V}_k \leq \begin{cases}
        - \frac{\varphi(u_k, x^k_+)}{2} \min\left\{1, \frac{\varphi(u_k, x^k_+)}{4M^2L_b}\right\} & \varphi(u_k,x^k_+) \geq \e_k \\ - \frac{\max\{\varphi(u_k, x^k_+),0\}}{2} \min\left\{1, \frac{\max\{\varphi(u_k, x^k_+),0\}}{4M^2L_b}\right\}- \frac{\e_k}{2} &\text{else}
    \end{cases}.
    \end{equation*}
    We make a case distinction. First, assume $r_J(u_k) \leq 2 \e_k $, i.e., the residual is small compared to the lazy tolerance. Then it holds $\mathcal{V}_k \leq 3 \e_k$. If $\varphi(u_k,x^k_+) \geq \e_k$, we have 
    \begin{equation*}
        \mathcal{V}_{k+1}- \mathcal{V}_k \leq - \frac{\e_k}{2} \min\left\{1, \frac{\e_k}{4M^2L_b}\right\} \leq - \frac{\e^2_k}{2} \min\left\{\frac{1}{\e_1}, \frac{1}{4M^2L_b}\right\} \leq - \frac{\mathcal{V}^2_k}{18} \min\left\{\frac{1}{\e_1}, \frac{1}{4M^2L_b}\right\}.
    \end{equation*}
    Otherwise, it holds
    \begin{equation*}
        \mathcal{V}_{k+1}- \mathcal{V}_k \leq - \frac{\e_k}{2} \leq- \frac{\e^2_k}{2 \e_1} \leq -\frac{\V^2_k}{18 \e_1}.
    \end{equation*}
    Hence, taking conditional expectations, we have
    \begin{equation*}
        \Eprob\left[ \mathcal{V}_{k+1}\st \F_{k}\right]-\mathcal{V}_k \leq - \frac{\mathcal{V}^2_k}{18} \min\left\{\frac{1}{\e_1}, \frac{1}{4M^2L_b}\right\}.
    \end{equation*}
    Now, let $r_J(u_k)> 2 \e_k$ hold. We note that on nice events, i.e., if
    \begin{equation*}
        |p_k(x^k_+)| \geq |p_k(x^k_O)| \geq \cnorm{p_k}- \frac{\e_k}{2M},
    \end{equation*}
    we obtain
    \begin{align*}
        \max\{\varphi(u_k,x^k_+),0\} &\geq M (|p_k(x^k_+)|-\alpha)_+ +q_k \geq M (\cnorm{p_k}-\e_k/2M-\alpha)_+ +q_k \\ &\geq  \Phi(u_k)-\e_k/2\geq \mathcal{V}_k-3\e_k/2 > \mathcal{V}_k/2  > \e_k,
    \end{align*}
    where the subadditivity of $(\cdot)_+$ as well as $r_J(u_k) \leq \Phi(u_k)$ and $\mathcal{V}_k > 3 \e_k$ are used in the second line.  
    Thus, again using the first-order descent, we arrive at
    \begin{equation*}
        \Eprob\left[ \mathcal{V}_{k+1}\st \F_{k}\right]-\mathcal{V}_k \leq -\frac{\Pcal\mathcal{V}_k}{4} \min\left\{1, \frac{\mathcal{V}_k}{8M^2L_b} \right\} \leq -\frac{\Pcal\mathcal{V}^2_k}{4} \min\left\{\frac{1}{\mathcal{V}_1}, \frac{1}{8M^2L_b} \right\}.
    \end{equation*}
    Abbreviating
    \begin{equation*}
        c_1=\min\left\{ \frac{1}{18} \min\left\{\frac{1}{\e_1}, \frac{1}{4M^2L_b}\right\} , \frac{\Pcal}{4} \min\left\{\frac{1}{\mathcal{V}_1}, \frac{1}{8M^2L_b} \right\}\right\},
    \end{equation*}
    combining both cases and taking expectations, we have
    \begin{equation*}
        \Eprob\left[ \mathcal{V}_{k+1}\right]-\Eprob\left[ \mathcal{V}_{k}\right] \leq- c_1 \Eprob\left[ \mathcal{V}^2_{k}\right] \leq - c_1 \Eprob\left[ \mathcal{V}_{k}\right]^2
    \end{equation*}
    for all $k$, where Jensen's inequality is used in the final inequality. A recursion argument, see, e.g., \cite[Section 2.2, Lemma 6]{Polyakbook}, yields
    \begin{equation*}
        \Eprob \left \lbrack r_J(u_k)\right \rbrack \leq \Eprob \left \lbrack \mathcal{V}_k\right \rbrack \leq \frac{\mathcal{V}_1}{1+ c_1(k-1) \mathcal{V}_1}.
    \end{equation*}
\end{proof}

Given a termination tolerance $0<$\texttt{TOL}$<\e_1$, a practical termination criterion for Algorithm~\ref{alg: RGCG} is $\e_k<\texttt{TOL}$. The following proposition justifies this by bounding the probability that $\e_k$ is small while $r_J(u_k)$ remains large.

\begin{proposition}\label{prop: termination}
    Fix $\bar{k}>1$ and run Algorithm~\ref{alg: RGCG} for a maximum of $\bar{k}$ iterations, where we exit the algorithm earlier if it holds $\e_k<\textup{\texttt{TOL}}$, $k\leq\bar k$, for a termination tolerance $\e_1>\textup{\texttt{TOL}}>0$. Let $\tau$ be the iteration at which the algorithm is exited. Then it holds 
    \begin{equation}
        \Pprob\left[\left(r_J(u_\tau)>3\textup{\texttt{TOL}}\right)\wedge\left(\e_\tau<\textup{\texttt{TOL}}\right)\right]\leq (\bar{k}-1)(1-\Pcal).
    \end{equation}
\end{proposition}
\begin{proof}
 Set
 \begin{equation*}
     \tau=\bar{k}\wedge\inf\set{\,k>1 \;|\; \e_k<\texttt{TOL}\,}.
 \end{equation*}
Then $\tau$ is a finite stopping time and $u_\tau$ is a valid expression.

    Similarly to the proof of Theorem~\ref{thm:randomgcgsub}, we obtain that $\vert p_k(x^k_{\operatorname{O}})\vert\geq\cnorm{p_k}-\e_k/2M$ implies $\Phi(u_k)\leq\varphi(u_k,x^k_{\operatorname{O}})+\e_k/2$ for all $k$. We know that $\e_\tau<\texttt{TOL}$ implies $\e_{\tau-1}<2\texttt{TOL}$ and $\varphi(u_{\tau-1},x^{\tau-1}_{\operatorname{O}})<\e_{\tau-1}$, so we can write
    \begin{align}
        \Pprob\left[\left(r_J(u_\tau)>3\textup{\texttt{TOL}}\right)\wedge\left(\e_\tau<\textup{\texttt{TOL}}\right)\right]&\leq\Pprob\left[\left(\Phi(u_{\tau-1})>3\texttt{TOL}\right)\wedge\left(\e_{\tau}<\texttt{TOL}\right)\right]\\
        &\leq\Pprob\left[\vert p_{\tau-1}(x^{\tau-1}_{\operatorname{O}})\vert<\cnorm{p_{\tau-1}}-\e_{\tau-1}/2M\right]\\
        &=\sum_{k>1}\Pprob\left[\left(\tau=k\right)\wedge\left(\vert p_{k-1}(x^{k-1}_{\operatorname{O}})\vert<\cnorm{p_{k-1}}-\e_{k-1}/2M\right)\right]\\
        &\leq\left(\bar{k}-1\right)\left(1-\Pcal\right).
    \end{align}
\end{proof}

\subsection{Randomized lazy sampling oracles} \label{subsec:lazyoracle}

Next, we introduce a randomized version of the lazy GCG ansatz. In this case, the $\H$-measurable random variable $x^k_{\operatorname{O}}$ is required to fulfill
\begin{equation}\label{eq:samplinglazy}
    \Pprob\left[ \left(\vert p_k(x^k_{\operatorname{O}})\vert\geq\cnorm{p_k}-\e_k/2M \right) \lor \left( \varphi(u_k, x^k_{\operatorname{O}}) \geq \e_k \right) \st \F_k\right]\geq\Pcal_k ~~\text{for all}~~k \geq 1,
\end{equation}
where, next to $\e_k$, the sampling probability $\mathcal{P}_k$ is also adapted throughout the iterations. Conceptually, this allows sequential sampling procedures to terminate early as soon as they have found a point $x^k_{\operatorname{O}}$ with $\varphi(u_k,x^k_{\operatorname{O}})\geq\e_k$, potentially saving computational costs. Once again, we postpone the construction of a suitable sampling oracle to Section~\ref{subsection: sampling oracle}.

In order to motivate the update mechanism for $\Pcal_k$, note that the threshold update $\e_{k+1}\leftarrow\e_k/2$ divides every run of the algorithm into a sequence of inner stages on which $\e_k$ stays constant and the per-iteration descent is bounded polynomially in $\e_k$; see the proof of Theorem \ref{thm:randomgcgsub}. Since $J$ is bounded from below, each of these inner segments is finite and followed by an $\e_k$ update. If iteration $k$ signals the end of an inner stage, i.e., $\varphi(u_k, x^k_+) < \e_k$, we distinguish two cases: good termination, i.e., it holds
\begin{equation} \label{eq:goodterm}
    \left(\left\vert p_k\left(x^k_+\right)\right\vert \geq \cnorm{p_{k}}-\e_k/2M \right) \land \left( \varphi\left(u_k, x^k_+\right) <  \e_k \right),
\end{equation}
and bad termination,
\begin{equation} \label{eq:badterm}
    \left(\left\vert p_k\left(x^k_+\right)\right\vert<\cnorm{p_k}-\e_k/2M \right) \land \left( \varphi\left(u_k,x^k_+\right) <  \e_k \right).
\end{equation}
In the first case, we readily obtain
\begin{equation} \label{eq:pointres}
r_J(u_k)\leq\Phi(u_k) \leq \frac{3}{2} \e_k.
\end{equation}
In the second, no pointwise control of $\Phi(u_k)$ in terms of $\e_k$ is possible. Conditional on $\F_k$, note that \eqref{eq:badterm} occurs with probability at most $1-\Pcal_k$. Hence, we will choose an $\F_k$-measurable $\Pcal_k \in (0,1)$ such that an estimate similar to \eqref{eq:pointres} holds in expectation.   

More in detail, within each inner stage, i.e., $\varphi(u_k,x^k_+)\geq\e_k$, we perform trivial updates $\e_{k+1}=\e_k$ and $\Pcal_{k+1}=\Pcal_k$, while at the end of each inner stage, we require that $\e_{k+1}$ and $\Pcal_{k+1}$ satisfy
\begin{gather}\label{eq: eps and Pcal for lazy}
    \e_{k+1}=\frac{\e_k}{2}\quad\text{and}\quad 1>\Pcal_{k+1}\geq\max\left\{\Pcal_k\,,\,\left(1-\frac{\e_{k+1}}{2\lfloor\L_{k+1}\rfloor r_J(u_{k+1})}\right)_+\right\},\\
    \text{where}\quad\L_{k+1}=1+\frac{2r_J(u_{k+1})}{\e_{k+1}}\max\left\{1,\frac{4M^2L_b}{\e_{k+1}}\right\}
\end{gather}
for some fixed $\Pcal_0\in(0,1)$. Here, $\L_{k+1}$ denotes a pessimistic bound on the length of the subsequent inner stage, while $\e_1$ is some constant with $r_J(u_1)\leq 4\e_1$. With such a choice of $\Pcal_{k+1}$, it holds $\Pcal_{k+1}\geq\Pcal_k$ and
\begin{equation}\label{eq: Pcal lazy inequality}
    \frac{3}{2}\e_{k+1}\left(1-\lfloor\L_{k+1}\rfloor(1-\Pcal_{k+1})\right)_++r_J(u_{k+1})\min\left\{1,\lfloor\L_{k+1}\rfloor(1-\Pcal_{k+1})\right\}\leq2\e_{k+1}.
\end{equation}

The resulting algorithm is summarized in Algorithm \ref{alg: RLGCG} and, just like RGCG, it is a descent algorithm. In practice, we do not know the value of $r_J(u_k)$, but we know that $r_J(u_k)\leq r_J(u_1)\leq4\e_1$ and $r_J(u_k)\leq J(u_k)+c_{\operatorname{low}}$ for all $k$. Thus, for a practical implementation, we can always set
\begin{gather}\label{eq: practical eps and Pcal for lazy}
    \Pcal_{k+1}=\max\left\{\Pcal_k\,,\,\left(1-\frac{\e_{k+1}}{2\lfloor\tilde\L_{k+1}\rfloor\min\{J(u_{k+1})+c_{\operatorname{low}},4\e_1\}}\right)_+\right\},\\
    \text{where}\quad\tilde\L_{k+1}=1+\frac{2\min\{J(u_{k+1})+c_{\operatorname{low}},4\e_1\}}{\e_{k+1}}\max\left\{1,\frac{4M^2L_b}{\e_{k+1}}\right\}.
\end{gather}
This choice of $\Pcal_k$ is clearly $\F_k$-measurable. More generally, in this subsection, we make the same measurability assumptions as in the previous one.

The termination criterion discussed in Proposition~\ref{prop: termination} holds identically in this setting, with the probability statement of the proposition becoming
\begin{equation}
    \Pprob\left[\left(r_J(u_\tau)>3\textup{\texttt{TOL}}\right)\wedge\left(\e_\tau<\textup{\texttt{TOL}}\right)\right]\leq (\bar{k}-1)(1-\Pcal_1).
\end{equation}


\begin{algorithm}
    \caption{Randomized Lazified Generalized Conditional Gradient (RLGCG)}
    \label{alg: RLGCG}
    \SetKw{Break}{break}
    \KwIn{Sparse measure $u_1$, threshold $\e_1>0$ with $r_J(u_1)\leq 4\e_1$, probability $\Pcal_1$ that satisfies \eqref{eq: eps and Pcal for lazy}, and a $\operatorname{SamplingOracle}$ that satisfies \eqref{eq:samplinglazy}.}
    \For{$k=1,2,\cdots$}{
        $x^k_{\operatorname{O}}\leftarrow\operatorname{SamplingOracle}(p_k, \e_k, \Pcal_k)$\\
        Choose $x^k_+$ with $\vert p_{k}(x^k_+)\vert\geq \vert p_{k}(x^k_{\operatorname{O}})\vert$\\
        $v_{k}\leftarrow\begin{cases}
            M\sign(p_{k}(x^k_+))\delta_{x^k_+},&\vert p_k(x^k_+)\vert\geq\alpha\\
            0&\text{else}
        \end{cases}$\\
        $\eta_{k}\leftarrow\min\left\{1,\frac{\max\{\varphi(u_k, x^k_+),0\}}{4M^2L_k}\right\}$ with \eqref{eq:firstorderLk}\\
        $u_{k,+}\leftarrow (1-\eta_{k})u_{k}+\eta_{k}v_{k}$\\
        Choose $u_{k+1}$ with $J(u_{k+1})\leq J(u_{k,+})$\label{line: improve coef}\\
        \If{$\varphi(u_{k},x^k_+)<\e_k$}{
            Update $\e_{k+1}$ and $\Pcal_{k+1}$ according to \eqref{eq: eps and Pcal for lazy}
        }
        \Else{
            $\e_{k+1}\leftarrow \e_k$ \\
            $\mathcal{P}_{k+1}\leftarrow \mathcal{P}_k$
        }
    }    
\end{algorithm}

Due to the relaxation of the sampling oracle, its worst-case convergence rate is slightly worse compared to Theorem \ref{thm:randomgcgsub}.

\begin{theorem} \label{thm:lazyrandomgcgsub}
    Let $\seq{u_k}$ be generated by Algorithm \ref{alg: RLGCG}. Then it holds
    \begin{equation} \label{eq:raterlgcg}
        \Eprob\left[r_J(u_k)\right] \leq \frac{C_{\operatorname{RLGCG}}}{\sqrt{k}}~~\text{for all}~~k \geq 1
    \end{equation}
    and some $C_{\operatorname{RLGCG}}>0$.
\end{theorem}
\begin{proof}
As explained above, we start by splitting the run of Algorithm \ref{alg: RLGCG} into a sequence of smaller inner stages during which $\e_k$ is not decreased, i.e., we have $\e_{k+1}=\e_k$. More in detail, we define $\N$-valued stochastic processes
    \begin{equation*}
        \mathcal{S}_k= 1+\sum^{k-1}_{n=1} \mathbbm{1}_{(-\infty,0)}(\varphi(u_n,x^n_+)-\e_n)~~\text{and}~~\mathcal{I}_{\ell}= \min\left\{\,k\;|\;\mathcal{S}_k=\ell,~k \geq 1\,\right\},
    \end{equation*}
    where the random variable $\mathcal{I}_{\ell}$ gives the index at which the $\ell$-th inner stage begins. Note that $\mathcal{S}_k$ is adapted to the filtration $\F_k$ and $\mathcal{I}_{\ell}$, for each $\ell\geq1$, is a stopping time for $\F_k$, because
    \begin{equation*}
        \mathcal{I}_{\ell} \leq k~~ \Leftrightarrow~~ \mathcal{S}_k \geq \ell ~~\text{for all}~~ k \geq 1.
    \end{equation*}
    By $\F_{\I_\ell}$, we refer to the stopped $\sigma$-algebra associated with $\mathcal{I}_{\ell}$. 
    
    In the following, we show that every $\mathcal{I}_{\ell}$ is pathwise bounded. As a consequence, $\e_{\I_\ell}=2^{1-\ell}\e_1$ always exists and is deterministic, and $u_{\mathcal{I}_{\ell}}$ and $x_{\I_\ell}^{\operatorname{O}}$ are well-defined, $\F_{\I_\ell}$- and $\F_{\I_{\ell+1}}$-measurable random variables, respectively. Finally, we show that
    \begin{gather}
        \Eprob\left[r_J(u_{\mathcal{I}_{\ell+1}})\right]\leq4\e_{\I_{\ell+1}},~~ \I_{\ell+1}-\I_\ell\leq\L_{\I_\ell}~~\text{for}~~\L_{\I_\ell}=1+\frac{2r_J(u_{\I_\ell})}{\e_{\I_\ell}}\max\left\{1,\frac{4M^2L_b}{\e_{\I_\ell}}\right\},\\\text{and}~~\Eprob\left[\L_{\I_\ell}\right]\leq1+8\max\left\{1,\frac{4M^2L_b}{\e_{\I_\ell}}\right\}
    \end{gather}
    for every $\ell \geq 1$. From this, we conclude the claimed convergence rate.
    
    We proceed inductively. Let $\ell=1$. By assumption, $u_1$, $\L_1$, and $\mathcal{I}_1$ are deterministic, and we have
    \begin{equation*}
        \Eprob\left[r_J\left(u_{\mathcal{I}_{1}}\right)\right]=r_J\left(u_{\I_1}\right) \leq 4\e_{\I_1},~~\mathcal{I}_1=1.
    \end{equation*} For every $\mathcal{I}_{1} \leq k < \mathcal{I}_2-1$, we have 
    \begin{equation*}
        \varphi\left(u_k, x^k_+\right) \geq \e_{\I_1}.
    \end{equation*}
    First-order descent and monotonicity of $r_J(u_k)$ thus imply
    \begin{align}
        r_J(u_{\I_1}) &\geq J(u_{\I_1})-J(u_{\mathcal{I}_{2}-1})=\sum_{k\geq1}\mathds{1}_{\{\I_1\leq k<\I_2-1\}}(k)\left(J(u_{k})-J(u_{k+1})\right) \\ &\geq \sum_{k\geq1}\mathds{1}_{\{\I_1\leq k<\I_2-1\}}(k) \frac{\max\set{\varphi\left(u_k, x^k_+\right),0}}{2} \min\left\{1, \frac{\max\set{\varphi\left(u_k, x^k_+\right),0}}{4M^2L_b}\right\}  \\ & \geq (\mathcal{I}_2-\mathcal{I}_1-1) \frac{\e_{\I_1}}{2} \min\left\{1, \frac{\e_{\I_1}}{4M^2L_b}\right\},
    \end{align}
    and
    \begin{equation*}
        \mathcal{I}_2-\mathcal{I}_1 \leq 1+ \frac{2r_J(u_{\I_1})}{\e_{\I_1}} \max\left\{1, \frac{4M^2L_b}{\e_{\I_1}}\right\}=\L_{\I_1},
    \end{equation*}
    and finally
    \begin{equation}
        \Eprob\left[\L_{\I_1}\right]\leq 1+ 8\max\left\{1, \frac{4M^2L_b}{\e_{\I_1}}\right\},
    \end{equation}
    where, for the case $\ell=1$ exclusively, the last statement also holds without the expected value because $r_J(u_1)\leq4\e_1$. In particular, $\mathcal{I}_2$ is almost surely finite and $u_{\mathcal{I}_2}$ and $x_{\I_2}^{\operatorname{O}}$ are well-defined random variables. 
    
    It remains to derive the bound on $r_J(u_{\mathcal{I}_{2}})$. For this purpose, we start by defining the event
    \begin{equation*}
        \bar{\mathcal{E}}= \set{ \left(\left\vert p_{\mathcal{I}_{2}-1}\left(x^{\mathcal{I}_{2}-1}_+\right)\right\vert<\cnorm{p_{\mathcal{I}_{2}-1}}-\e_{\I_1}/2M \right) \land \left( \varphi\left(u_{\mathcal{I}_{2}-1}, x^{\mathcal{I}_{2}-1}_+\right) < \e_{\I_1} \right)},
    \end{equation*}
    the complement of which is given by
    \begin{equation*}
        \bar{\mathcal{E}}^c=\set{ \left(\left\vert p_{\mathcal{I}_{2}-1}\left(x^{\mathcal{I}_{2}-1}_+\right)\right\vert \geq \cnorm{p_{\mathcal{I}_{2}-1}}-\e_{\I_1}/2M \right) \land \left( \varphi\left(u_{\mathcal{I}_{2}-1}, x^{\mathcal{I}_{2}-1}_+\right) <\e_{\I_1} \right)}.
    \end{equation*}
    Moreover, for every $k\geq\I_1$, set
    \begin{equation*}
        \E_+^k= \set{ \left(\left\vert p_k\left(x^k_+\right)\right\vert<\cnorm{p_k}-\e_{k}/2M \right) \land \left( \varphi\left(u_k,x^k_+\right) <\e_{k} \right)},
    \end{equation*}
    for which we have
    \begin{equation*}
        \E_+^k \subset \E^k_{\operatorname{O}}= \set{ \left(\left\vert p_k\left(x^k_{\operatorname{O}}\right)\right\vert<\cnorm{p_{k}}-\e_{k}/2M \right) \land \left( \varphi\left(u_k,x^k_{\operatorname{O}}\right) <\e_{k} \right)}
    \end{equation*}
    because $|p_k(x^k_+)| \geq |p_k(x^k_{\operatorname{O}})|$. According to the sampling condition \eqref{eq:samplinglazy}, it holds
    \begin{equation*}
        \Pprob\left[ \E^k_{\operatorname{O}} \st\F_k\right]\leq1-\Pcal_k\leq 1- \Pcal_{\I_1}~~\text{for all}~~k\geq\I_1.    
    \end{equation*}
    Similar to the proof of Theorem \ref{thm:randomgcgsub}, we further have
    \begin{equation*}
        \left(\left\vert p_k\left(x^k_+\right)\right\vert\geq \cnorm{p_k}-\e_k/2M \right) \land \left( \varphi\left(u_k,x^k_+\right) < \e_{k} \right) \Rightarrow  \Phi(u_k) \leq \frac{3}{2}\e_{k}.
    \end{equation*}
    As a consequence, we deduce 
    \begin{equation*}
        r_J(u_{\mathcal{I}_{2}-1}) \leq \Phi(u_{\mathcal{I}_{2}-1}) \leq \frac{3}{2} \e_{\I_1}~~\text{on}~~\bar{\mathcal{E}}^c ~~\text{and}~~r_J(u_{\mathcal{I}_{2}-1}) \leq r_J(u_{\I_1})~~\text{everywhere}
    \end{equation*}
    by definition and monotonicity of $J(u_k)$. In particular, we can always write $\Eprob\left[r_J(u_{\mathcal{I}_{2}-1}) \st \F_{\I_1} \right]\leq r_J(u_{\I_1})$, while, in the case that $r_J(u_{\I_1})\geq3\e_{\I_1}/2$, a sharper estimate is given by
    \begin{equation}
        \Eprob\left[r_J(u_{\mathcal{I}_{2}-1}) \st \F_{\I_1} \right]\leq\Pprob\left[\bar\E^c\st\F_{\I_1}\right]\frac{3}{2}\e_{\I_1}+\Pprob\left[\bar\E \st\F_{\I_1}\right]r_J(u_{\I_1}).
    \end{equation}
    Putting both expressions together, we can estimate
    \begin{equation*}
        \Eprob\left[r_J(u_{\mathcal{I}_{2}-1}) \st \F_{\I_1} \right] \leq \left(1-\tilde\Pcal \right) \frac{3}{2} \e_{\I_1}+ \tilde\Pcal r_J(u_{\I_1})
    \end{equation*}
    for any $1 \geq \tilde\Pcal\geq\Pprob\left[ \bar{\mathcal{E}} \st \F_{\I_1} \right]$. We compute
    \begin{align*}
        \Pprob\left[ \bar{\mathcal{E}} \st \F_{\I_1} \right]&= \sum_{k\geq1}\mathds{1}_{\{\I_1\leq k\}}\Pprob\left[ \E_+^k \cap \set{\mathcal{I}_2=k+1} \st\F_{\I_1}\right]\leq \sum_{k\geq1}\mathds{1}_{\{\I_1\leq k<\I_1+\lfloor\L_{\I_1}\rfloor\}} \Pprob\left[ \E_+^k \st\F_{\I_1} \right] \\
        &\leq  \sum\mathds{1}_{\{\I_1\leq k<\I_1+\lfloor\L_{\I_1}\rfloor\}} \Pprob\left[ \E^k_{\operatorname{O}} \st \F_{\I_1} \right]=\sum_{k\geq1}\mathds{1}_{\{\I_1\leq k<\I_1+\lfloor\L_{\I_1}\rfloor\}}\Eprob\left[\Pprob\left[ \E^k_{\operatorname{O}} \st \mathcal{F}_k\right] \st \F_{\I_1} \right] \\
        &\leq \lfloor\L_{\I_1}\rfloor \left(1- \mathcal{P}_{\I_1}\right), 
    \end{align*}
    where $\mathds{1}_{\{\I_1\leq k<\I_1+\lfloor\L_{\I_1}\rfloor\}}\Pprob\left[\E^k_{\operatorname{O}}\st\F_{\I_1}\right]=\mathds{1}_{\{\I_1\leq k<\I_1+\lfloor\L_{\I_1}\rfloor\}}\Eprob\left[\Pprob\left[\E^k_{\operatorname{O}}\st\F_k\right]\st\F_{\I_1}\right]$ follows from the fact that, for all events $A\in\F_{\I_1}$, we have
    \begin{align*}
        \Eprob\left[\mathds{1}_A\Eprob\left[\mathds{1}_{\E^k_{\operatorname{O}}}\mathds{1}_{\{\I_1\leq k<\I_1+\lfloor\L_{\I_1}\rfloor\}}\st\F_{\I_1}\right]\right]&=\Eprob\left[\mathds{1}_A\mathds{1}_{\E^k_{\operatorname{O}}}\mathds{1}_{\{\I_1\leq k<\I_1+\lfloor\L_{\I_1}\rfloor\}}\right]\\
        &=\Eprob\left[\mathds{1}_{A\cap\{k\geq\mathcal{I}_1\}}\Eprob\left[\mathds{1}_{\E^k_{\operatorname{O}}}\mathds{1}_{\{\I_1\leq k<\I_1+\lfloor\L_{\I_1}\rfloor\}}\st\F_k\right]\right]\\
        &=\Eprob\left[\mathds{1}_A\Eprob\left[\mathds{1}_{\E^k_{\operatorname{O}}}\mathds{1}_{\{\I_1\leq k<\I_1+\lfloor\L_{\I_1}\rfloor\}}\st\F_k\right]\right]\\
        &=\Eprob\left[\mathds{1}_A\Eprob\left[\Eprob\left[\mathds{1}_{\E^k_{\operatorname{O}}}\mathds{1}_{\{\I_1\leq k<\I_1+\lfloor\L_{\I_1}\rfloor\}}\st\F_k\right]\st\F_{\I_1}\right]\right],
    \end{align*}
    where we use $\{\I_1\leq k<\I_1+\lfloor\L_{\I_1}\rfloor\},A\cap\{k\geq\mathcal{I}_1\}\in\F_k$ by definition of $\F_{\I_1}$. In summary, we thus have
    \begin{align*}
        \Eprob\left[r_J(u_{\mathcal{I}_{2}})\st\F_{\I_1}\right] \leq (1-\lfloor\L_{\I_1}\rfloor(1-\Pcal_1))_+ \frac{3}{2} \e_{\I_1} +\min\{\lfloor\L_{\I_1}\rfloor(1-\Pcal_1),1\}r_J(u_{\I_1}) \leq2\e_{\I_1}=  4 \e_{\I_2},
    \end{align*}
    where the last inequality follows from \eqref{eq: Pcal lazy inequality}. The same arguments yield
    \begin{equation*}
        \Eprob\left[r_J\left(u_{\mathcal{I}_{\ell}}\right)\right] \leq 4 \e_{\I_\ell}=2^{3-\ell} \e_1,~~\Eprob\left[\mathcal{I}_{\ell+1}-\mathcal{I}_{\ell}\right]\leq\Eprob\left[\L_{\I_\ell}\right]\leq 1+ 8\max\left\{1, 2^{\ell-1} \frac{4M^2L_b}{\e_1}\right\}
    \end{equation*}
    for every $\ell \geq 1 $ by the induction step.
    
    Now, given an arbitrary $\epsilon>0$ and $k \geq 1$, we have
    \begin{equation*}
        \Eprob\left[r_J\left(u_{\mathcal{I}_{\ell(\epsilon)}}\right)\right] \leq \epsilon~~\text{for}~~ \ell(\epsilon)= \max\left\{
        1,\,
        \left\lceil
        3+\log_2\left(\frac{\varepsilon_1}{\epsilon}\right)
        \right\rceil
        \right\}
    \end{equation*}
    and estimate
    \begin{align*}
        \Eprob\left[\mathcal{I}_{\ell(\epsilon)} \right]&= 1+\sum^{\ell(\epsilon)-1}_{\ell=1} \Eprob\left[ \mathcal{I}_{\ell+1}-\mathcal{I}_{\ell} \right]  \leq\ell(\epsilon)+ 8 \sum^{\ell(\epsilon)-1}_{\ell=1}\max\left\{1, 2^{\ell-1} \frac{4M^2L_b}{\e_1}\right\} \\ & \leq \ell(\epsilon)-1+C_1+ \frac{32M^2L_b}{\e_1}\sum^{\ell(\epsilon)-1}_{\ell=1}2^{\ell-1} \leq
        \ell(\epsilon)+C_1+ \frac{32M^2L_b}{\e_1} 2^{\ell(\epsilon)-1} \leq C_2+ \frac{C_3}{\epsilon}
    \end{align*}
    for some constants $C_1, C_2, C_3 >0$. Noting that $r_J(u_k) \leq r_J(u_1)$ as well as
    \begin{equation*}
        r_J(u_k) \leq r_J\left(u_{\mathcal{I}_{\ell(\epsilon)}}\right)~~\text{if}~~k \geq \mathcal{I}_{\ell(\epsilon)},
    \end{equation*}
    we obtain
    \begin{align*}
        \Eprob\left\lbrack r_J(u_{k}) \right \rbrack &\leq \Eprob\left\lbrack r_J\left(u_{\mathcal{I}_{\ell(\epsilon)}}\right) \right \rbrack + r_J(u_1) \Pprob\left\lbrack \mathcal{I}_{\ell(\epsilon)}>k \right \rbrack  \leq \epsilon+ r_J(u_1)\frac{\Eprob\left[ \mathcal{I}_{\ell(\epsilon)} \right]}{k} \\ &\leq \epsilon+ r_J(u_1) \left( \frac{C_2}{k}+ \frac{C_3}{\epsilon k} \right)
    \end{align*}
    by Markov's inequality. Optimizing the right-hand side over $\epsilon$ finally yields \eqref{eq:raterlgcg}.
\end{proof}

\subsection{Single-sample oracles} \label{subsec:singlesample}

Before proceeding to the discussion of accelerated variants of GCG in the following section, we briefly discuss single-sample oracles as considered in \cite{decastro2026fastspawnprunefspglobal} and combine them with the GCG update. In other words, we consider updates of $v_k$, $\eta_k$, and $u_{k}$ according to \eqref{eq:stepsizechoiceKL} and
\begin{equation} \label{eq:updatesingle}
J(u_{k+1}) \leq J(u_{k,+}),~~u_{k,+}=u_k+ \eta_k (v_k-u_k),~~|p_k(x^k_+)| \geq |p_k(x^k_{\operatorname{O}})|,
\end{equation}
while the oracle random variables $x^k_{\operatorname{O}}$ are i.i.d. and have the following property: there is a $C_{\operatorname{uni}}>0$ with
\begin{equation} \label{eq:alfohrs}
C_{\operatorname{uni}} R^d \leq \Pprob\left  \lbrack x^k_{\operatorname{O}} \in B_R(x) \cap \D\right \rbrack~~\text{for all}~~0 \leq R \leq \operatorname{diam} \D~~\text{and}~~x\in\D.
\end{equation}
This holds, for instance, when $x^k_{\operatorname{O}}\sim\operatorname{Unif}(\D)$ and $\D$ is a Lipschitz domain.

\begin{theorem}\label{thm:sublinearsinglesample}
Assume that $\seq{u_k}$ is generated according to \eqref{eq:updatesingle}, where the $x^k_{\operatorname{O}}$ are i.i.d. and satisfy \eqref{eq:alfohrs}. Assume $r_J(u_1)>0$. Then we have
\begin{equation*}
\Eprob \left \lbrack r_J(u_{k}) \right \rbrack \leq r_J(u_1)\left( \frac{1}{1+c_2 r_J(u_1)^{d+1}(d+1)(k-1) }\right)^{\frac{1}{d+1}}\leq \frac{C_{\operatorname{single}}}{k^{1/(d+1)}}~~\text{for all}~~k \geq 1,
\end{equation*}
where
\begin{equation*}
C_{\operatorname{single}}=\max\left\{r_J(u_1),1, c_2^{-1}\right\},~~    c_2=\frac{C_{\operatorname{uni}}}{2^{d+3}M^dL^d_p}  \min \left\{\frac{1}{r_J(u_1)}, \frac{1}{4M^2 L_b}\right\},~~\operatorname{Lip}(p_k) \leq L_p
\end{equation*}
for all $k \geq 1$ and $L_p$ is chosen large enough.
\end{theorem}
\begin{proof}
Again, we start by noting that $\seq{J(u_k)}$ is decreasing, i.e., $\seq{u_k} \subset E_J(u_1) $ and thus $\mnorm{u_k} \leq M$ for all $k \geq 1$.
We start by proving the existence of a constant $L_p >0$ such that $\operatorname{Lip}(|p_k|) \leq L_p$ for $k \geq 1$. Indeed, we have
\begin{equation*}
 \operatorname{Lip}(|p_k|) \leq \operatorname{Lip}(p_k) \leq    \|p_k\|_{\operatorname{Lip}} \leq \|K_*\|_{Y, \operatorname{Lip}(\D)} \sup_{u \in E_J(u_1)} \|\nabla F(Ku)\|_Y,
\end{equation*}
where we note that the right-hand side is finite because $E_J(u_1)$ is weakly* sequentially compact and $K$ is sequentially weak*-to-strong continuous. 

As before, first-order descent as well as the selection of $x^k_+$ ensures
\begin{align*}
r_J(u_{k+1})-r_J(u_k) &\leq - \frac{\max\{\varphi(u_k, x^k_+),0\}}{2} \min\left\{1, \frac{\max\{\varphi(u_k, x^k_+),0\}}{4M^2L_k}\right\} \\ & \leq - \frac{\max\{\varphi(u_k, x^k_{\operatorname{O}}),0\}}{2} \min\left\{1, \frac{\max\{\varphi(u_k, x^k_{\operatorname{O}}),0\}}{4M^2L_b}\right\}. 
\end{align*}
By standard arguments and Assumption \ref{ass:functions}, we find an $\F_k$-measurable random variable $\widehat{x}^k$ such that $|p_k(\widehat{x}^k)|=\cnorm{p_k}$ almost surely. Now, given $0 \leq  R \leq \operatorname{diam} \D $, it holds
\begin{equation*}
  0 \leq \cnorm{p_k}- |p_k(x)| \leq L_p \|x-\widehat{x}^k\|,~~\text{i.e.,}~~|p_k(x)| \geq \cnorm{p_k}-L_p R
\end{equation*}
as well as
\begin{equation*}
\max\{\varphi(u_k,x),0\} \geq \Phi(u_k)- ML_p R ~~\text{for all}~~x \in B_R(\widehat{x}_k) \cap \D.
\end{equation*}
Assuming
\begin{equation*}
    L_p \geq \frac{r_J(u_1)}{2M \operatorname{diam} \D},
\end{equation*}
we set
\begin{equation*}
    R_k= \min \left\{ \frac{\Phi(u_k)}{2ML_p}, \operatorname{diam} \D \right\} \geq \frac{r_J(u_k)}{2 M L_p},
\end{equation*}
due to
\begin{equation*}
 \frac{r_J(u_k)}{2 M L_p} \leq   \frac{\Phi(u_k)}{2ML_p} ,~~\frac{r_J(u_k)}{2 M L_p} \leq \frac{r_J(u_1)}{2 M L_p} \leq \operatorname{diam} \D. 
\end{equation*}
We conclude
\begin{equation*}
\Pprob \left \lbrack \varphi(u_k, x^k_{\operatorname{O}}) \geq \frac{\Phi(u_k)}{2} \st \F_k \right \rbrack \geq \Pprob \left \lbrack
x^k_{\operatorname{O}} \in B_{R_k}(\widehat{x}^k) \cap \D\st \F_k \right \rbrack \geq C_{\operatorname{uni}} R^d_k .
\end{equation*}
Integrating the descent inequality, as well as recalling $r_J(u_k) \leq \Phi(u_k)$, we thus have
\begin{align*}
\Eprob \left \lbrack r_J(u_{k+1}) \st \F_k \right \rbrack  &\leq r_J(u_k)- \frac{C_{\operatorname{uni}}}{8}R^d_k  r_J(u_k)^2 \min \left\{\frac{1}{r_J(u_1)}, \frac{1}{4M^2 L_b}\right\} \\
& \leq r_J(u_k)- \frac{C_{\operatorname{uni}}}{2^{d+3}M^dL^d_p} r_J(u_k)^{d+2} \min \left\{\frac{1}{r_J(u_1)}, \frac{1}{4M^2 L_b}\right\}
\\ & = r_J(u_k)- c_2r_J(u_k)^{d+2},
\end{align*}
where we abbreviate
\begin{equation*}
    c_2=\frac{C_{\operatorname{uni}}}{2^{d+3}M^dL^d_p}  \min \left\{\frac{1}{r_J(u_1)}, \frac{1}{4M^2 L_b}\right\}.
\end{equation*}
Again, taking expectations and using Jensen's inequality, we obtain
\begin{equation*}
    \Eprob\left[r_J(u_{k+1})\right]\leq\Eprob\left[r_J(u_k)\right]-c_2\Eprob\left[r_J(u_k)\right]^{d+2}.
\end{equation*}
A recursion argument, see, e.g., \cite[Lemma 6]{Polyakbook}, yields
\begin{equation*}
\Eprob \left \lbrack r_J(u_{k}) \right \rbrack \leq r_J(u_1)\left( \frac{1}{1+c_2 r_J(u_1)^{d+1}(d+1)(k-1) }\right)^{\frac{1}{d+1}}~~\text{for all}~~k \geq 1
\end{equation*}
and thus the claimed statement due to
 \begin{equation*}
     r_J(u_1)\left( \frac{1}{1+c_2 r_J(u_1)^{d+1}(d+1)(k-1) }\right)^{\frac{1}{d+1}} \leq \frac{C_{\operatorname{single}}}{k^{1/(d+1)}} 
 \end{equation*}
 using $c_2 C_{\operatorname{single}} \geq 1$ as well as $r_J(u_1)^{-(d+1)} \geq C^{-(d+1)}_{\operatorname{single}} $.

\end{proof}

\section{Accelerated variants} \label{sec:acceleration}

In the following, we present randomized, accelerated point insertion algorithms based on the blueprint provided by Algorithms~\ref{alg: RGCG} and \ref{alg: RLGCG}. More in detail, we consider the (lazy) Primal-Dual-Active Point method (PDAP), see \cite{PieperKonstantin2021Lcoa, hnatiuk2025lazifyingpointinsertionalgorithms}, which relies on the full resolution of finite-dimensional, convex coefficient optimization problems, as well as a sliding-type method in the spirit of \cite{DenoyelleQuentin2020TsFa,hnatiuk2025lazifyingpointinsertionalgorithms} where both coefficients and positions are optimized via finitely many steps of a Newton method in every iteration.

For both methods, we present improved, asymptotic rates of convergence assuming that a suitable second-order condition holds; see Section \ref{subsec:secondorder}. In this regard, we will rely on a refined, deterministic analysis of the per-iteration descent of the respective methods, assuming that $r_J(u_k)$ is small enough. Subsequently, we argue that the latter holds with high probability for large $k$ by invoking Theorems~\ref{thm:randomgcgsub} and \ref{thm:lazyrandomgcgsub}. While these deterministic arguments are similar to those presented in \cite{hnatiuk2025lazifyingpointinsertionalgorithms}, assuming the exact resolution of finite-dimensional coefficient optimization problems allows us to derive stronger results, which are less reliant on the choice of hyperparameters; see also Remark \ref{rem:Hessianclustering}.

\subsection{No-gap second-order conditions} \label{subsec:secondorder}
In order to derive improved convergence rates, we will assume additional structural properties of the dual variable, comparable to \cite{ChizatLenaic2022Soom,Flinth25,PieperKonstantin2021Lcoa, wachsmuth2024nogapsecondorderconditionsminimization}.
For this purpose, consider the unique optimal dual variable $\bar{p} \in \C^{2,1}(\D)$ associated to Problem \eqref{eq: problem setting}, as well as a solution $\bar{u}$, i.e., we have
\begin{equation*}
   \supp \bar u \subset \set{x \in \D \st \bar p(x)=\pm \alpha},~~|\bar p(x)| \leq \alpha~~\text{on}~~\D. 
\end{equation*}
For abbreviation, set
\begin{equation*}
    \mathcal{I}_{\pm}= \set{x \in \D \st \bar p(x)=\pm \alpha} \setminus \supp \bar u_{\pm}.
\end{equation*}
\begin{assumption} \label{ass:dualvariable}
    Assume that:
    \begin{enumerate}[label=\textbf{B\arabic*}]
        \item $F$ is strongly convex in a neighborhood $\mathcal{N}(\bar{y})$ of $\bar{y}$. \label{item:strongconv}
        \label{ass:strongconv}
        \item We have
        \begin{equation*}
        \bar{\A}=\set{x \in \D \st  |\bar p(x)|= \alpha}=\{\bar x_j\}^{\bar N}_{j=1} \subset \operatorname{int}\D,~~  \mathcal{I}_{\pm}=\emptyset, ~~-\sign(\bar{p}(\bar{x}_j))\nabla^2\bar{p}(\bar{x}_j) \geq \theta \operatorname{Id}
        \end{equation*}
        for some $\theta>0$.
        \label{ass:isolated}
    \item The set $\left\{\kappa(\bar x_j)\right\}^{\bar N}_{j=1}$ is linearly independent. \label{ass:linearind}
    \end{enumerate}
\end{assumption}
We point out that Assumption \ref{ass:isolated} implies
\begin{equation*}
    \bar u=\sum^{\bar N}_{j=1} \bar \lambda_j \delta_{\bar x_j}~~\text{for some}~~\bar \lambda_j \neq 0,
\end{equation*}
and ensures the existence of a minimum separation distance $R>0$ with
\begin{equation} \label{eq:minsep}
    B_{2R}(\bar x_j) \subset \operatorname{int} \D ,~~\bar B_{2R}(\bar x_j) \cap \bar B_{2R}(\bar x_i)=\emptyset~~\text{for}~~i \neq j.
\end{equation}
For a radius $R'>0$, let us introduce $\D_{R'}=\cup_{j\leq\bar N}B_{R'}(\bar x_j)$. Moreover, extrapolating from \cite{wachsmuth2024nogapsecondorderconditionsminimization}, we note that these assumptions are essentially equivalent to quadratic growth of $J$ around $\bar u$ with respect to the Bounded Lipschitz norm,
\begin{equation}\label{def:bl}
     \|u\|_{\operatorname{BL}}= \min_{\substack{\eta,\nu \in \mathcal{M}^+(\D), \\\eta(\D)=\nu(\D)}} \left\lbrack W_1(\eta, \nu)+ \mnorm{u_+-\eta}+ \mnorm{u_- -\nu} \right \rbrack=\sup_{\|\psi\|_{\operatorname{Lip}}\leq 1} \dual{\psi}{u},
\end{equation}
where
\begin{equation*}
    W_1(\eta, \nu)=\min_{\gamma \in \Pi(\eta,\nu)} \int_{\D \times \D} |x-y|~ \dd \gamma(x,y)
\end{equation*}
with
\begin{equation*}
    \Pi(\eta, \nu)= \set{\,\gamma \in \mathcal{M}^+(\D \times \D)\st \pi^x_*(\gamma)=\eta,~\pi^y_*(\gamma)=\nu\;}
\end{equation*}
for marginals $\pi^x_*(\gamma)$ and $\pi^y_*(\gamma)$ of $\gamma$ denotes the usual Wasserstein-1 distance, and
\begin{equation*}
\|\psi\|_{\operatorname{Lip}}= \max\left\{ \cnorm{\psi}, \operatorname{Lip}(\psi) \right\},~~\operatorname{Lip}(\psi)=\sup_{\substack{x_1,x_2 \in \D \\ x_1 \neq x_2}} \frac{\psi(x_1)-\psi(x_2)}{|x_1-x_2|}   
\end{equation*}
is the Lipschitz norm. Let $\operatorname{Lip}(\D)$ be the space of Lipschitz functions on $\D$. 

\begin{theorem} \label{thm:quadKL}
Let \eqref{ass:strongconv}-\eqref{ass:isolated} hold. Then the following statements are equivalent:
\begin{itemize}
    \item Assumption \eqref{ass:linearind} holds.
    \item It holds
    \begin{equation*}
        J(u)-J(\bar u) \geq \frac{\theta_{\operatorname{BL}}}{2} \|u-\bar u\|_{\operatorname{BL}}^2~~\text{for all}~~\|u-\bar{u}\|_{\operatorname{BL}} \leq R_{\operatorname{BL}}
    \end{equation*}
    for some $\theta_{\operatorname{BL}},R_{\operatorname{BL}}>0$.
\end{itemize}
\end{theorem}
In particular, by convexity of $J$, $\bar u$ is the unique minimizer of \eqref{eq: problem setting}. Moreover, since $K$ is weak*-to-strong sequentially continuous and $K_* \colon Y \to \C^{2,1}(\D)$, this also implies additional structure for dual variables $p_u$ associated to measures with small residuals. These will play a major role in the following sections. The necessary technical results are summarized in Appendix~\ref{app:asymptotics}.

\subsection{Randomized, lazy Primal-Dual-Active Point methods}\label{section: rpdap}

First, we consider PDAP, which relies on exact coefficient optimization and updates a second variable, the active set $\A_k$, alongside $u_k$.  
More in detail, we obtain $u_{k+1}$ from solving 
\begin{equation} \label{eq:Ak1subprob}
    \min_{u \in \M{\D}} \left \lbrack F(Ku)+ \alpha G_{\mathcal{A}}(u) \right \rbrack \tag{$\mathfrak{P}_{\mathcal{A}}$}
\end{equation}
with
\begin{equation*}
\mathcal{A}=\mathcal{A}^+_k \coloneqq \mathcal{A}_k \cup \{x^k_+\}.
\end{equation*}
As outlined in Section \ref{section: problem setting}, this is equivalent to solving a finite-dimensional, convex minimization problem with an $\ell_1$-penalty by definition of the gauge function $G_{\mathcal{A}}$. Updating $\mathcal{A}_{k+1}=\supp u_{k+1}$, we thus have
\begin{equation*}
p_k(x)= \operatorname{sign}(p_k(x)) \alpha~~\text{on}~~\mathcal{A}_k,~~ \alpha \mnorm{u_k}- \dual{p_k}{u_k}=0,~~\Phi(u_k)=M\left(\cnorm{p_k}-\alpha \right)
\end{equation*}
for every $k>1$. In particular, we note that
\begin{equation*}
\supp \left( u_k+ \eta (v_k-u_k) \right) \subset \mathcal{A}^+_{k}~~\text{for all}~~\eta \in [0,1]
\end{equation*}
and thus $J(u_{k+1}) \leq J(u_{k,+})$ for $v_k$ and $u_{k,+}$ as in the previous section.

Similar to the deterministic, lazy version of PDAP presented in \cite{hnatiuk2025lazifyingpointinsertionalgorithms}, we support the global exploration of $\D$ via the sampling oracle with a local update mechanism to select $x^k_+$. For this purpose, and mimicking prior practical implementations, this is realized by performing a single Newton step for $p_k$ at every $x \in \mathcal{A}_k$, i.e., we set
\begin{equation*}
 \operatorname{Newt}_k(x)= \begin{cases}
     x- \nabla^2 p_k(x)^{-1} \nabla p_k(x)  &\operatorname{det}(\nabla^2 p_k(x)) \neq 0 , x- \nabla^2 p_k(x)^{-1} \nabla p_k(x) \in \D \\ x & \text{else},
 \end{cases},   
\end{equation*}
and choosing $x^k_+$ among these updated points as well as $x^k_{\operatorname{O}}$. 

The lazy algorithm is outlined in Algorithm~\ref{alg: RLPDAP}, while a non-lazy inexact algorithm can also be defined analogously by following the structure of Algorithm~\ref{alg: RGCG}. We will refer to the lazy and non-lazy algorithms as RLPDAP and RPDAP, respectively.   

\begin{algorithm}
    \caption{Randomized Lazy Primal-Dual Active Point (RLPDAP)}
    \label{alg: RLPDAP}
    \SetKw{Break}{break}
    \KwIn{Sparse measure $u_1$, threshold $\e_1>0$ with $r_J(u_1)\leq4\e_1$, probability $\Pcal_1$ that satisfies \eqref{eq: eps and Pcal for lazy}, and a $\operatorname{SamplingOracle}$ that satisfies \eqref{eq:samplinglazy}.}
    \For{$k=1,2,\cdots$}{
        $\mathcal{A}_{k}\leftarrow \supp u_{k}$\\
        $ x^k_{\operatorname{O}}\leftarrow\operatorname{SamplingOracle}(p_k, \e_k, \Pcal_k)$\\
        \If{$\A_k\neq\emptyset$}{
            Choose $x^k_{\operatorname{Newt}}\in\argmax_{\tilde x\in\left\{\operatorname{Newt}_k(x)\st x\in\A_k\right\}}\vert p_k(\tilde x)\vert$\label{line: pdap newt}\\
            Choose $x^k_+\in\argmax_{\tilde x\in\{x^k_{\operatorname{Newt}},x^k_{\operatorname{O}}\}}\vert p_k(\tilde x)\vert$\label{line: pdap x+}\\
        }
        \Else{
            $x^k_+\leftarrow x^k_{\operatorname{O}}$
        }
        Choose $u_{k+1}\in\argmin$\eqref{eq:Ak1subprob} with $\A=\A^+_{k}=\A_k\cup\{x^k_+\}$\\
       \If{$\varphi(u_{k},x^k_+)<\e_k$}{
            Update $\e_{k+1}$ and $\Pcal_{k+1}$ according to \eqref{eq: eps and Pcal for lazy}
        }
        \Else{
            $\e_{k+1}\leftarrow \e_k$ \\
            $\Pcal_{k+1}\leftarrow \Pcal_k$ \\
        }
        }   
\end{algorithm}


By construction, we have $|p_k(x^k_+)| \geq |p_k(x^k_{\operatorname{O}})|$ as well as $J(u_{k+1}) \leq J(u_{k,+})$, that is, Algorithm~\ref{alg: RLPDAP} fits into the frameworks presented in Section~\ref{section: algos}. The $\F_{k+1}$-measurability of the choice of $x^k_+$ and $u_{k+1}$ is discussed in Appendix~\ref{section: measurability}.  Consequently, Theorems~\ref{thm:randomgcgsub} and \ref{thm:lazyrandomgcgsub} apply to RPDAP and RLPDAP, respectively.

In the following, we show that, assuming the no-gap second-order condition, both algorithms yield linear objective decrease as soon as $r_J(u_k)$ is small enough. The proof proceeds similarly to \cite{PieperKonstantin2021Lcoa} and constructs an intermediate measure $u_k^{\eta_k}$ by locally modifying $u_k$ around $x^k_+$, instead of the global modification $u_{k,+}$ in Algorithms \ref{alg: RGCG} and \ref{alg: RLGCG}.

\begin{lemma} \label{lem:lineardecrease}
    Let Assumption \ref{ass:dualvariable} hold and let $(u_k)$ be a sequence generated by Algorithm~\ref{alg: RLPDAP}. Set $\bar\lambda_{\operatorname{min}}=\min_{j\leq\bar N}\vert\bar\lambda_j\vert$. Then there is a $\Delta>0$ such that 
    \begin{equation*}
        r_J(u_{k+1}) \leq \zeta r_J(u_{k}), ~~\text{where}~~\zeta= 1 -\min\left\{\frac{\bar\lambda_{\min}}{8M},\frac{\bar\lambda_{\min}^2 C_{\operatorname{QG}}}{256 L_{\nabla F} C_\kappa^2 M^3}\right\}\geq \frac{7}{8}
    \end{equation*}
    whenever $r_J(u_k) \leq \Delta$ and $k \geq 2$.
\end{lemma}
\begin{proof}
    Let $\Delta>0$ be so small that any $u_k$ with $r_J(u_k)\leq\Delta$ satisfies Propositions~\ref{prop:asymptitcs1}-\ref{prop:asymptotics3}, as well as Lemma~\ref{lem:Newtonresults}. Using the notation from those results, given such a $u_k$, let $\bar x^k_j$ be the unique local maximizer of $\vert p_k\vert$ on $B_{R'}(\bar x_j)$. Moreover, fix the order of the elements of $\bar\A$ and let $\bar\jmath_k\leq\bar N$ be the minimal index such that $\bar x^k_{\bar\jmath_k}$ is a global maximizer of $\vert p_k\vert$. By Proposition~\ref{prop:asymptitcs1} and Lemma~\ref{lem:Newtonresults}, any point $x\in\D$ with $\vert p_k(x)\vert\geq\vert p_k(x^k_{\operatorname{Newt}})\vert$ must be an element of $\D_{R'}$. Let $\hat\jmath_k\leq\bar N$ be such that $x^k_+\in B_{R'}(\bar x_{\hat \jmath_k})$. 
    
    Recall the decomposition $u_k=\sum_{j\leq\bar N}u_k^j$ from \eqref{eq: asymptotix decomposition} and define
    \begin{equation*}
        \widehat{v}_k= u_k^{\hat \jmath_k}(\D) \delta_{x^k_+}+ \sum^{\bar N}_{j=1,~j \neq \hat \jmath_k} u_k^j~~\text{with}~~\mnorm{\widehat{v}_k}=\left|u_k^{\hat \jmath_k}(\D)\right| + \sum^{\bar N}_{j=1,~j \neq \hat \jmath_k} \mnorm{u_k^j}=\mnorm{u_k}.
    \end{equation*}
    The measure $\widehat v_k$ transfers the entire mass of $u_k^{\hat\jmath_k}$ to the improved point $x^k_+$ while keeping the rest of $u_k$ unchanged. Given any $\eta \in [0,1]$, we set
    \begin{equation*}
        u_k^\eta= u_k+\eta(\widehat{v}_k-u_k),~~\text{where}~~\widehat{v}_k-u_k=u_k^{\hat \jmath_k}(\D) \delta_{x^k_+}-u_k^{\hat \jmath_k}. 
    \end{equation*}
    It is clear that $J(u_{k+1})\leq J(u_k^{\eta})$, and the standard first-order descent lemma implies
    \begin{equation*}
        J(u_{k+1})-J(u_k) \leq J(u_k^\eta)-J(u_k) \leq - \eta \left|u_k^{\hat \jmath_k}(\D)\right| \left(\left|p_k (x^k_+)\right|- \alpha  \right)  + \frac{\eta^2 L_{\nabla F}}{2} \|K(\widehat{v}_k-u_k)\|^2_Y,
    \end{equation*}
    where we use that
    \begin{align*}
        \dual{K_* \nabla F(K u_k)}{u_k^\eta-u_k}=\eta \dual{p_k}{u_k-\widehat{v}_k}=\eta\left|u_k^{\hat \jmath_k}(\D)\right|(\alpha-|p_k(x^k_+)|)  
    \end{align*}
    as well as
    \begin{equation*}
        \alpha \left( \mnorm{u_k^\eta}-\mnorm{u_k} \right) \leq \alpha \eta (\mnorm{\widehat{v}_k}-\mnorm{u_k})=0. 
    \end{equation*}

    Let $\bar\lambda_{\operatorname{min}}=\min_{j\leq\bar N}\vert\bar\lambda_j\vert$ and $\bar\lambda_{\operatorname{max}}=\max_{j\leq\bar N}\vert\bar\lambda_j\vert$. We estimate
    \begin{align*}  
        -\left|u_k^{\hat \jmath_k}(\D)\right|\left(\left|p_k(x^k_+)\right|-\alpha\right) \leq -\frac{\bar\lambda_{\operatorname{min}}}{2M} \Phi(u_k)+ 2\bar\lambda_{\operatorname{max}}\left(\left|p_k(\bar x^k_{\bar \jmath_k})\right| -\left|p_k(x^k_+)\right|\right).   
    \end{align*}    
    Given an arbitrary but fixed point $x \in \A^{\bar \jmath_k}_k$,
    \begin{align*}
        \left|p_k(\bar x^k_{\bar \jmath_k})\right|-|p_k(x^k_+)|&\leq \left|p_k(\bar x^k_{\bar \jmath_k})\right|-\left|p_k(\operatorname{Newt}_k(x))\right| \leq \frac{C_{\nabla^2p}}{2} \norm{\bar x^k_{\bar \jmath_k}-\operatorname{Newt}_k(x)}^2 \\
        &\leq \frac{C_{\nabla^2 p} (C_{\operatorname{Newt}}^{\operatorname{PDAP}})^2}{2} \norm{\bar x^k_{\bar \jmath_k}-x}^4 \leq  \frac{C_{\nabla^2p} (C_{\operatorname{Newt}}^{\operatorname{PDAP}})^2C^4_{\operatorname{\Delta_2}}}{2} r_J(u_k)\Phi(u_k)
    \end{align*}
    where in the second inequality we use Proposition~\ref{prop:asymptitcs1}, in the third we use Lemma~\ref{lem:Newtonresults}, and in the last we use Proposition~\ref{prop:asymptotics2} and $r_J(u_k)\leq \Phi(u_k)$.

    Now, assume that $\Delta$ was chosen so small that
    \begin{equation}
        \Delta\leq(4M C_{\nabla^2p} (C_{\operatorname{Newt}}^{\operatorname{PDAP}})^2C^4_{\operatorname{\Delta_2}}\bar\lambda_{\operatorname{max}}/\bar\lambda_{\operatorname{min}})^{-1}.  
    \end{equation}
    Then we have 
    \begin{equation*}
        r_J(u_{k+1})-r_J(u_k)=J(u_{k+1})-J(u_k) \leq -\eta \frac{\bar\lambda_{\operatorname{min}}}{4M} \Phi(u_k) + \frac{\eta^2L_{\nabla F}}{2} \|K(\widehat{v}_k-u_k)\|^2_Y.
    \end{equation*}
    It thus remains to estimate the final term. For this purpose, we again argue similarly to \cite{PieperKonstantin2021Lcoa} and note that
    \begin{equation*}
        \|K(\widehat{v}_k-u_k)\|_Y \leq C_{\kappa} |u^{\hat \jmath_k}_k(\D)| \max_{x \in \A^{\hat{\jmath}_k}_k} \norm{x-x^k_+} \leq  C_{\kappa} M \max_{x \in \A^{\hat{\jmath}_k}_k} \norm{x-x^k_+}, 
    \end{equation*}
    where $C_\kappa=\Vert\kappa\Vert_{\C^2(\D_R;Y)}$. For every $x \in \A^{\hat{\jmath}_k}_k $, we estimate
    \begin{align*}
        \norm{x-x^k_+} \leq \norm{x-\bar{x}^k_{\hat{\jmath}_k}}+ \norm{x^k_+-\bar{x}^k_{\hat{\jmath}_k}} &\leq \sqrt{\frac{2}{C_{\operatorname{QG}}}} \left( \sqrt{\left|p_k(\bar{x}^k_{\hat{\jmath}_k}) \right|-\alpha} + \sqrt{\left|p_k(\bar{x}^k_{\hat{\jmath}_k}) \right|-|p_k(x^k_+)|}\right) \\
        & \leq 2 \sqrt{\frac{2}{C_{\operatorname{QG}}M}} \sqrt{\Phi(u_k)},
    \end{align*}
    where we use $|p_k(x)|=\alpha$, $|p_k(x^k_+)| \geq \alpha$, and the constant $C_{\operatorname{QG}}>0$ from Proposition~\ref{prop:asymptitcs1}. We conclude
    \begin{equation*}
        \|K(\widehat{v}_k-u_k)\|^2_Y \leq  \frac{8C_{\kappa}^2 M}{C_{\operatorname{QG}}} \Phi(u_k)
    \end{equation*}
    by combining both estimates. In summary, we thus have
    \begin{equation*}
        r_J(u_{k+1})- r_J(u_k)\leq -\eta \frac{\bar\lambda_{\operatorname{min}}}{4M} \Phi(u_k) + \eta^2  \frac{4L_{\nabla F}C_{\kappa}^2 M}{C_{\operatorname{QG}}} \Phi(u_k)
    \end{equation*}
    for every $\eta \in[0,1]$.
    Minimizing the right-hand side over $\eta \in [0,1]$, we arrive at
    \begin{equation*}
        r_J(u_{k+1})-r_J(u_k)\leq-\min\left\{\frac{\bar\lambda_{\min}}{8M},\frac{\bar\lambda_{\min}^2 C_{\operatorname{QG}}}{256 L_{\nabla F} C_\kappa^2 M^3}\right\}\Phi(u_k).
    \end{equation*}
    Thus, using $r_J(u_k) \leq \Phi(u_k)$, after reordering,
    \begin{equation*}
        r_J(u_{k+1}) \leq \zeta r_J(u_{k}), ~~\text{where}~~\zeta= 1 -\min\left\{\frac{\bar \lambda_{\min}}{8M},\frac{\bar\lambda_{\min}^2 C_{\operatorname{QG}}}{256 L_{\nabla F} C_\kappa^2 M^3}\right\}\geq \frac{7}{8}. 
    \end{equation*}
\end{proof}
In order to derive convergence rates for the sequence $\seq{u_k}$ we further require the following auxiliary result.
\begin{lemma} \label{lem:locviaquad}
Let Assumption \ref{ass:dualvariable} hold and let $\theta_{\operatorname{BL}}$ be as in Theorem~\ref{thm:quadKL}. Then there is a $\Delta>0$ such that
\begin{equation*}
   \|u- \bar u\|_{\operatorname{BL}} \leq \sqrt{\frac{2}{\theta_{\operatorname{BL}}}} r_J(u)^{1/2} ~~\text{whenever}~~ r_J(u) \leq \Delta.
\end{equation*}
\end{lemma}
\begin{proof}
In perspective of Theorem \ref{thm:quadKL}, it suffices to show that there is a $\Delta$ such that
\begin{equation*}
   \|u- \bar u\|_{\operatorname{BL}} \leq R_{\operatorname{BL}} ~~\text{whenever}~~ r_J(u) \leq \Delta.
\end{equation*}
We argue by contradiction. Assume that there is a sequence $(u_n)$ with
\begin{equation*}
r_J(u_n) \leq \frac{1}{n}~~\text{but}~~ \|u_n-\bar u\|_{\operatorname{BL}} >R_{\operatorname{BL}}~~\text{for all}~~n\in \N. 
\end{equation*}
Since $\seq{J(u_n)}$ is bounded, we can extract a weak* convergent subsequence of $\seq{u_n}$, denoted by the same index, with limit $\tilde u \in \M{\D}$. Since $J$ is weak* lower semicontinuous, we conclude
\begin{equation*}
    0 \leq r_J(\tilde u) \leq \liminf_{n \rightarrow \infty} r_J(u_n)=0
\end{equation*}
and thus $\tilde{u}= \bar u$ by uniqueness of the minimizer of \eqref{eq: problem setting}. Since the weak* convergent subsequence was chosen arbitrarily, we have $u_n \weakstar \bar{u}$ on the whole sequence and thus
\begin{equation*}
\lim_{n \rightarrow \infty} \|u_n-\bar u\|_{\operatorname{BL}}=0,
\end{equation*}
see \cite[Theorem 3.2]{Hille21}, leading to a contradiction.
\end{proof}

We can now derive asymptotic linear convergence with high probability by relying on Markov's inequality.

\begin{theorem} \label{thm:asymptoticlinear}
    Let Assumption~\ref{ass:dualvariable} hold and let $\Delta>0$ be such that Lemmas~\ref{lem:lineardecrease} and \ref{lem:locviaquad} hold. Assume that $(u_k)$ is generated by Algorithm~\ref{alg: RLPDAP}. Then there are $C_{\operatorname{RLPDAP}}, \theta_{\operatorname{BL}}>0$ as well as $\zeta  \in [7/8,1)$ such that for every $\bar k\ge 2$ it holds
    \begin{equation} \label{eq:linearresults}
        r_J(u_{k+1}) \leq \zeta r_J(u_{k}),~~\|u_{k}-\bar u\|_{\operatorname{BL}} \leq \sqrt{\frac{2}{\theta_{\operatorname{BL}}}} \zeta^{\frac{k-\bar k}{2}} \Delta^{1/2}  ~~\text{for all}~~k \geq \bar k
    \end{equation}
    with probability at least
    \begin{equation*}
        \max\left\{1- \frac{C_{\operatorname{RLPDAP}}}{\Delta \sqrt{\bar k}}, 0\right\}.
    \end{equation*}
\end{theorem}
\begin{proof}
Given $\bar k \geq 2$, Markov's inequality yields
\begin{equation*}
    \Pprob\left[r_J(u_{\bar k})\leq\Delta\right]=1-\Pprob\left[r_J(u_{\bar k})>\Delta\right]\geq 1-\frac{\Eprob\left[r_J(u_{\bar{k}})\right]}{\Delta} \geq 1-\frac{C_{\operatorname{RLPDAP}}}{\Delta \sqrt{\bar k}},
\end{equation*}
for some $C_{\operatorname{RLPDAP}}$, by applying Theorem \ref{thm:lazyrandomgcgsub}. Since $r_J(u_k)$ is monotone, the claim on the linear decrease of $r_J(u_k)$ follows by applying Lemma \ref{lem:lineardecrease}. If $k \geq \bar k$ and
\begin{equation*}
    r_J(u_k) \leq r_J(u_{\bar k}) \leq \Delta,
\end{equation*}
we can further apply Lemma \ref{lem:locviaquad}, together with the established linear decrease, to obtain
\begin{align*}
\|u_k-\bar u\|_{\operatorname{BL}} \leq \sqrt{\frac{2}{\theta_{\operatorname{BL}}}} r_J(u_k)^{1/2} \leq \sqrt{\frac{2}{\theta_{\operatorname{BL}}}} \zeta^{\frac{k-\bar k}{2}} r_J(u_{\bar k})^{1/2} \leq \sqrt{\frac{2}{\theta_{\operatorname{BL}}}} \zeta^{\frac{k-\bar k}{2}} \Delta^{1/2},
\end{align*} 
finishing the proof.
\end{proof}

\begin{remark} \label{rem:additionalsteps}
We emphasize that the results of this section remain valid if several Newton steps are performed starting from each $x \in \mathcal{A}_k$ and/or if multiple obtained points are added to $\A_k$. We choose not to include these options in the algorithm itself since their benefits are, up to now, only visible on the practical level and not reflected in the theoretical result.

Furthermore, although all proofs in this section were derived for the lazy RLPDAP algorithm, the same arguments hold mutatis mutandis using Theorem~\ref{thm:randomgcgsub} and the inexact sampling condition \eqref{eq:samplinginexact} for the non-lazy inexact RPDAP method.
\end{remark}

\subsection{Randomized Newton Lazified Generalized Conditional Gradient}\label{sect: rnlgcg}
Similar to PDAP, the stochastic framework in Section \ref{section: algos} also applies to sliding-type variants of GCG in the spirit of \cite{DenoyelleQuentin2020TsFa}. In more detail, we will adapt the Newton Lazified Generalized Conditional Gradient (NLGCG), presented in \cite{hnatiuk2025lazifyingpointinsertionalgorithms}, to the current setting.

In order to motivate the latter, define the finite-dimensional parameter space
\begin{equation*}
\mathcal{Z}^N= \left( \R \times \D \right)^N~~\text{for}~~N \geq 1
\end{equation*}
as well as the parametrized objective functional
\begin{equation}
  \min_{z \in \mathcal{Z}^N }   \mathcal{J}_N(z) = \left\lbrack F\left(\sum_{j=1}^N\lambda_j\kappa(x_j)\right) +\alpha |\boldsymbol\lambda|_{\ell_1} \right \rbrack.
\end{equation}
Note that $\mathcal{J}_N$ is invariant under permutations of coordinates in $\mathcal{Z}^N$ and of class $\mathcal{C}^{2,1}$ around every 
\begin{equation*}
    z=\left(( \lambda_1,  x_1), \dots, ( \lambda_{ N},  x_{ N}) \right) ~~\text{with}~~\lambda_j \neq 0,~~j=1, \dots,N.
\end{equation*}
By a slight abuse of notation, we will also denote elements $z\in Z^N$ as above by $z=(\boldsymbol{\lambda},\mathbf{x})$. For abbreviation, define the set
\begin{equation*}
\mathcal{Z}^N_{\operatorname{Newt}}= \set{z=(\boldsymbol\lambda,\mathbf{x}) \in \mathcal{Z}^N \st \lambda_j \neq 0\,\forall j\leq N,\;\operatorname{det}(\nabla^2 \J_N(z)) \neq 0 ,\; z- \nabla^2 \J_N(z)^{-1} \nabla \J_N(z) \in \mathcal{Z}^N }
\end{equation*}
on which $\J_{N}$ is smooth and on which the Newton step is well-defined. We define
\begin{equation}
    \label{eq: TR Newton}
    \operatorname{Newt}(z) = 
    \begin{cases}
        z- \nabla^2 \mathcal{J}_N(z)^{-1} \nabla \mathcal{J}_N(z)  & z \in \mathcal{Z}^N_{\operatorname{Newt}}\\
        z,&\text{else}
    \end{cases}.
\end{equation}

We make two major observations following \cite{hnatiuk2025lazifyingpointinsertionalgorithms}:
\begin{itemize}
    \item For $N=\bar N$, the finite-dimensional parametrization
    \begin{equation} \label{eq:barz}
        \bar z= \left((\bar \lambda_1, \bar x_1), \dots, (\bar \lambda_{\bar N}, \bar x_{\bar N}) \right) \in \mathcal{Z}^{\bar N}
    \end{equation}
    of $\bar u$ is, up to permutations, the unique minimizer of $\J_{\bar N}$ over $\mathcal{Z}^{\bar N}$. 
    \item $\J_{\bar N}$ is of class $\C^{2,1}$ around $\bar z$, $\nabla \J_{\bar N}(\bar z)=0$ and $\nabla^2 \J_{\bar N}(\bar z)$ is positive definite. In particular, $\mathcal{Z}^{\bar N}_{\operatorname{Newt}}$ contains a neighborhood of $\bar z$.
\end{itemize}
Consequently, initializing Newton's method close to $\bar z$ eventually guarantees quadratic convergence both for the residual and the iterates. NLGCG exploits this by switching between a finite number of Newton steps on $\J_N$ and PDAP-like updates, which guarantee global convergence. Naturally, this requires the identification of the correct number of support points $N=\bar{N}$ while running the algorithm, because the formation of clusters of Dirac-Delta functionals leads to degeneration of the coefficient block $\nabla^2_{\lambda \lambda}  \J_N(z)$. Consequently, NLGCG is augmented by a merging step, see Algorithm \ref{alg: local merging}, which lumps the mass of close Dirac-Delta functionals into a single point. 

The full NLGCG method is summarized in Algorithm \ref{alg: RNLGCG}. Given a sparse measure $u$ with $\A_u=\{x_1,\dots,x_N\}$, the mapping $\operatorname{Parameterize}$ satisfies 
\begin{equation*}
    \operatorname{Parameterize}(u)=\left( \left( u(\{x_1\}),x_1 \right), \dots, \left(u(\{x_N\}),x_N \right)\right)\in\mathcal{Z}^N,
\end{equation*}
while $\operatorname{Deparameterize}$ is defined via
\begin{equation*}
\operatorname{Deparameterize}(z)= \sum^N_{j=1} \lambda_j \delta_{x_j}~~\text{for}~~z=\left( \left( \lambda_1,x_1 \right), \dots, \left(\lambda_N,x_N \right)\right)\in\mathcal{Z}^N.
\end{equation*}
In the case of the null measure, we define
\begin{equation}
    \operatorname{Parameterize}(0)=\emptyset,\quad\operatorname{Deparameterize}(\emptyset)=0,~~\operatorname{Newt}(\emptyset)=\emptyset.
\end{equation}
We refer to Appendix~\ref{section: measurability} for a more detailed definition of these operations. While merging can lead to ascent, comparing the deparametrized Newton output to $J(u^{\operatorname{coef}}_k)$ ensures
\begin{equation*}
J(u_{k+1}) \leq J(u^{\operatorname{coef}}_k) \leq J(u_{k,+}).    
\end{equation*}
Thus, Theorem \ref{thm:lazyrandomgcgsub} applies.
As before, the proof of measurability of the additional update steps is discussed in Appendix~\ref{section: measurability}.



\begin{algorithm}
\caption{Randomized Newton Lazified GCG (RNLGCG)}
\label{alg: RNLGCG}
\SetKw{Break}{break}
\KwIn{Sparse measure $u_1$, threshold $\e_1>0$ with $r_J(u_1)\leq4\e_1$, probability $\Pcal_1$ that satisfies \eqref{eq: eps and Pcal for lazy}, separation radius $R>0$ that satisfies \eqref{eq:minsep}, and a $\operatorname{SamplingOracle}$ that satisfies \eqref{eq:samplinglazy}, number of Newton steps $T\geq 1$}
\For{$k=1,2,\cdots$}{
        $\mathcal{A}_{k}\leftarrow \supp u_{k}$\\
        $ x^k_{\operatorname{O}}\leftarrow\operatorname{SamplingOracle}(p_k,\e_k, \Pcal_k)$\\
        Choose $x^k_+$ with $\vert p_{k}(x^k_+)\vert\geq \vert p_{k}(x^k_{\operatorname{O}})\vert$\\
        Choose $u^{\operatorname{coef}}_{k}\in\argmin$\eqref{eq:Ak1subprob} with $\A=\A^+_{k}=\A_k\cup\{x^k_+\}$\\
        $u_{k}^{\operatorname{merge}}\leftarrow\operatorname{LocalMerging}(u^{\operatorname{coef}}_{k}, R)$\\
        $z^1_{k}\leftarrow\operatorname{Parameterize}(u_{k}^{\operatorname{merge}})$\label{line: Newton initialization}\\
            \For{$t=1,\cdots,T$}{
                $z^{t+1}_{k}\leftarrow\operatorname{Newt}(z^t_k)$
        }   
        $u_{k}^{\textup{Newt}}\leftarrow\operatorname{Deparameterize}(z^{T+1}_{k})$\\
        Choose $u^+_{k}\in\argmin_{u\in\{u_{k}^{\operatorname{coef}},u^{\operatorname{Newt}}_{k}\}}J(u)$\label{line: choose among iterates}\\
        Choose $u_{k+1}\in\argmin$\eqref{eq:Ak1subprob} with $\A=\supp u^+_{k}$\label{line: nlgcg coef}\label{line: second coef in NLGCG}\\
        \If{$\varphi(u_{k},x^k_+)<\e_k$}{
            Update $\e_{k+1}$ and $\Pcal_{k+1}$ according to \eqref{eq: eps and Pcal for lazy}
        }
        \Else{
            $\e_{k+1}\leftarrow \e_k$ \\
            $\Pcal_{k+1}\leftarrow \Pcal_k$ \\
        }    
}
\end{algorithm}

\begin{algorithm}
\caption{$\operatorname{LocalMerging}$}
\label{alg: local merging}
\KwIn{Sparse measure $u$, radius $R\geq0$.}
\KwOut{Merged measure $u^{\textup{merge}}$.}
$\A\leftarrow \A_u$, $u^{\text{merge}} \leftarrow 0$\\
\While{$\A \neq \emptyset$}{
 Choose $x \in \A$\\
 $u^{\text{merge}} \leftarrow u^{\text{merge}}+ u(\A \cap \bar B_{2R}(x)) \delta_x $ \\
    $\A \leftarrow \A \setminus \bar B_{2R}(x)$
}
\Return{$u^{\textup{merge}}$}
\end{algorithm}




We now argue that both residuals and iterates eventually converge at a quadratic rate. For this purpose, we first show that the relative merging error remains bounded for small residuals. For simplicity, the following results assume knowledge of a minimum separation distance $R>0$ in the sense of \eqref{eq:minsep}.

\begin{lemma}
     \label{lem:quantmerging}
    Let Assumption~\ref{ass:dualvariable} hold and let $R>0 $ be a minimum separation distance in the sense of \eqref{eq:minsep}. Then there is a $\Delta>0$ as well as $C_{\operatorname{merge}}, C_{\bar z}>0$ such that every sparse measure $u \in \Mm$ with
    \begin{equation*}
        r_J(u) \leq \Delta,\quad\supp u_{\pm} \subset  \set{x \in \D\,|\, p_u (x)=\pm \alpha}
    \end{equation*}
    satisfies
    \begin{gather}
        u^{\operatorname{merge}}=\operatorname{LocalMerging}(u,R)=\sum^{\bar N}_{j=1} \lambda_j^{\operatorname{merge}} \delta_{x^{\operatorname{merge}}_j },\\
        r_J(u^{\operatorname{merge}}) \leq C_{\operatorname{merge}} r_J(u),~~\text{and}~~\Vert z^{\operatorname{merge}}-\bar z\Vert \leq C_{\bar z} \sqrt{r_J(u)},
    \end{gather}
    where $z^{\operatorname{merge}}=\left(\boldsymbol\lambda^{\operatorname{merge}},\left(x^{\operatorname{merge}}_1,\cdots,x^{\operatorname{merge}}_{\bar N}\right)\right)$.
\end{lemma}
\begin{proof}
    Let $\Delta$ be small enough to satisfy Propositions~\ref{prop:asymptitcs1} and \ref{prop:asymptotics2}. Then there is an $0<R'\leq R$ such that $\A_u\subset\D_{R'}$ and the sign of $p_u$ is constant on every $B_{R'}(\bar x_j)$. In particular, $u^{\operatorname{merge}}$ has exactly $\bar N$ support points $x^{\operatorname{merge}}_j$ and its coefficients $\lambda^{\operatorname{merge}}_j$ are given by $(u\mres B_R(\bar x_j))(\D)\neq 0$. Furthermore, by Proposition~\ref{prop:asymptotics2}, we get
    \begin{equation}\label{eq: quantmerging1}
        \left|\lambda^{\operatorname{merge}}_j-\bar \lambda_j\right|+\left\Vert x^{\operatorname{merge}}_j-\bar x_j\right\Vert \leq C_{\Delta_2} \sqrt{r_J(u)}\quad\text{for all}\quad j\leq\bar N,
    \end{equation}
    from which follows the existence of a desired $C_{\bar z}$.

    If, furthermore, we require $\Delta\leq\Delta_5^2/C_{\bar z}^2$, then $\Vert z_{\operatorname{merge}}-\bar z\Vert\leq\Delta_5$ and we can apply Lemma~\ref{lem:NewtonresultsNewton} to conclude
    \begin{equation}
        r_J(u^{\operatorname{merge}})=r_{\J_{\bar N}}(z^{\operatorname{merge}})\leq\frac{C_{\nabla^2\J_{\bar N}}}{2}\norm{z^{\operatorname{merge}}-\bar z}^2\leq\frac{C_{\nabla^2 \J_{\bar N}}C_{\bar z}^2}{2}r_J(u).
    \end{equation}

\end{proof}

In Remark \ref{rem:Hessianclustering}, we sketch how $R$ can be practically estimated from the dual variable if $r_J(u_k)$ is small enough. Since the conclusion of Lemma~\ref{lem:quantmerging} is only required to hold asymptotically, this removes the necessity of requesting $R$ as an additional hyperparameter.

In order to prove fast convergence, we will exploit that Assumption~\ref{ass:dualvariable}, together with the convexity of $F$, implies a Polyak-\PolishL{}ojasiewicz-Kurdyka inequality along the iterates of Algorithm \ref{alg: RNLGCG}. 

\begin{proposition} \label{prop:PLKeasy}
Let Assumption~\ref{ass:dualvariable} hold. Assume that the sequence $(u_k)$ is generated by Algorithm~\ref{alg: RNLGCG}. Then there is a $0< \Delta<1$ such that
\begin{equation*}
r_J(u_k) \leq \frac{2}{\theta_{\operatorname{BL}}} \inf \left\{ \|\xi-p_k\|^2_{\operatorname{Lip}} \st \xi\in \alpha \partial \mnorm{u_k} \cap \operatorname{Lip}(\D) \right\}~~\text{whenever}~~r_J(u_k) \leq \Delta
\end{equation*}
and $k \geq 2$.
\end{proposition}
\begin{proof}
Choose $0< \Delta <1$ small enough so that Lemma~\ref{lem:locviaquad} holds. We argue along the lines of \cite[Proposition 6.2]{wachsmuth2025proximalgradientmethodsbanach} and start by showing that $ \alpha \partial \mnorm{u_k} \cap \operatorname{Lip}(\D)\neq \emptyset$. For this purpose, and due to line~\ref{line: nlgcg coef} of Algorithm~\ref{alg: RNLGCG}, recall that $u_k$ and $p_k$ satisfy
\begin{equation*}
    \supp (u_k)_{\pm} \subset \set{x \mid p_k(x)=\pm \alpha}.
\end{equation*}
Setting $p^\alpha_k(x)=P_{\alpha}(p_k(x))$ where
\begin{equation*}
P_{\alpha}(t)=\max\left\{-\alpha, \min\{t, \alpha\} \right\},
\end{equation*}
we conclude
\begin{equation*}
\|p^\alpha_k\|_{\operatorname{Lip}}\leq\|p_k\|_{\operatorname{Lip}},~~\supp (u_k)_{\pm} \subset \set{x \mid p^\alpha_k(x)=\pm \alpha},~~\cnorm{p^\alpha_k} \leq \alpha
\end{equation*}
from the non-expansiveness of the pointwise projection. Hence, $p^\alpha_k \in \alpha \partial \mnorm{u_k} \cap \operatorname{Lip}(\D)$.

Now, using the convexity of $F$ and the norm, respectively, we obtain
\begin{equation*}
F(K\bar u) \geq F(Ku_k)- \dual{p_k}{\bar u- u_k},~~\alpha \mnorm{\bar u} \geq \alpha \mnorm{u_k}+ \dual{\xi}{\bar u- u_k }   
\end{equation*}
and thus, by adding both inequalities,
\begin{equation} \label{eq:jointkl}
J(\bar u) \geq J(u_k)+\dual{\xi-p_k}{\bar u-u_k } \quad \text{for all}~~\xi\in \alpha \partial \mnorm{u_k} \cap \operatorname{Lip}(\D).
\end{equation}
Using \eqref{def:bl} as well as Lemma \ref{lem:locviaquad}, the Fenchel-Young inequality implies
\begin{equation*}
    \dual{\xi-p_k}{u_k-\bar u } \leq \frac{1}{\theta_{\operatorname{BL}}} \|\xi-p_k\|^2_{\operatorname{Lip}}+\frac{\theta_{\operatorname{BL}}}{4} \|\bar u-u_k\|^2_{\operatorname{BL}} \leq \frac{1}{\theta_{\operatorname{BL}}} \|\xi-p_k\|^2_{\operatorname{Lip}}+\frac{1}{2} r_J(u_k).
\end{equation*}
Inserting this into \eqref{eq:jointkl} yields
\begin{equation*}
    r_J(u_k) \leq \frac{2}{\theta_{\operatorname{BL}}} \|\xi-p_k\|^2_{\operatorname{Lip}}\quad \text{for all}~~\xi\in \alpha \partial \mnorm{u_k} \cap \operatorname{Lip}(\D).
\end{equation*}
The claim follows by taking the infimum on the right-hand side.
\end{proof}

Testing the right-hand side with a suitable subgradient gives an estimate in terms of the bounded Lipschitz norm.

\begin{proposition} \label{prop:PLKharder}
Let Assumption~\ref{ass:dualvariable} hold. Assume that $(u_k)$ is generated by Algorithm \ref{alg: RNLGCG}. Then there is a $0< \Delta<1$ as well as an $L_{\operatorname{BL}} \geq 0$ such that
\begin{equation*}
r_J(u_k) \leq \frac{2L_{\operatorname{BL}}}{\theta_{\operatorname{BL}}} \|u_k-\bar u\|^2_{\operatorname{BL}}~~\text{whenever}~~r_J(u_k) \leq \Delta
\end{equation*}
and $k \geq 2$.
\end{proposition}
\begin{proof}
Using Proposition \ref{prop:PLKeasy}, we estimate
\begin{equation*}
r_J(u_k) \leq \frac{2}{\theta_{\operatorname{BL}}} \inf \left\{ \|\xi-p_k\|^2_{\operatorname{Lip}} \st \xi\in \alpha \partial \mnorm{u_k} \cap \operatorname{Lip}(\D) \right\} \leq \frac{2}{\theta_{\operatorname{BL}}} \|p^\alpha_k-p_k\|^2_{\operatorname{Lip}}
\end{equation*}
where $p^\alpha_k$ is as in the proof of Proposition \ref{prop:PLKeasy}. Since $\operatorname{int}\D$ is uniformly locally quasiconvex, we have 
\begin{equation} \label{eq:lipviawkl}
    \|p^\alpha_k-p_k\|_{\operatorname{Lip}} \leq C_{W^{1,\infty}} \|p^\alpha_k-p_k\|_{W^{1,\infty}}=C_{W^{1,\infty}}\max\left\{ \cnorm{p^\alpha_k-p_k}, \|\nabla(p^\alpha_k-p_k)\|_{L^\infty} \right\}
\end{equation}
for a constant $C_{W^{1,\infty}}>0$ by \cite[Lemma~5.4]{wachsmuth2024nogapsecondorderconditionsminimization}. For the first term, note that
\begin{equation} \label{eq:KLcont}
    \cnorm{p^\alpha_k-p_k}= \cnorm{p_k}-\alpha \leq \cnorm{p_k-\bar p}\leq C_{\operatorname{BL}} \|u_k-\bar u\|_{\operatorname{BL}},
\end{equation}
where $C_{BL}\geq C_{W^{1,\infty}}\norm{\kappa}^2_{\C^1(\D;Y)}L_{\nabla F}$. For the second, we have
\begin{equation} \label{eq:w1est}
\|\nabla(p^\alpha_k-p_k)\|_{L^\infty}\leq  \sup_{x \in \mathcal{S}_k} \norm{\nabla p_k(x)},~~\text{where}~~\mathcal{S}_k=\set{x \in \D \st |p_k(x)| \geq  \alpha}.
\end{equation}
We assume that $\Delta$ is small enough for the various results in Appendix \ref{app:asymptotics} to hold. In particular, we find an $R'>0$ such that
\begin{equation*}
   \supp u_k\subset\mathcal{S}_k \subset \bigcup^{\bar N}_{j=1} B_{R'}(\bar x_j) \subset \operatorname{int} \D
\end{equation*}
and $|p_k|$ is strongly concave on each $B_{R'}(\bar x_j)$, and we have
\begin{equation*}
    \operatorname{sign}(\bar{\lambda}_j)= \operatorname{sign}(p_k)~~\text{on}~~B_{R'}(\bar x_j),~~\operatorname{sign}(\bar{\lambda}_j) u^j_k \in \mathcal{M}^+(\D).
\end{equation*}
In particular, $\mathcal{S}_k \cap B_{R'}(\bar x_j)$ is convex. We denote by $\bar x^k_j$ the unique local maximizer of $|p_k|$ on $B_{R'}(\bar x_j)$ and set $\A^j_k= \A_k \cap B_{R'}(\bar x_j) $. Using $\nabla p_k(\bar x^k_j)=0$, we have
\begin{equation*}
\sup_{x \in \mathcal{S}_k } \norm{\nabla p_k(x)}^2 \leq C^2_{\nabla^2p} \max_{j=1, \dots,\bar N} \sup_{x \in \mathcal{S}_k \cap B_{R'}(\bar x_j) } \norm{x- \bar{x}^k_j}^2.  
\end{equation*}
We argue similarly to Proposition~\ref{prop:asymptotics2} and fix an arbitrary $1\leq j \leq \bar N$.  Using quadratic growth of $p_k$ around $\bar{x}^k_j$, see Proposition \ref{prop:asymptitcs1}, and choosing an arbitrary $\tilde{x} \in \A^j_k$, we obtain 
\begin{align*}
\frac{C_{\operatorname{QG}}}{2}\sup_{x \in \mathcal{S}_k \cap B_{R'}(\bar x_j) } \norm{x- \bar{x}^k_j}^2 &\leq \sup_{x \in \mathcal{S}_k \cap B_{R'}(\bar x_j) } \left(\left|p_k(\bar{x}^k_j)\right|- \left|p_k(x)\right| \right) \leq \left(\left|p_k(\bar{x}^k_j)\right|- \alpha \right)\\ 
&=\left(\left|p_k(\bar{x}^k_j)\right|-\left|p_k(\tilde{x})\right| \right)   \leq  \sup_{x \in \mathcal{S}_k } \norm{\nabla p_k(x)} \norm{\tilde{x}-\bar{x}^k_j} \\ 
& \leq \frac{\nu}{2} \norm{\tilde{x}-\bar{x}^k_j}^2+ \frac{1}{2\nu} \sup_{x \in \mathcal{S}_k } \norm{\nabla p_k(x)}^2
\\ 
& \leq \nu{\left( \norm{\tilde{x}-\bar{x}_j}^2+\norm{\bar{x}_j-\bar{x}^k_j}^2 \right)}+ \frac{1}{2\nu} \sup_{x \in \mathcal{S}_k } \norm{\nabla p_k(x)}^2 , 
\end{align*}
for $\nu>0$ arbitrary, where we use the definition of $\mathcal{S}_k$ in the second inequality, convexity of $\mathcal{S}_k \cap B_{R'}(\bar x_j)$ in the third, as well as Fenchel-Young in the fourth one. Choosing a $\nu$ large enough and minimizing over $\tilde{x} \in \A^j_k$, we conclude
\begin{equation} \label{eq:Kllipest}
\sup_{x \in \mathcal{S}_k } \norm{\nabla p_k(x)}^2 \leq \bar{C}_{\operatorname{BL}} \max_{j=1, \dots, \bar N} \left( \min_{\tilde{x} \in \mathcal{A}^j_k}\norm{\tilde{x}-\bar{x}_j}^2+\norm{\bar{x}^k_j-\bar{x}_j}^2 \right)
\end{equation}
for some $\bar{C}_{\operatorname{BL}} \geq 0$.

In order to estimate the right-hand side further, we start with the first term and choose a fixed function $\psi \in \operatorname{Lip}(\D)$ with
\begin{equation*}
\psi=\operatorname{sign}(\bar{\lambda}_j) \norm{\cdot-\bar x_j}~~\text{on}~~B_{R'}(\bar x_j)~~\text{for all}~~j=1, \dots, \bar N.
\end{equation*}
Then it holds
\begin{align*}
\|u_k-\bar u\|_{\operatorname{BL}}\geq \frac{1}{\|\psi\|_{\operatorname{Lip}}} \dual{\psi}{u_k-\bar{u}} = \frac{1}{\|\psi\|_{\operatorname{Lip}}} \sum^{\bar N }_{j=1} \sum_{x \in \A^j_k } |u_k(\{x\})| \norm{x-\bar x_j}  \geq \frac{\bar{\lambda}_{\operatorname{min}}}{2\|\psi\|_{\operatorname{Lip}}} \sum^{\bar N }_{j=1} \min_{x \in \A^j_k}\norm{x-\bar x_j},    
\end{align*}
where $\bar{\lambda}_{\operatorname{min}}$ is defined in \eqref{eq:uabbreviations}. 

For the second term, using quadratic growth of $\bar{p}$ around $\bar{x}_j$, see again Proposition \ref{prop:asymptitcs1}, we get
\begin{align*}
  \frac{C_{\operatorname{QG}}}{2} \norm{\bar x^k_j-\bar{x}_j}^2 &\leq |\bar{p}(\bar x_j)|-|\bar{p}(\bar x^k_j)| \leq |\bar{p}(\bar x_j)|-|p_k(\bar x_j)|+|p_k(\bar x^k_j)|-|\bar{p}(\bar x^k_j)| \\
  &\leq \|\bar{p}-p_k\|_{\mathcal{C}^1} \norm{\bar x^k_j-\bar x_j}\leq C_{\operatorname{BL}} \norm{\bar x^k_j-\bar x_j} \|u_k-\bar{u}\|_{\operatorname{BL}}.  
\end{align*}
Combining these estimates with \eqref{eq:Kllipest} and \eqref{eq:KLcont}, respectively, we conclude
\begin{equation*}
     \|p^\alpha_k-p_k\|^2_{\operatorname{Lip}} \leq L_{\operatorname{BL}} \| u_k-\bar u \|^2_{\operatorname{BL}},
\end{equation*}
for some $L_{\operatorname{BL}} \geq 0$, and thus the claimed statement.
\end{proof}
Finally, we prove asymptotic quadratic convergence of Algorithm \ref{alg: RNLGCG}.
\begin{theorem} \label{thm:asymptoticquadratic}
Let Assumption~\ref{ass:dualvariable} hold. Assume that $(u_k)$ is generated by Algorithm \ref{alg: RNLGCG}. Then there is $0<\Delta<1$ as well as $C^r_{\operatorname{Newt}},C^u_{\operatorname{Newt}}, C_{\operatorname{NLGCG}}>0$ such that for every $\bar k\ge 2$ it holds
\begin{equation} \label{eq:quadraticresults}
    r_J(u_k) \leq \Delta,~r_J(u_{k+1}) \leq C^r_{\operatorname{Newt}} r_J(u_{k})^{2^T},~~\|u_{k+1}-\bar u\|_{\operatorname{BL}} \leq C^u_{\operatorname{Newt}} \|u_{k}-\bar u\|_{\operatorname{BL}}^{2^T}~~\text{for all}~~k \geq \bar k
\end{equation}
with probability at least
    \begin{equation*}
        \max\left\{1- \frac{C_{\operatorname{NLGCG}}}{\Delta \sqrt{\bar k}}, 0\right\}.
    \end{equation*}
\end{theorem}
\begin{proof}
Let $\bar z$ be as in \eqref{eq:barz} and let $0<\Delta<1$ be small enough so that Lemma \ref{lem:locviaquad}, Lemma \ref{lem:quantmerging}, Proposition \ref{prop:PLKharder}, as well as the various results in Appendix \ref{app:asymptotics} hold. Moreover, since $\mathcal{J}_{\Bar N}$ is invariant with respect to permutations of components in $z$, we can assume that $\Delta$ is small enough to ensure
\begin{equation*}
    \Vert z_k^1-\bar z\Vert\leq\min\left\{\Delta_5,1/C_z^{\operatorname{NLGCG}}\right\}~~\text{whenever}~~r_J(u_k) \leq \Delta,
\end{equation*}
where $\Delta_5$ and $C_z^{\operatorname{NLGCG}}$ are as in Lemma~\ref{lem:NewtonresultsNewton}. 

Recalling the constants from Lemma~\ref{lem:locviaquad}, Lemma~\ref{lem:quantmerging}, Proposition~\ref{prop:PLKharder}, as well as Lemma~\ref{lem:NewtonresultsNewton}, we finally obtain 
    \begin{align*}
   \frac{\theta_{\operatorname{BL}}}{2}\|u_{k+1}-\bar{u}\|^2_{\operatorname{BL}} &\leq      r_J(u_{k+1})\leq r_J(u_k^{\operatorname{Newt}})=r_{\mathcal{J}_{\bar N}}(z_k^{T+1})\leq \left(C^{\operatorname{NLGCG}}_r\right)^{2^T-1} r_{\mathcal{J}_{\bar N}}(z_k^1)^{2^T}\\
        &=\left(C^{\operatorname{NLGCG}}_r\right)^{2^T-1} r_{J}(u_k^{\operatorname{merge}})^{2^T}\leq\left(C_{\operatorname{merge}}C_r^{\operatorname{NLGCG}}\right)^{2^T} \left(C_r^{\operatorname{NLGCG}}\right)^{-1} r_J(u_k)^{2^T} \\ & \leq  \left(C_{\operatorname{merge}}C_r^{\operatorname{NLGCG}}\right)^{2^T}\left(C_r^{\operatorname{NLGCG}}\right)^{-1} \left(\frac{2L_{\operatorname{BL}}}{\theta_{\operatorname{BL}}}\right)^{2^T} \|u_k-\bar u\|^{2^{T+1}}_{\operatorname{BL}}
    \end{align*}
We now conclude as in Theorem~\ref{thm:asymptoticlinear} by applying Markov's inequality and Theorem~\ref{thm:lazyrandomgcgsub}.
\end{proof}

\begin{remark} \label{rem:Hessianclustering}
Lemma \ref{lem:quantmerging}, and thus Theorem \ref{thm:asymptoticquadratic}, rely on knowing a suitable minimal separation distance $R$, see \eqref{eq:minsep}, which is usually not available a priori. We briefly discuss one possibility of how suitable radii can be estimated adaptively. For this purpose, abbreviate
\begin{equation*}
    p^{\operatorname{coef}}_k=-K_* \nabla F(Ku^{\operatorname{coef}}_k),~~\A^{\operatorname{coef}}_k= \supp u^{\operatorname{coef}}_k.
\end{equation*}
In the following, we denote by $\rho_{\operatorname{min}}(A)$ the minimum of the absolute values of the eigenvalues of $A\in \operatorname{Sym}^{d\times d}$.

We first note that Lemma \ref{lem:quantmerging} is only required to hold asymptotically, i.e., once $r_J(u^{\operatorname{coef}}_k)$ is small enough. Following Appendix \ref{app:asymptotics}, let $R, \Delta>0$ be such that $R$ is a minimum separation distance with
\begin{equation*}
    \A^{\operatorname{coef}}_k \subset \D_R= \bigcup^{\bar N}_{j=1} B_{R}(\bar x_j),~\A^{\operatorname{coef},j}_k \coloneqq \A^{\operatorname{coef}}_k \cap B_{R}(\bar x_j) \neq \emptyset,~\operatorname{sign}(p^{\operatorname{coef}}_k(x))=\operatorname{sign}(\bar p(\bar x_j))~\text{on}~B_R(\bar x_j) 
\end{equation*}
as well as, for all $j\leq \bar N$,
\begin{align*}
 \mu_k^j\coloneqq \min_{x \in \bar B_{R}(\bar x_j)}  \rho_{\operatorname{min}} \left(\nabla^2 p^{\operatorname{coef}}_k(x)\right) &\geq \frac{1}{2} \max_{x \in \bar B_{R}(\bar x_j)}  \rho_{\operatorname{min}} \left(\nabla^2 p^{\operatorname{coef}}_k(x)\right)  \\&\geq \frac{1}{2} \min_{x \in \bar\D_R}  \rho_{\operatorname{min}} \left(\nabla^2 p^{\operatorname{coef}}_k(x)\right)   \geq \frac{\theta}{3} >0
\end{align*}
whenever $r_J(u^{\operatorname{coef}}_k)\leq \Delta$. Assuming the latter, let $\tilde{x} \in \A^{\operatorname{coef},j}_k$ for some $j$ be arbitrary but fixed and abbreviate
\begin{equation*}
\mu_{\tilde{x}}=\rho_{\operatorname{min}} \left(\nabla^2 p^{\operatorname{coef}}_k(\tilde{x})\right)>0,~~\mu_{\tilde x}\leq2\mu_k^j.
\end{equation*}
Inspecting the proof of Lemma \ref{lem:quantmerging}, it suffices to compute a radius $R_{\tilde{x}} \geq 0$ such that
\begin{equation*}
  \A^{\operatorname{coef},j}_k \subset \bar B_{2R_{\tilde{x}}}(\tilde{x}),~~R_{\tilde{x}}\leq R.  
\end{equation*}
By strong concavity of $|p^{\operatorname{coef}}_k|$ on $B_R(\bar x_j)$, we conclude, for $x\in\A_k^{\operatorname{coef},j}$,
\begin{equation*}
0 = |p^{\operatorname{coef}}_k(x)|-|p^{\operatorname{coef}}_k(\tilde{x})| \leq |\nabla p^{\operatorname{coef}}_k(\tilde{x})^\top(x-\tilde{x})|-\frac{\mu_k^j}{2} \|x-\tilde{x}\|^2 \leq \|\nabla p^{\operatorname{coef}}_k(\tilde{x})\|\|x-\tilde{x}\|-\frac{\mu_{\tilde{x}}}{4} \|x-\tilde{x}\|^2
\end{equation*}
and thus
\begin{equation*}
\|x-\tilde{x}\| \leq \frac{4\|\nabla p^{\operatorname{coef}}_k(\tilde{x})\|}{\mu_{\tilde{x}}}~~\text{for all}~~ x \in  \A^{\operatorname{coef},j}_k.
\end{equation*}
Asymptotically, once $r_J(u^{\operatorname{coef}}_k)$ is small enough, we can compute, using Proposition~\ref{prop:asymptotics3},
\begin{equation*}
 R_{\tilde{x}}= \frac{2\|\nabla p^{\operatorname{coef}}_k(\tilde{x})\|}{\mu_{\tilde{x}}}~~\text{with}~~ 0 \leq   R_{\tilde{x}} \leq \frac{6}{\theta} \max_{x \in \A^{\operatorname{coef}}_k } \|\nabla p^{\operatorname{coef}}_k(x)\| \leq C \sqrt{r_J(u^{\operatorname{coef}}_k)} \leq R,
\end{equation*}
which requires knowledge of neither $R$ nor $\Delta$. 

For a robust implementation, we can choose an arbitrary but fixed $\bar R>0$ and set
\begin{equation*}
    R_{\tilde{x}}= \begin{cases} \min\left\{ \frac{2\|\nabla p^{\operatorname{coef}}_k(\tilde{x})\|}{\mu_{\tilde{x}}}, \bar R \right\} & \mu_{\tilde{x}}>0 \\ \bar R & \text{else} \end{cases}.
\end{equation*}
Replacing the fixed choice of $R$ in Algorithm \ref{alg: local merging} by this adaptive computation, Lemma \ref{lem:quantmerging} follows mutatis mutandis.  

\end{remark}

\section{Sampling oracle}\label{subsection: sampling oracle}

In this section, we present two implementations of the $\operatorname{SamplingOracle}$ from Section~\ref{section: algos}. In particular, we show that the sampled points $x^k_{\operatorname{O}}$ are $\H$-measurable, validating the use of the filtration $\F$ in the earlier sections. Throughout the following, we assume the existence of an $\R^d$-valued random variable $X$ as well as of mappings
\begin{equation*}
Q \colon \R^d \times \D \times \R_+ \to \D,~~V \colon [0,1] \to [0,1]
\end{equation*}
such that $Q$ is measurable, $V$ with $V(0)=0$ is continuous, strictly monotonically increasing, and we have
\begin{equation}\label{eq: sampling V bound}
    \Pprob\left[Q(X,x,\rho)\in B_{\rho_+}(\tilde x)\right]\geq V(\rho_+/\rho)
\end{equation}
for all $\rho\geq \rho_+>0$ and $x, \tilde x\in\D$ with $\tilde x\in B_\rho(x)$. Moreover, we assume the existence of a sequence $\seq{X_j}$ of i.i.d. copies of $X$.

We illustrate the setting where $\D$ is convex. In this case, define
\begin{equation}\label{eq: Q circle}
X\sim \operatorname{Unif}(B_1(0)),~~Q(X,x,\rho)=P^{\D}\left(\rho X+x\right),
\end{equation}
where $P^{\D}$ denotes the projection onto $\D$ and $B_1(0)$ is the unit ball around the origin in $\R^d$. Using \cite{SLi2011} and the properties of the projection, we find, for $\rho\geq\rho_+>0$ and $\ x\in\D,\tilde x\in B_\rho(x)\cap\D$,
\begin{align}\label{eq: bound on local prob}
    \Pprob&\left[Q(X,x,\rho)\in B_{\rho_+}(\tilde x)\right]\geq\Pprob\left[\rho X+x\in B_{\rho_+}(\tilde x)\right]\nonumber\\
    &\geq\frac{1}{2}\left(I_{\sin^2(\phi_1)}\left(\frac{d+1}{2},\frac{1}{2}\right)+\left(\frac{\rho_+}{\rho}\right)^dI_{\sin^2(\phi_2)}\left(\frac{d+1}{2},\frac{1}{2}\right)\right)\eqqcolon V\left(\frac{\rho_+}{\rho}\right),
\end{align}
where $I$ is the regularized incomplete beta function and
\begin{equation}
    \cos(\phi_1)=1-\frac{1}{2}\left(\frac{\rho_+}{\rho}\right)^2,\quad \cos(\phi_2)=\frac{\rho_+}{2\rho},
\end{equation}
which corresponds to the sum of the volumes of hyperspherical caps of spheres with radii $\rho$ and $\rho_+$, divided by the volume of the larger sphere. 

By compactness of $\D$, there is an $x^\D\in\D$ and a radius $\rho_\D>0$ such that $\D\subseteq B_{\rho_\D}(x^\D)$. Let us fix these and define $X^\D=Q(X,x^\D,\rho_\D)$. In the convex case outlined above, we can also verify that $X^\D$ satisfies \eqref{eq:alfohrs}. Using the nonexpansiveness of the projection and the Ahlfors regularity of the uniform distribution on $B_1(0)$, we derive
\begin{equation}
    \Pprob\left[X^\D\in\D\cap B_\rho(x)\right]\geq\Pprob\left[\rho_\D X+x^\D\in B_\rho(x)\right] \geq \left( \frac{\rho}{2\rho_\D}\right)^d.
\end{equation}
for all $0<\rho\leq 2\rho_\D$ and $x\in\D$, where $X\sim\operatorname{Unif}\left(B_{1}(0)\right)$.

Throughout the following, we abbreviate
\begin{equation*}
    \phi=(p,\e,\Pcal)\in\mathcal{C}^{2}\times(0,\infty)\times(0,1)
\end{equation*}
for a triplet of a dual variable $p$, a threshold $\e$, and a probability $\Pcal$. Associated with it, we consider the measurable space
\begin{equation*}
    (\mathcal{R},\mathfrak{R})=\left(\mathcal{C}^{2}\times(0,\infty)\times(0,1),\B(\mathcal{C}^2)\otimes\B((0,\infty))\otimes\B((0,1))\right).
\end{equation*}

In particular, we interpret
\begin{equation*}
\operatorname{SamplingOracle} \colon \mathcal{R} \times \Omega \to \D 
\end{equation*}
as a function of $\phi\in \mathcal{R}$, containing the relevant data for calculation of the sample size, as well as $\omega \in \Omega$, describing the randomness of the sampling. Finally, both proposed ansatzes will require an estimate of the Lipschitz constant of $|p|$. We encode this in a measurable function $L_\cdot \colon \mathcal{C}^2 \to (0, \infty)  $ with $ \operatorname{Lip}(|p|)\leq L_p$, noting that we can always bound   
    \begin{equation*}
 \operatorname{Lip}(|p_u|)\leq\operatorname{Lip}(p_u) \leq    \|p_u\|_{\operatorname{Lip}} \leq \|K_*\|_{Y, \operatorname{Lip}(\D)} \sup_{u \in E_J(u_1)} \|\nabla F(Ku)\|_Y
\end{equation*}
for dual variables $p_u$ appearing in runs of the respective algorithms.



\subsection{Uniform sampling} \label{subsec:uniform}
As a first ansatz, we determine $x_{\operatorname{O}}$ as a maximizer of $|p|$ over a finite set of sampled points. For this purpose, let $\seq{X^{\D}_j}_{j\in \N}$ denote a countable family of i.i.d. copies of $X^{\D}$. Moreover, for $\phi \in \mathcal{R}$, let $\mathcal{N}(\phi)$ denote the smallest integer with 
\begin{equation}\label{eq: computation of N}
    1-\left(1-V\left(\min\left\{1, \frac{\e}{2ML_{p}\rho_\D}\right\}\right)\right)^{\mathcal{N}(\phi)}\geq\Pcal.
\end{equation}
Clearly, $\mathcal{N}$ is measurable. Now, set
\begin{equation} \label{eq:samplingtwoarg}
\operatorname{SamplingOracle}(\phi, \omega)=X^\D_{\bar{\jmath}(\phi,\omega)}(\omega)~~\text{where}~~\bar{\jmath}(\phi,\omega)=\inf \argmax_{1\leq j \leq \mathcal{N}(\phi) } |p(X^\D_j(\omega))|,
\end{equation}
where $\Ncal(\phi)$ is chosen according to \eqref{eq: computation of N}. In the following, $\phi$ will also denote an $\mathcal{R}$-valued random variable.

\begin{theorem} \label{thm:measuniform}
Assume that $\phi$ is an $\mathcal{R}$-valued, $\H-\mathfrak{R}$-measurable random variable and define 
\begin{equation*}
    x_{\operatorname{O}} \colon \Omega \to D~~\text{with}~~x_{\operatorname{O}}(\omega)=\operatorname{SamplingOracle}(\phi(\omega), \omega).
\end{equation*}
Then $x_{\operatorname{O}}$ is $\H$-measurable. If $\bar{\mathcal{H}} \subset \mathcal{H}  $ is a $\sigma$-algebra, $\phi$ is $\bar{\mathcal{H}}-\mathfrak{R}$-measurable, and the sequence $\seq{X^\D_j}_{j \in \N}$ is independent of $\bar{\mathcal{H}}$, then we have
\begin{align} \label{inexactabstractguarantee}
    \Pprob\left[\vert p(x_{\operatorname{O}})\vert\geq\cnorm{p}-\e/2M \st \bar{\mathcal{H}}\right]\geq\Pcal.
\end{align}
\end{theorem}
\begin{proof}
We start by showing the measurability of the mapping in \eqref{eq:samplingtwoarg}. For this purpose, consider the set-valued mapping
    \begin{equation}
\T:\mathcal{R}\times\Omega\rightrightarrows\D,~~  (\phi,\omega)\mapsto\{X_1^\D(\omega),\cdots,X^\D_{\Ncal(\phi)}(\omega)\}.
    \end{equation}
Note that $\T$ is a weakly measurable correspondence: Given $B\in\B(\D)$, we have
    \begin{align}
        \left\{(\phi,\omega)\in\mathcal{R}\times\Omega\st \T(\phi,\omega)\cap B\neq\emptyset\right\}=\left(\bigcup_{j\in\N}\{\Ncal=j\}\cap\left(\left\{X_1^{\D}\in B\right\}\cup\cdots\cup\left\{X_j^{\D}\in B\right\}\right)\right)\in \mathfrak{R} \otimes \H,
    \end{align}
using that $\{\Ncal=j\} \in \mathfrak{R}$ by measurability of $\Ncal$. Measurability of \eqref{eq:samplingtwoarg}, and thus of $x_{\operatorname{O}}$, follows by the measurable tie-breaking rule for $\bar{\jmath}$.

For the second claim, we fix
\begin{equation*}
\phi=(p, \e, \Pcal) \in \mathcal{R},~~x^\phi_{\operatorname{O}}=\operatorname{SamplingOracle}(\phi, \cdot),
\end{equation*}
and let $\widehat{x}^p$ denote an arbitrary but fixed maximizer of $|p|$. Lipschitz continuity of $|p|$ implies
\begin{align*}
    \Pprob\left[\vert p(x^\phi_{\operatorname{O}})\vert\geq\cnorm{p}-\e/2M\right]&=\Pprob\left[ \bigcup^{\mathcal{N}(\phi)}_{j=1} \left\{ \vert p(X^\D_j)\vert\geq\cnorm{p}-\e/2M \right\}\right]\\&\geq\Pprob\left[ \bigcup^{\mathcal{N}(\phi)}_{j=1} \left\{X^\D_j \in B_{\e/2ML_{p}}(\widehat x^p)\right\}\right]=1- \prod^{\Ncal(\phi)}_{j=1} \Pprob\left[X^\D_j \not\in B_{\e/2ML_{p}}(\widehat x^p)\right] \\
    & \geq     1-\left(1-V\left(\min\left\{1, \frac{\e}{2ML_{p}\rho_\D}\right\}\right)\right)^{\mathcal{N}(\phi)}\geq\Pcal.
\end{align*}
Since the sequence $\seq{X^\D_j}_{j \in \N}$ is assumed to be independent of $\bar{\mathcal{H}}$, \eqref{inexactabstractguarantee} follows.
\end{proof}

In order to verify \eqref{eq:samplinginexact}, we consider a doubly indexed family $\seq{X^{\D}_{k,j}}$ of i.i.d. copies of $X^\D$ and apply Theorem \ref{thm:measuniform} in iteration $k$ with
\begin{equation*}
\phi_k=(p_k,\e_k, \Pcal),~~\seq{X^{\D}_{k,j}}_{j},~~\bar{\mathcal{H}}= \F_k.
\end{equation*}
Replacing $\Pcal$ by $\Pcal_k$, this also verifies \eqref{eq:samplinglazy}. In order to exploit the lazy update mechanism, we can, e.g., evaluate $|p(X^\D_j)|$ in \eqref{eq:samplingtwoarg} sequentially and choose the lazy candidate point as 
    \begin{equation}
        x^{\operatorname{lazy}}_{\operatorname{O}}=x_{\operatorname{O}}+\sum_{i\geq 1}\left(X_i^\D-x_{\operatorname{O}}\right)\mathds{1}_{\{\Ncal(\phi)\geq i\}\cap\{\varphi(u,X_i^\D)\geq\e\}\cap\{\varphi(u,X_j^\D)<\e,~ j<i\}},
    \end{equation}
i.e., we stop sampling once an index satisfies $\varphi(u,X_j^\D(\omega))\geq\e$. In this case, the sampling oracle requires $q_u$ as additional input. 

Finally, we can incorporate the support of the current iterate, i.e., $\mathbf{x} \in \D^N$, by a measurable selection
\begin{equation*}
  x_{\operatorname{O}} \in \argmax_{x\in\left\{X^\D_1, \dots, X^\D_{\mathcal{N}(\phi)}, x_1, \dots,x_N \right\}} |p(x)|.
\end{equation*}

\subsection{A stochastic branch-and-bound ansatz}\label{subsection: adaptive sampling}

Next, we consider an adaptive sampling ansatz described in Algorithm \ref{alg: sampling oracle}. In order to motivate it, consider $p \in \C^2  $, a global maximizer $\widehat{x}^p \in \D$ of $|p|$ as well as a Lipschitz constant $L_p>0$ of $|p|$. Fixing a radius $\rho>0$, we note that every $x \in B_\rho(\widehat{x}^p) \cap \D$ satisfies
\begin{equation*}
\cnorm{p} \leq |p(x)|+ L_p |x-\widehat{x}^p| \leq |p(x)|+ L_p \rho.
\end{equation*}
In particular, if $\mathcal{S} \subset \D$ is a finite subset, we have that
\begin{equation} \label{eq:negsampling} 
|p(x)|< \max_{x  \in \S}|p(x)|-L_p \rho ~~\Rightarrow~~ x \not\in B_\rho(\widehat{x}^p)
\end{equation} 
for any global maximizer $\widehat{x}^p$ of $|p|$. We now select
\begin{equation*}
    x_{\operatorname{O}} \in \argmax_{x \in \S} |p(x)|,
\end{equation*}
where $\S$ is a finite set of points that is refined over successive sampling rounds associated with decreasing radii $\rho_{l+1}= \Delta_\ell \rho_{l} $, $\Delta_\ell \in(0,1)$. Each of these rounds, indexed by $l\in\N$, alternates between sparsifying the candidate set based on \eqref{eq:negsampling} and introducing new points by localized sampling around $x\in \S$. The introduction of new points is performed using countable families $(X^\D_j)_{j\in\N}$ and $(X_{l,j})_{l,j\in\N}$ of i.i.d. copies of $X^\D$ and $X$, respectively. The minimal sample size of this localized sampling is given by a fixed parameter $\Ncal_0$. Similar to the previous section, we can realize Algorithm \ref{alg: sampling oracle} by a measurable mapping
\begin{equation*}
x_{\operatorname{O}}=\operatorname{SamplingOracle}(\phi,\omega),~~~~\operatorname{SamplingOracle} \colon \mathcal{R} \times \Omega  \to \D, 
\end{equation*}
where we omit $\Ncal_0$ from the notation and assume a measurable tie-breaking rule for the selection in line~\ref{line: tie breaker}.

In order to verify the sampling guarantees \eqref{eq:samplinginexact} and \eqref{eq:samplinglazy}, we first discuss the number of sampling rounds $\ell$ and the reduction factor $\Delta_\ell \in (0,1)$. More in detail, given $\phi \in \mathcal{R}$, we choose $\ell=\ell(\phi) \in \N$ minimal with
\begin{equation} \label{eq:initiallcond1}
\ell \geq \log_{\Delta_\ell}\left(\frac{\e}{2ML_{p}\rho_\D}\right),~~\Delta_\ell=V^{-1}\left(1-\sqrt[\Ncal_\ell]{1-\sqrt[\ell]{\Pcal}}\right),
\end{equation}
where $\Ncal_\ell=\max\{\Ncal^{\min}_\ell, \Ncal_0\}$ and $\Ncal^{\min}_\ell\in\N_{\geq2}$ is minimal with 
\begin{equation} \label{eq:initiallcond2}
    1-\sqrt[\Ncal^{\min}_\ell-1]{1-\sqrt[\ell]{\Pcal}} \in V([0,1]).
\end{equation}
We then set $\Ncal_\ell=\Ncal_{\ell(\phi)}$ and $\Delta_\ell=\Delta_{\ell(\phi)}$. We briefly discuss the possibility and measurability of this choice in Lemma~\ref{lemma: sampling well defined}. From now on, we silently assume that the prerequisites of Lemma~\ref{lemma: sampling well defined} hold. For convex $\D$, we note that this holds, e.g., for $V$ from \eqref{eq: bound on local prob}.





\begin{algorithm}
    \caption{Adaptive sampling}
    \label{alg: sampling oracle}
    \KwIn{$\phi=(p,\e,\Pcal)$ for $p\in\mathcal{C}^2$, $\e>0$, and $\Pcal\in(0,1)$, realization $\omega\in\Omega$.}
    \KwOut{Sampled point $x_{\operatorname{O}}\in\D$.}
    Select $\ell$, $\Ncal_\ell$, and $\Delta_\ell$ according to \eqref{eq:initiallcond1}-\eqref{eq:initiallcond2}\\
    $\S\leftarrow\set{X^\D_1(\omega),\cdots,X^\D_{\Ncal_\ell}(\omega)}$\\
    \For{$l=1,\cdots,\ell-1$}{
        $\rho\leftarrow\left(\Delta_\ell\right)^l\cdot\rho_\D$\\
        $\S\leftarrow\operatorname{Sparsify}(\S,p,\rho)$\\
        $\S_+\leftarrow\emptyset$\\
        \For{$x\in\S$}{
            $\S_+\leftarrow\S_+\,\cup\set{Q(X_{l,1}(\omega),x,\rho),\cdots,Q(X_{l,\Ncal_\ell}(\omega),x,\rho)}$\\
        }
        $\S\leftarrow\S_+\cup\S$\\
    }
    $x_{\operatorname{O}}\leftarrow$ element of $\argmax_{x\in\S}\vert p(x)\vert$\label{line: tie breaker}\\
    \Return $x_{\operatorname{O}}$
\end{algorithm}

\begin{algorithm}
    \caption{$\operatorname{Sparsify}$}
    \label{alg: sparsify}
    \KwIn{Sample $\S$, function $p$, radius $\rho$.}
    \KwOut{Sparsified sample $\S$.}
    $m^\S\leftarrow\max_{x\in\S}\vert p(x)\vert$\\
    \For{$x\in\S$}{
        \If{$\vert p(x)\vert < m^\S - L_{p}\rho$}{
            $\S\leftarrow\S\,\backslash\,\{x\}$
        }
    }
    \Return $\S$
\end{algorithm}



\begin{theorem}\label{theorem: adaptive sampling}
    Assume that $\phi$ is an $\mathcal{R}$-valued, $\H-\mathfrak{R}$-measurable random variable and define 
    \begin{equation*}
        x_{\operatorname{O}} \colon \Omega \to D~~\text{with}~~x_{\operatorname{O}}(\omega)=\operatorname{SamplingOracle}(\phi(\omega), \omega),
    \end{equation*}
    where $\operatorname{SamplingOracle}$ is given by Algorithm~\ref{alg: sampling oracle}. Then $x_{\operatorname{O}}$ is $\H$-measurable. If $\bar{\mathcal{H}} \subset \mathcal{H}  $ is a $\sigma$-algebra, $\phi$ is $\bar{\mathcal{H}}-\mathfrak{R}$-measurable, and the families $(X^\D_j)_{j\in\N}$ and $(X_{l,j})_{l,j\in\N}$ are independent of each other and jointly independent of $\bar{\mathcal{H}}$, then we have
    \begin{align} \label{adaptiveabstractguarantee}
        \Pprob\left[\vert p(x_{\operatorname{O}})\vert\geq\cnorm{p}-\e/2M \st \bar{\mathcal{H}}\right]\geq\Pcal.
    \end{align}  
\end{theorem}
\begin{proof}
    The measurability can be shown analogously to Appendix~\ref{section: measurability}, using Lemma~\ref{lemma: sampling well defined}. Now, let us fix $\phi$ and consider $x^\phi_{\operatorname{O}}=\operatorname{SamplingOracle}(\phi,\cdot)$. It is clear that Algorithm~\ref{alg: sampling oracle} terminates after $\ell(\phi)-1$ passes of the outer loop. Let us write $\rho_l=(\Delta_{\ell(\phi)})^l\cdot\rho_\D$ for $l\leq\ell(\phi)$ and let $\widehat x^p$ be a measurably selected maximizer of $\vert p\vert$. Define $x^\phi_{\operatorname{O},l}$ as a measurably selected element of $\argmin_{x\in\S_l}\Vert x-\widehat x^p\Vert$ where, for $l=1,\cdots,\ell(\phi)-1$, $\S_l$ is the sampled set at the beginning of the $l$-th pass of the outer loop, and $\S_{\ell(\phi)}$ is the sampled set at the termination of Algorithm~\ref{alg: sampling oracle}. Notice that, by construction, if $x^\phi_{\operatorname{O},l}\in B_{\rho_l}(\widehat x^p)$, then $x^\phi_{\operatorname{O},l}$ is not removed from $\S_l$ by the Sparsify routine. Conditional on the preceding sampling rounds, the independence of the samples $(X_{l,j})$ and \eqref{eq: sampling V bound} thus yield a probability of at least $1-(1-V(\Delta_{\ell(\phi)}))^{\Ncal_{\ell(\phi)}}$ of sampling a point in $B_{\rho_{l+1}}(\widehat{x}^p)$. By construction, we also have $\left\vert p\left(x^\phi_{\operatorname{O}}\right)\right\vert\geq\left\vert p\left(x^\phi_{\operatorname{O},\ell(\phi)}\right)\right\vert$ and $\rho_{\ell(\phi)}\leq\e/2ML_p$. In summary, we estimate
    \begin{align}
        \Pprob&\left[\left\vert p\left(x^\phi_{\operatorname{O}}\right)\right\vert\geq\cnorm{p}-\e/2M\right]\geq\Pprob\left[\left\vert p\left(x^\phi_{\operatorname{O},\ell(\phi)}\right)\right\vert\geq\cnorm{p}-\e/2M\right]\geq\Pcal\left[x^\phi_{\operatorname{O},\ell(\phi)}\in B_{\e/2ML_p}(\widehat x^p)\right]\\
        &\geq\Pprob\left[\set{x^\phi_{\operatorname{O},1}\in B_{\rho_1}(\widehat x^p)}\cap\cdots\cap\set{x^\phi_{\operatorname{O},\ell(\phi)}\in B_{\rho_{\ell(\phi)}}(\widehat x^p)}\right]\\
        &=\prod_{l=1}^{\ell(\phi)}\Pprob\left[x^\phi_{\operatorname{O},l}\in B_{\rho_l}(\widehat x^p)\st\set{x^\phi_{\operatorname{O},1}\in B_{\rho_{1}}(\widehat x^p)}\cap\cdots\cap\set{x^\phi_{\operatorname{O},l-1}\in B_{\rho_{l-1}}(\widehat x^p)}\right]\\
        &\geq\prod_{l=1}^{\ell(\phi)}\left(1-\left(1-V(\Delta_{\ell(\phi)})\right)^{\Ncal_{\ell(\phi)}}\right)=\Pcal,
    \end{align}
    where, in the last equality, we use \eqref{eq:initiallcond1}. The rest of the proof follows by an argument analogous to the one in Theorem~\ref{thm:measuniform}.
\end{proof}

\begin{remark}
    We emphasize that the above proof covers the basic form of the proposed sampling method, but remains valid if further measurable manipulations are applied to the point $x_{\operatorname{O}}$ as long as they improve on the value of $|p(x_{\operatorname{O}})|$. In practice, this can, e.g., be realized by performing additional Newton steps on the sampled points to exploit curvature of the dual variable in the asymptotic regime. Similarly, multiple points can be returned by the sampling oracle as long as at least one point performs at least as well as $x_{\operatorname{O}}$. 
\end{remark}

An oracle that abides more closely to the lazy approach can be constructed by adding a check of the form $\varphi(u,x)\geq\e$ in every pass of the outer loop of Algorithm~\ref{alg: sampling oracle} and providing $q_u$ as additional input. In this case, the above proof can be adapted using arguments similar to those at the end of Section~\ref{subsec:uniform}.

\section{Numerical experiments}\label{sect: numerics}

In this section, we present numerical experiments that serve to illustrate the derived convergence results and establish randomized point insertion as a competitive alternative for sparse minimization problems over Radon measures. In particular, we compare the algorithms introduced in Sections~\ref{section: rpdap} and \ref{sect: rnlgcg}, RPDAP, RLPDAP, and RNLGCG,  with their deterministic counterparts, PDAP, LPDAP, and NLGCG. In line with heuristics used in previous works, we define the latter by replacing the random $\operatorname{SamplingOracle}$ with an approximate solution of 
\begin{equation*}
    \widehat{x}^k \in \argmax_{x \in \D}  |p_k(x)|,
\end{equation*}
which we obtain by parallel runs of a fixed number of Newton steps, initialized on the nodes of a fixed uniform quadrilateral grid on $\D$. Throughout this section, we refer to (R)PDAP as inexact methods, and to (R)LPDAP and (R)NLGCG as lazy methods.

Beyond illustrating our convergence results, the goals of our experiments are twofold. First, as mentioned in the introduction, we aim to highlight that point insertion primarily serves as a globalization strategy, while the additional acceleration steps ensure fast convergence once the algorithm enters the asymptotic regime. In comparison to deterministic, grid-based heuristics, randomized point insertion exhibits more robust convergence behavior without sacrificing speed, in particular for higher-dimensional parameter domains $\D$. Moreover, our results emphasize the necessity of acceleration steps in conditional gradient-based solution algorithms for problem \eqref{eq: problem setting}. Second, we compare single-sample oracles, as described in Section~\ref{subsec:singlesample}, with the adaptive procedure provided in Section~\ref{subsection: adaptive sampling}. While the practical realization of the latter incorporates certain heuristics, see the discussion below, we observe that sampling more points per outer iteration reduces variability across runs and improves the overall convergence behaviour. This further supports the interpretation of point insertion as a globalization strategy since the additional computational cost of sampling many points per iteration is easily offset by reaching the asymptotic, fast convergence regime earlier.

We emphasize that the second-order conditions in Section \ref{subsec:secondorder} are, in general, hard to verify, both a priori and a posteriori. Accordingly, the numerical experiments are intended to illustrate the predicted asymptotic convergence behavior rather than to verify the underlying structural assumptions.
\subsection{Implementation details}

All algorithms are initialized at $u_1=0$ and $\e_1=\max\set{1, J(u_1)/4}$. We run them for a maximum of $\num{10000}$ iterations and terminate them whenever $\e_k\leq\texttt{TOL}=2\cdot10^{-13}$. In the case of randomized methods, this is motivated by Proposition~\ref{prop: termination} while we refer to \cite[Theorem 4.5]{hnatiuk2025lazifyingpointinsertionalgorithms} for the deterministic case. In the single-sample approach from Section~\ref{subsec:singlesample}, we perform a time-based termination after at most 1800s.

If not specified otherwise, randomized methods are equipped with the adaptive oracle given by Algorithm~\ref{alg: sampling oracle}, where we define $Q$, $X$, and $V$ as in \eqref{eq: Q circle} and \eqref{eq: bound on local prob}. To compute $V^{-1}$, we apply a bisection method on $V$. The minimal sample size $\Ncal_0$ in \eqref{eq:initiallcond1}-\eqref{eq:initiallcond2} is fixed at $\Ncal_0=200$.

In Algorithm~\ref{alg: sampling oracle}, once the outer loop is exited, we further improve the resulting sample $\S$ by running Newton's method for optimizing $\vert p_k\vert$, initialized on $\S$. In this case, and in the optimization of $\vert p_k\vert$ on a grid in deterministic methods, we perform up to five iterations of Newton's method, initialized in parallel at every point of the corresponding starting set. In the case of lazy methods, we stop these iterations early if we find a point $x$ with $\varphi(u_k,x)\geq\e_k$. We also perform this check in every pass of the outer loop of Algorithm~\ref{alg: sampling oracle}. Similarly, in all accelerated methods, we compute $x^k_{\operatorname{Newt}}$, and we use up to five iterations of Newton's method to do so instead of one.

In each algorithm, instead of constructing $\A_k^+$ by adding a single new point $x^k_+$, multiple points are added, chosen among those computed during the optimization of $\vert p_k\vert$. They are selected based on the value of $\vert p_k\vert$ and their dispersion in $\D$. All selected points $x$ satisfy $\vert p_k(x)\vert>\alpha$, which means that their addition decreases the objective, while adding suboptimal, but dispersed points accelerates exploration. We refer to the implementation code for the precise rules.

Inside the inner loop of Algorithm~\ref{alg: RNLGCG}, the Newton step is performed $T=10$ times and augmented by a gradient step with an Armijo step size whenever the Newton direction is either not computable or yields ascent. In all cases, the problem \eqref{eq:Ak1subprob} is solved by a globalized semi-smooth Newton method \cite{dissertationMilzarek,Pieperdissertation}.

Our main optimality measure is the objective residual, which we approximate by $r_J(u)\approx J(u)-J(\widehat{u})$, where $\widehat{u}$ is the best solution encountered during testing. Results for randomized algorithms are aggregated over 10 runs. In the figures, solid lines represent mean values, while the shaded region represents one standard error, computed using the same runs.


The experiments are performed on an AMD 6900HS laptop CPU with 16GB of RAM. We use \texttt{Python 3.11}, with scientific computing capabilities provided by \texttt{NumPy}. The corresponding code is available on GitHub\footnote{\url{https://github.com/arsen-hnatiuk/randomized-pdap}}.

\subsubsection{Heuristics}\label{sect: heuristic}
While our implementation follows the structure of the proposed methods, we nevertheless introduce several heuristic adjustments to improve practical efficiency. First and foremost, we note that the required number of samples and sampling rounds in Algorithm \ref{alg: sampling oracle} explode rapidly as $\varepsilon \searrow 0$. We alleviate this by replacing $\e/2ML_{p}$ in \eqref{eq:initiallcond1} with a fixed radius $R_p>0$. Indeed, assuming the second-order conditions in Section \ref{subsec:secondorder}, $|p_k|$ is strongly concave in the vicinity of the optimal support points if $r_J(u_k)$ is sufficiently small, see Appendix \ref{app:asymptotics}. Hence, choosing $R_p>0$ small enough, we eventually sample close to the global maximizers of $|p_k|$, which allows an accurate approximation of the latter by the additional Newton steps as described above.

Since the radius $R_p$ plays a similar role to the width of the grid on which $\vert p_k\vert$ is optimized in the deterministic methods, we link the two to improve comparability. Unless stated otherwise, we set $R_p$ in randomized methods equal to the maximal distance of a point in $\D$ to a node of the optimization grid in deterministic methods. For example, a $10\times10$ grid on $\D=[0,1]^2$ corresponds to $R_p=1/(10\sqrt2)$.

Second, note that the lazy update step \eqref{eq: practical eps and Pcal for lazy} pushes  $\Pcal_k$ towards 1 at the rate of $\e_k^3\rightarrow 0$. To avoid numerical issues, we fix $\Pcal_k=\Pcal$. More in detail, for both inexact and lazy methods, we prescribe $q \in (0,1)$ and choose $\mathcal{N}_\ell=\max\{\mathcal{N}_0, \mathcal{N}^{\min}_\ell\}$ where $\mathcal{N}^{\min}_\ell \geq 2$ is chosen minimally with
\begin{equation*}
1- \sqrt[\mathcal{N}^{\min}_\ell-1]{1-q} \in V([0,1]).
\end{equation*}
Subsequently, we set
\begin{equation*}
\Delta_\ell=V^{-1}\left(1-\sqrt[\Ncal_\ell]{1-q}\right),~~
\ell=\left\lceil  \log_{\Delta_\ell}\left(\frac{R_p}{\rho_\D}\right) \right \rceil.
\end{equation*}
Hence, once $q$ is fixed, $\ell$, $\mathcal{N}_\ell$ as well as $\Delta_\ell$ and $\mathcal{P}= q^\ell$ are uniquely determined. We choose $q=1-10^{-6}$ in inexact methods and $q=1-10^{-16}$ in lazy algorithms. 

Moreover, the global Lipschitz constant $L_p$ of the dual variable in Algorithm \ref{alg: sparsify} is in general not available. In our implementation, we estimate $L_p$ locally via $\Vert\nabla p(x)\Vert$, $x \in \mathcal{S}$. Moreover, after running Algorithm \ref{alg: sparsify}, we further sparsify the sample $\mathcal{S}$ by initializing $\bar{\mathcal{S}}=\emptyset$ and iterating
\begin{equation*}
\bar{\mathcal{S}}= \bar{\mathcal{S}} \cup     \{\bar x\},~~\bar{x} \in \argmax_{x \in \mathcal{S}}|p_k(x)|,~~\mathcal{S}=\mathcal{S} \setminus B_\rho(\bar x)
\end{equation*}
until $\mathcal{S}=\emptyset$. Subsequently, we assign $\mathcal{S} \leftarrow \bar{\mathcal{S}}$.

While these modifications no longer ensure the sampling guarantees in \eqref{eq:samplinginexact} and \eqref{eq:samplinglazy}, we note that the described heuristics still imply
\begin{equation*}
  |p_k(x_{O})| \geq \max_{x \in \mathcal{S}_l} |p_k(x)| \geq \max_{j=1, \dots, \Ncal_\ell } |p_k(X^\D_j(\omega))|.  
\end{equation*}
Hence, the dimension-dependent, global convergence result of Theorem \ref{thm:sublinearsinglesample} as well as the fast convergence results of Theorem \ref{thm:asymptoticlinear} and Theorem \ref{thm:asymptoticquadratic}, respectively, still hold, albeit with worse asymptotic scaling of the fast convergence probability,
\begin{equation*}
    \max \left\{1- \frac{C_{\operatorname{single}}}{\Delta \bar k^{1/(d+1)}},0\right\}.
\end{equation*}

Finally, in Algorithm~\ref{alg: RNLGCG}, we do not perform the second coefficient optimization in line~\ref{line: second coef in NLGCG} as we observed that it does little to improve practical performance in the current examples. In all experiments, the problem is sufficiently well-conditioned for the inner Newton iterations to optimize the position-coefficient pairs to a point at which additional coefficient optimization is redundant. However, from a theoretical perspective, we also point out that line~\ref{line: second coef in NLGCG} enables the derivation of Propositions \ref{prop:PLKeasy} and \ref{prop:PLKharder}. Subsequently, the latter are used to derive the convergence rates for the iterates. In contrast, fast convergence of the residual $r_J(u_k)$ merely relies on the quadratic convergence provided by the Newton steps as well as the merging lemma, Lemma \ref{lem:quantmerging}. Thus, it still holds without line~\ref{line: second coef in NLGCG}.

\subsection{Experiments}

\subsubsection{Signal processing} \label{subsec:signal}

\begin{figure}[ht]
\centering
\begin{subfigure}[b]{.32\textwidth}
  \centering
  \includegraphics[width=\linewidth]{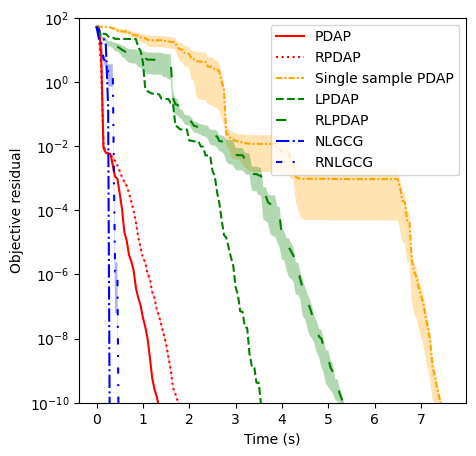}
  \caption{Objective residuals per tested algorithm.}
  \label{fig: signal residuals}
\end{subfigure}
\hfill
\begin{subfigure}[b]{.32\textwidth}
  \centering
  \includegraphics[width=\linewidth]{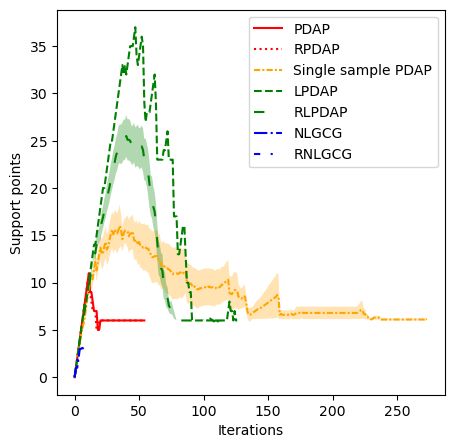}
  \caption{Support sizes per tested algorithm.}
  \label{fig: signal supports}
\end{subfigure}
\hfill
\begin{subfigure}[b]{.32\textwidth}
  \centering
  \includegraphics[width=\linewidth]{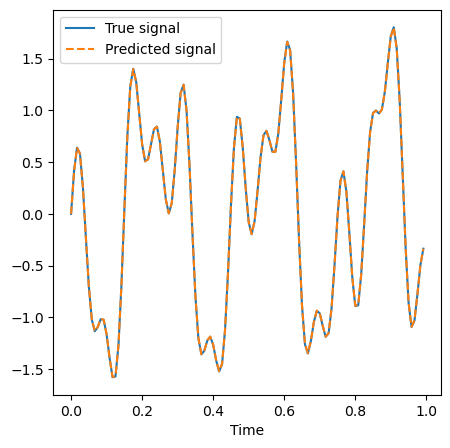}
  \caption{True signal and computed solution.}
  \label{fig: signal solution}
\end{subfigure}
\caption{Signal processing experiment.}
\label{fig: signal processing}
\end{figure}

In the first experiment, we consider the recovery of source frequencies from an intercepted signal, similar to \cite[Section~7.2]{hnatiuk2025lazifyingpointinsertionalgorithms}. For this purpose, we discretize the time interval $[0,1]$ into $120$ equidistant points $t_i$ and define the kernel
\begin{equation}
    \kappa(x)=\left(\sin(2\pi t_1x),\cdots,\sin(2\pi t_{120}x)\right)^\top\in\R^{120}\eqqcolon Y,
\end{equation}
where $x$ is a frequency from the domain $\D=[0,60]$. The true frequency distribution is given by
\begin{equation*}
    u^\dagger=-1\delta_{3.125}+0.7\delta_7+0.5\delta_{\sqrt{179}},
\end{equation*}
which generates the signal $y^\dagger=Ku^\dagger$ displayed in Figure \ref{fig: signal solution}. Finally, we use the quadratic loss function $F(y)=\frac{1}{2}\Vert y-y^\dagger\Vert_Y^2$ as well as $\alpha=0.1$. The computed reconstruction is visually indistinguishable from $y^\dagger$, see again Figure \ref{fig: signal solution}.

Regarding the grid-based heuristics in the deterministic methods, we consider a discretization of $\D$ using 80 equidistant points. Accordingly, the radius $R_p$ in the adaptive sampling heuristic is set to $R_p=3/8$. In this example, the separation radius for the local merging in Algorithm~\ref{alg: local merging} is chosen as $R=0.1$.

We report the computed results regarding the residuals as well as the support sizes in Figures~\ref{fig: signal residuals} and \ref{fig: signal supports}, respectively. First and foremost, we note that all deterministic and randomized methods converge in a few seconds to a tolerance of $10^{-10}$. However, all PDAP variants exhibit larger support sizes due to clustering phenomena arising from the lack of merging and point moving steps. In contrast, both versions of NLGCG recover three well-separated Dirac-Deltas. Focusing on the comparison of inexact and lazy methods, we make similar observations as in \cite{hnatiuk2025lazifyingpointinsertionalgorithms}; since $\D$ is an interval, and thus can be covered well by a relatively small equidistant grid, the benefit of early termination offered by lazy steps does not outweigh their reduced precision. Compared to (R)PDAP, lazy variants require more iterations and exhibit larger support sizes and, in the randomized case, a larger variability over different runs. 

Note that the gap in computational time between RPDAP and RLPDAP is further exacerbated by the larger sample sizes in the latter, caused by the choice of $\Pcal$. Finally, both variants of NLGCG outperform their PDAP counterparts, which we relate to their rapid convergence once the asymptotic regime is reached, see Theorem \ref{thm:asymptoticquadratic}, as well as their lessened reliance on point insertion due to the movement of existing support points via Newton steps. This further supports our interpretation of point insertion as a globalization mechanism, while the eventual fast convergence of the Newton steps offsets the additional computational demand of the inner iterations in NLGCG.

Overall, we observe a slight advantage in computational time for the deterministic algorithms compared to their randomized variants since, in this one-dimensional experiment, the approximate solution of the point insertion problem via the gridding heuristic is computationally less demanding than the adaptive sampling procedure.

Finally, we compare (R)PDAP to a PDAP variant incorporating the single sample oracle of Section \ref{subsec:singlesample}. While it produces smaller support sizes compared to the lazy PDAP implementations, only a fraction of its outer iterations result in the insertion of new points. This leads to a larger variance in both convergence behavior and support size. In particular, we observe that towards the end of the runs, both support sizes and residuals plateau, which we attribute to the difficulty of identifying sufficiently improving candidate points.

\subsubsection{Gaussian mixture models} \label{subsec:Gaussianmixtures}
As a second example, we investigate the problem of recovering a probability distribution from a finite random sample using a Gaussian mixture model, see, e.g., \cite[Section 3]{decastro2025fastpartoverparameterizedstochasticgradient} and \cite{supermix}. More in detail, we aim at the recovery of a probability distribution $\mathfrak{d}^\dagger$ on $\R^d$ from a finite i.i.d. sample $\S=\{w_i\}_{i\leq \Ncal_\S}$ drawn from $\mathfrak{d}^\dagger$, i.e., from observing the empirical measure
\begin{equation*}
    \mathfrak{d}_\S= \frac{1}{\Ncal_\S} \sum_{w \in \S} \delta_w.
\end{equation*}
We further assume that
\begin{equation}\label{eq: supermix distribution}
\mathfrak{d}^\dagger\sim \mathfrak{q} \ast u^\dagger=\int_\D\mathfrak{q}(x-\cdot)d u^\dagger(x)
\end{equation}
for a given Gaussian kernel $\mathfrak{q}$ and an unknown measure $u^\dagger \in \mathcal{M}^+(\D)$. In order to compare $\mathfrak{d}^\dagger$ and $\mathfrak{d}_\S$, let $Y=H_\mathfrak{g}$ denote the reproducing kernel Hilbert space (RKHS) associated with a Gaussian $\mathfrak{g}$ and define the kernel mean embedding
\begin{equation*}
\mathcal{E}_\mathfrak{g} \colon \mathcal{M}(\R^d) \to H_\mathfrak{g}, \quad \mathfrak{d}\mapsto \mathfrak{g} \ast \mathfrak{d}.     
\end{equation*}
Moreover, set
\begin{equation*}
Ku= \mathcal{E}_\mathfrak{g} \left( \mathfrak{q} \ast u \right),~~y_\mathfrak{d}=\mathcal{E}_\mathfrak{g}\mathfrak{d}_\S ,~~F(y)= \frac{1}{2} \norm{y-y_\mathfrak{d}}^2_{Y},
\end{equation*}
where we identify $\mathfrak{q} \ast u$ with its induced measure on $\R^d$ and equip $H_\mathfrak{g}$ with its canonical inner product and norm. In particular, we  calculate
\begin{equation*}
(Ku,Kv)_{Y}= \int_{\D \times \D} (\mathfrak{q} \ast \mathfrak{g} \ast \mathfrak{q})(x-z)~\mathrm{d}u(x) \mathrm{d}v(z),~~(Ku,y_\mathfrak{d})_{Y}=    \frac{1}{\Ncal_\S} \sum_{w \in \S} \int_\D (\mathfrak{g} \ast \mathfrak{q})(x-w)~\mathrm{d}u(x),
\end{equation*}
noting that these integrals can be evaluated explicitly if $u$ and $v$ are sparse. 
  
Our implementation of this setting builds upon the code used in  \cite{decastro2025fastpartoverparameterizedstochasticgradient}, which can be accessed online\footnote{\url{https://forge.inrae.fr/njouvin/particle_blasso}}.

\begin{figure}[ht]
\centering
\begin{subfigure}[b]{.32\textwidth}
  \centering
  \includegraphics[width=\linewidth]{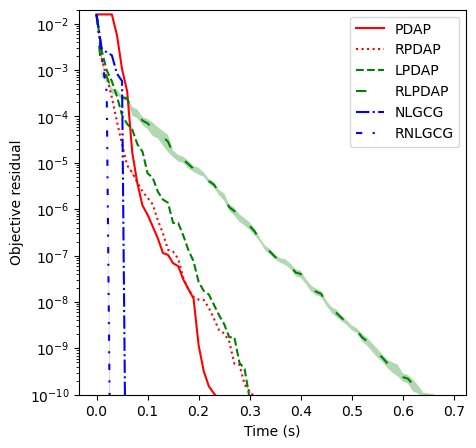}
  \caption{Objective residuals per tested algorithm.}
  \label{fig: rkhs residuals}
\end{subfigure}
\hfill
\begin{subfigure}[b]{.32\textwidth}
  \centering
  \includegraphics[width=\linewidth]{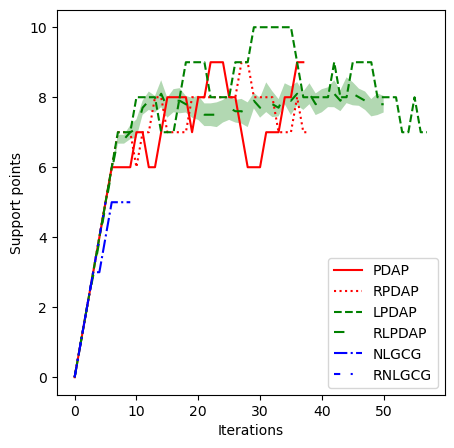}
  \caption{Support sizes per tested algorithm.}
  \label{fig: rkhs supports}
\end{subfigure}
\hfill
\begin{subfigure}[b]{.32\textwidth}
  \centering
  \includegraphics[width=\linewidth]{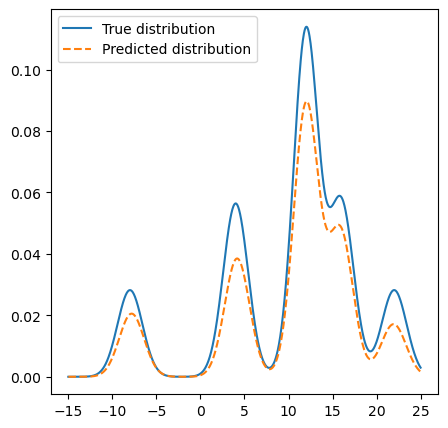}
  \caption{True distribution and computed distribution.}
  \label{fig: rkhs solution}
\end{subfigure}
\caption{One-dimensional reproducing kernel Hilbert space experiment.}
\label{fig: rkhs}
\end{figure}

\paragraph{One-dimensional experiment} \label{subsubsec:onedrkhs}
As a starting point, we replicate the one-dimensional example from \cite{decastro2025fastpartoverparameterizedstochasticgradient}. In this case, we choose $\D=[-15,25]\subset\R$ as well as
\begin{equation}
\mathfrak{q} = \mathcal{N}(0, 2),~~u^\dagger=0.1\delta_{-8}+0.2\delta_4+0.4\delta_{12}+0.2\delta_{16}+0.1\delta_{22},~~\mathfrak{g} = \mathcal{N}(0, 1),
\end{equation}
where we again identify densities with associated measures. Moreover, we set $\Ncal_\S=400$ and $\alpha=10^{-2}$. The separation radius for Algorithm~\ref{alg: local merging} is set to $R=1.5$ while we consider a grid of merely $6$ equidistant points for the grid-based heuristic. Accordingly, the radius $R_p$ for the sampling heuristic is set to $R_p=10/3$. The computed results are shown in Figure~\ref{fig: rkhs}. Note that the discrepancy between $\mathfrak{d}^\dagger$ and its reconstruction is due to regularization and the finite sample size.

\begin{figure}[ht]
\centering
\begin{subfigure}[b]{.49\textwidth}
  \centering
  \includegraphics[width=\linewidth]{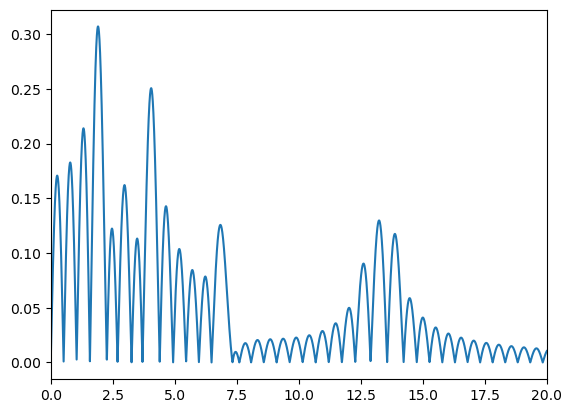}
  \label{fig: rkhs intermediate dual variable}
\end{subfigure}
\hfill
\begin{subfigure}[b]{.49\textwidth}
  \centering
  \includegraphics[width=\linewidth]{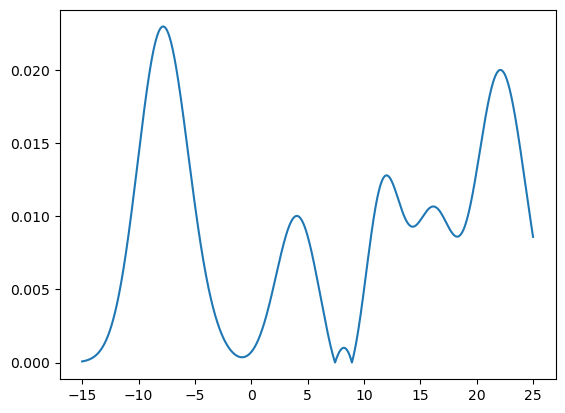}
  \label{fig: rkhs final dual variable}
\end{subfigure}
\caption{Intermediate dual variables in signal (left) and RKHS (right) experiments.}
\label{fig: dual var}
\end{figure}

We make similar observations, both qualitatively and quantitatively, to the signal processing example. Hence, we omit a detailed discussion at this point. However, it is worth pointing out that all algorithms converge faster while the reference measure $u^\dagger$ has a larger support than in the preceding example, and coarser grids as well as larger radii are used in the heuristics. Moreover, we do not observe the same pronounced support growth for lazy PDAP variants, while RLPDAP additionally exhibits less variance. As already discussed in \cite{hnatiuk2025lazifyingpointinsertionalgorithms}, we attribute this improved behavior to the less oscillatory structure of the dual variables in the Gaussian mixture setting, which facilitates the identification of improving candidate points even when using coarser grids and larger sampling radii, see Figure \ref{fig: dual var}.




\paragraph{High-dimensional experiment} \label{subsubsec:highdrkhs}

Finally, we use the RKHS setting to showcase the advantages of randomized algorithms in higher-dimensional examples and investigate the robustness of both deterministic and randomized methods with respect to the radius $R_p$ and the grid size in their respective heuristics. Similar to the one-dimensional experiment, we choose
\begin{equation*}
\D=[-1,1]^5\subset\R^5,~~\mathfrak{q}= \mathcal{N}(0, 5 \cdot 10^{-3} \cdot \operatorname{Id}),~~\mathfrak{g}= \mathcal{N}(0,  10^{-2} \cdot \operatorname{Id}),
\end{equation*}
as well as
    \begin{equation}
 \mathfrak{d}^\dagger\sim \mathfrak{q} \ast u^\dagger \quad \text{with} \quad    u^\dagger= \frac{1}{\sum_{j=1}^        {20}\lambda^\dagger_j}\sum_{j=1}^        {20}\lambda_j^\dagger\delta_{x_j^\dagger},
\end{equation}
where the positions $x_j^\dagger$, also referred to as true sources, are selected randomly in $\D$ while ensuring $\Vert x_j^\dagger-x_i^\dagger\Vert>0.2$, and their corresponding weights $\lambda_j^\dagger$ are uniformly sampled in $[0.2,1]$. We consider $\Ncal_\S=1000$ sampled points, $\alpha=3$, and the separation radius for Algorithm~\ref{alg: local merging} is set to $R=0.1$.


As before, we approximate the objective residual by $r_J(u) \approx J(u)-J(\widehat{u})$, where $\widehat u$ is the measure admitting the smallest objective functional across all runs of the different methods. In this example, we have
\begin{equation*}
    \supp \widehat{u} \subset \bigcup^{20}_{j=1} B_{0.05}(x^\dagger_j),~~\supp \widehat{u} \cap B_{0.05}(x^\dagger_j)\neq\emptyset,~~\#\supp \widehat{u}=20,
\end{equation*}
i.e., each of the Dirac-Delta functionals in $u^\dagger$ is approximated by exactly one Dirac-Delta in $\widehat u$.

In the following, we will refer to a run of any algorithm as ``converged'' if it yields an iterate $u_k$ with $J(u_k)-J(\widehat u)\leq10^{-10}$. Similarly, we record a run as ``not converged'' if either $\varepsilon_k \leq 2\cdot10^{-13}$ but $J(u_k)-J(\widehat u)>10^{-10}$ or if the termination criterion is not reached after 1800s. The iteration limit did not play any role in these experiments. Finally, we say that an algorithm identifies the source at $x^\dagger_j$ if its final iterate $u_k$ satisfies
\begin{equation*}
    \supp u_k \cap B_{0.05}(x^\dagger_j) \neq \emptyset.
\end{equation*}

For the grid-based heuristic in deterministic methods, we consider tensor grids with $m$ degrees of freedom in every dimension, $m\in\{3, 4, 5\}$. For randomized methods, we consider sampling radii $R_p\in\{0.6,0.8,1.0\}$. In this example, we also consider single-sample variants of RPDAP, RLPDAP, and RNLGCG, as well as adaptive and single-sample variants of the GCG method, i.e., pure point-insertion without any acceleration steps. As before, all randomized algorithms are run 10 times per configuration.

The results are reported in Tables~\ref{table: deterministic rkhs} and \ref{table: randomized rkhs}. 


\begin{table}[ht]
    \centering
    \begin{tabular}{||c|c|c|c|c|c||}
        \hline
        Algorithm & $m$ & Identified sources & Converged & Objective residual & Convergence time (s) \\
        \hline
        \multirow{4}{*}{PDAP}
            & 3 & 15/20 & No & $4.33\cdot10^{-1}$ & - \\
            & 4 & 19/20 & No & $4.67\cdot10^{-2}$ & - \\
            & 5 & 20/20 & Yes & $10^{-10}$ & 534 \\
        \hline
        \multirow{4}{*}{LPDAP}
            & 3 & 14/20 & No & $4.85\cdot10^{-1}$ & - \\
            & 4 & 19/20 & No & $4.67\cdot10^{-2}$ & - \\
            & 5 & 20/20 & Yes & $10^{-10}$ & 244 \\
        \hline
        \multirow{4}{*}{NLGCG}
            & 3 & 16/20 & No & $3.68\cdot10^{-1}$ & - \\
            & 4 & 19/20 & No & $4.67\cdot10^{-2}$ & - \\
            & 5 & 20/20 & Yes & $10^{-10}$ & 32 \\
        \hline
    \end{tabular}
    \caption{Deterministic algorithms in the high-dimensional RKHS experiment.}
    \label{table: deterministic rkhs}
\end{table}

\begin{table}[ht]
    \centering
    \begin{tabular}{||c|c|c|c|c||}
        \hline
        Algorithm & $R_p$ & Identified sources & Converged runs & Convergence time (s) \\
        \hline
        \multirow{3}{*}{RPDAP}
            & 1.0 & 20.0$\pm$0.0 & 3/10 & 57 $\pm$ 5 \\
            & 0.8 & 20.0$\pm$0.0 & 9/10 & 64 $\pm$ 15 \\
            & 0.6 & 20.0$\pm$0.0 & 10/10 & 77 $\pm$ 20 \\
        Single-sample PDAP & - & 20.0$\pm$0.0 & 9/10 & 864 $\pm$ 458\\    
        \hline
        \multirow{3}{*}{RLPDAP}
            & 1.0 & 19.9$\pm$0.3 & 9/10 & 76 $\pm$ 10 \\
            & 0.8 & 20.0$\pm$0.0 & 10/10 & 99 $\pm$ 6 \\
            & 0.6 & 20.0$\pm$0.0 & 10/10 & 169 $\pm$ 8 \\
        Single-sample LPDAP & - & 19.9$\pm$0.3 & 9/10 &  996 $\pm$ 359\\ 
        \hline
        \multirow{3}{*}{RNLGCG}
            & 1.0 & 20.0$\pm$0.0 & 10/10 & 20 $\pm$ 7 \\
            & 0.8 & 20.0$\pm$0.0 & 10/10 & 21 $\pm$ 6 \\
            & 0.6 & 20.0$\pm$0.0 & 10/10 & 30 $\pm$ 7 \\
        Single-sample NLGCG & - & 20.0$\pm$0.0 & 10/10 & 73 $\pm$ 34\\ 
        \hline
        RGCG & 0.6 & 11.9$\pm$2.2 & 0/10 & -\\
        Single-sample GCG & - & 0.1$\pm$0.3 & 0/10 & -\\
        \hline
    \end{tabular}
    \caption{Randomized algorithms in the high-dimensional RKHS experiment. The values are expressed as mean $\pm$ standard deviation. For the convergence time, only those runs that converged are used in the computation.}
    \label{table: randomized rkhs}
\end{table}

In this experiment, randomized methods with adaptive sampling outperform their deterministic counterparts. We attribute this, in particular, to their robustness regarding the fixed sampling radius $R_p$, which corresponds to the grid size in deterministic methods. Since $R_p$ and $m$, respectively, govern the amount of parallel Newton iterations in the point insertion step, being able to use a larger $R_p$ without sacrificing convergence leads to significant speedups. We also point out that RNLGCG converges in every single run towards a measure with exactly $20$ support points approximating those of $u^\dagger$. In contrast, all other variants exhibit clustering phenomena.

Moreover, these experiments also highlight the exploratory capabilities of the SamplingOracle. While some runs of R(L)PDAP terminate prematurely due to erroneous fulfillment of the termination criterion, we note that (almost) all runs of RNLGCG and R(L)PDAP identify all 20 sources. In contrast, the deterministic variants remain completely blind to some of them if $m$ is not large enough.

Regarding a comparison between adaptive and single-sample variants of R(L)PDAP and NLGCG, we note that the latter still lead to satisfactory results, however, at a substantially increased mean computation time as well as variance. Similar to the first experiment, we attribute this to the observation that only a fraction of outer iterations sample good candidate points, leading to a later and more randomized entry into the asymptotic regime. Hence, in the adaptive variants, earlier entry into the asymptotic regime offsets the additional computational cost of the adaptive sampling.

Finally, both randomized versions of GCG terminate after 1800s without convergence in any run, usually stopping with residuals of order $r_J(u_k) \approx 10^{0}-10^{-1}$. We note, however, that the adaptive version identifies significantly more sources on average. Overall, these results again support the initial message of the paper, suggesting that the particular point insertion mechanism merely serves as a globalization mechanism while the computational efficiency is due to the incorporation of acceleration mechanisms taking effect in the asymptotic regime.

\appendix

\section{Asymptotic estimates} \label{app:asymptotics}
Throughout the following, we silently assume that Assumption \ref{ass:dualvariable} holds. In particular, the solution $\bar u$ of \eqref{eq: problem setting} is unique and has the form $\bar u=\sum_{j=1}^{\bar N}\bar \lambda_j\delta_{\bar x_j}$.

The next result characterizes the behavior of the dual variables $p_u$ associated with sparse measures with small residual. The proofs follow, mutatis mutandis, from earlier results in \cite{PieperKonstantin2021Lcoa}, and mainly rely on Taylor approximation arguments using the non-degeneracy of the curvature of $\bar p$ around its global extrema as well as the strict complementarity assumption. Thus, we omit a full proof at this point.

\begin{proposition} \label{prop:asymptitcs1}
There is $0 < \Delta_1 \leq r_J(u_1)$ as well as $0 < R'\leq R$ such that for every sparse $u$ with support $\A_u \coloneqq \supp u$ and
\begin{equation*}
 r_J(u) \leq \Delta_1,~~\supp u_\pm \subset \set{x \;|\;p_u(x)=\pm \alpha}   
\end{equation*}
it holds  
\begin{equation*}
\|K(u-\bar u)\|_{Y}+ \|p_u-\bar p\|_{\cC}+\|p_u-\bar p\|_{\cC^{2,1}(\D_R)}  \leq C_{\Delta_1} \sqrt{r_J(u)}
\end{equation*}
for some constant $C_{\Delta_1}>0$, and we have
\begin{equation*}
|p_u(x)| < \alpha~~\text{on}~~\D \setminus \bigcup^{\bar N}_{j=1} B_{R'}(\bar x_j),~~\sign(p_u(x))=\sign(\bar \lambda_j)~~\text{on}~~B_{R'}(\bar x_j).
\end{equation*}
Moreover, on each $B_{R'}(\bar x_j)$, $p_u$ admits a unique local extremum $\bar x^u_j$ with $\nabla p_u(\bar x^u_j)=0$ as well as
\begin{equation*}
\frac{C_{\operatorname{QG}}}{2} \norm{x-\bar x^u_j}^2 \leq |p_u(\bar x^u_j)|-|p_u(x)| \leq\frac{C_{\nabla^2 p}}{2} \norm{x-\bar x^u_j}^2~~\text{on}~~ B_{R'}(\bar x_j),~~\norm{\bar x^u_j-\bar x_j}\leq C_{\operatorname{impl}} \sqrt{r_J(u)}
\end{equation*}
and some constants $C_{\operatorname{QG}}$,~$C_{\nabla^2 p},C_{\operatorname{impl}}>0$.
In particular, it holds
\begin{equation*}
    \A_u \subset \bigcup^{\bar N}_{j=1} B_{R'}(\bar x_j),~~ \operatorname{sign}(\bar \lambda_j) \left( u \mres  B_{R'}(\bar x_j) \right) \in \Mm^+.
\end{equation*}
\end{proposition}

Note that Proposition \ref{prop:asymptitcs1}, in particular, applies to $u=\bar u$. For the sake of readability, we further introduce the following abbreviations
\begin{equation} \label{eq:uabbreviations}
    \A^j_u= \A_u \cap B_{R'}(\bar x_j),~~u^j= u \mres  B_{R'}(\bar x_j),~~\bar\lambda_j^u= u^j(\D),~~\bar \lambda_{\operatorname{min}}=\min_{j=1,\dots, \bar N} |\bar \lambda_j|.
\end{equation}
For every $u, v$ satisfying the assumptions of Proposition \ref{prop:asymptitcs1}, we point out
\begin{equation}\label{eq: asymptotix decomposition}
    u= \sum^{\bar N}_{j=1} u^j,~~\mnorm{u}=\sum^{\bar N}_{j=1} \mnorm{u^j}=\sum^{\bar N}_{j=1} \sign(\bar\lambda_j)u^j(\D)~~\text{if}~~r_J(u) \leq \Delta_1
\end{equation}
as well as
\begin{align*}
\dual*{p_{u}}{u^j}&=\sum_{x \in \A^j_{u}} u(\{x\}) p_{u}(x)=\sum_{x \in \A^j_{u}} |u(\{x\})| |p_{u}(x)|\\ &= \alpha \sum_{x \in \A^j_{u}} |u(\{x\})| = \alpha \mnorm{u^j}= \alpha |u^j(\D)|   
\end{align*}
and
\begin{equation*}
\dual*{p_{v}}{u^j}= \sum_{x \in \A^j_{u}} u(\{x\}) p_{v}(x)=\sum_{x \in \A^j_{u}} |u(\{x\})| |p_{v}(x)|.
\end{equation*}
Next, we present quantitative estimates for the localization of the support $\A^j_u$ of sparse measures as well as for their clustered coefficients $\bar\lambda^u_j$. These rely on ideas similar to \cite{BrediesCarioniFanzonWalter} and improve on the rates presented in \cite{PieperKonstantin2021Lcoa}. Consequently, a full proof is provided.

\begin{proposition} \label{prop:asymptotics2}
There is a $0<\Delta_2 \leq \Delta_1$, where $\Delta_1$ is as in Proposition~\ref{prop:asymptitcs1}, such that for every sparse $u$ with
\begin{equation*}
 r_J(u) \leq \Delta_2,~~\supp u_\pm \subset \set{x \st p_u(x)=\pm \alpha},   
\end{equation*}
it holds
\begin{equation*}
\sup_{x \in \A^j_u} \norm{x-\bar x^u_j}+ \sup_{x \in \A^j_u} \norm{x-\bar x_j}+|\bar\lambda_j^u-\bar\lambda_j| \leq C_{\Delta_2} \sqrt{r_J(u)},~~|\bar\lambda^u_j| \geq \frac{\bar{\lambda}_{\operatorname{\min}}}{2}
\end{equation*}
for every $j$ and some $C_{\Delta_2}>0$.
\end{proposition}
\begin{proof}
Choosing $0<\Delta_2 \leq \Delta_1$ small enough, we have $Ku \in \mathcal{N}(\bar y)$ and thus 
\begin{align} \label{eq:usingstrongconv}
    r_J(u)&=J(u)-J(\bar u)\\&= F(Ku)-F(K\bar u)+ \alpha \mnorm{u}- \alpha \mnorm{\bar u} \geq \alpha \mnorm{u}- \dual{\bar p}{u}+ \frac{\gamma}{2} \|K(u-\bar u)\|^2_Y \notag\\&\geq \frac{C_{\operatorname{QG}}}{2} \sum^{\bar N}_{j=1} \sum_{x \in \A^j_u}|u(\{x\})|\norm{x-\bar{x}_j}^2+ \frac{\gamma}{2} \|K(u-\bar u)\|^2_Y,
\end{align}
where $\gamma$ is the strong convexity constant of $F$, and we use $\alpha \mnorm{\bar u}=\dual{\bar{p}}{\bar u}$ as well as quadratic growth of $\bar p$ on $B_{R'}(\bar x_j)$. 

We first prove the estimate on $\bar\lambda^u_j$. For this purpose, abbreviate
\begin{equation*}
     u^{\operatorname{cl}}= \sum^{\bar N}_{j=1} u(B_{R'}(\bar x_j)) \delta_{\bar x_j}= \sum^{\bar N}_{j=1} \bar\lambda^u_j \delta_{\bar x_j}.
\end{equation*}
We argue similarly to \cite[Proposition 5.25]{PieperKonstantin2021Lcoa} and use the linear independence of the $\kappa(\bar x_j)$, see Assumption \ref{ass:dualvariable}, to estimate
\begin{equation*}
    \|\bar{\boldsymbol{\lambda}}^u-\bar{\boldsymbol{\lambda}} \| \leq C_{\kappa} \|K(u^{\operatorname{cl}}-\bar u)\|_Y \leq  C_{\kappa} \left( \|K(u-\bar u)\|_Y+ \|K_*\|_{Y, \cC^1(\D_R)} \left( \sum^{\bar N}_{j=1} \sum_{x \in \A^j_u} |u(\{x\})|\norm{x-\bar x_j} \right)\right)
\end{equation*}
for some $C_\kappa>0$. While the first term can be estimated by applying Proposition \ref{prop:asymptitcs1}, we treat the second one by using Jensen's inequality as well as \eqref{eq:usingstrongconv} to arrive at 
\begin{align*}
\sum^{\bar N}_{j=1} \sum_{x \in \A^j_u} |u(\{x\})|\norm{x-\bar x_j}\leq M^{1/2} \sqrt{\sum^{\bar N}_{j=1} \sum_{x \in \A^j_u} |u(\{x\})|\norm{x-\bar x_j}^2   }  \leq \sqrt{\frac{2M }{C_{\operatorname{QG}}}} \sqrt{r_J(u)},
\end{align*}
where we note that $\mnorm{u} \leq M$. In summary, we thus have $\|\bar{\boldsymbol{\lambda}}^u-\bar{\boldsymbol\lambda} \|=\mathcal{O}(\sqrt{r_J(u)})$. By potentially decreasing $\Delta_2$ further, the lower estimate on $\bar\lambda^u_j$ follows immediately.

As a consequence, \eqref{eq:usingstrongconv} yields
\begin{equation*}
\min_{x \in \A^j_u} \norm{x-\bar x_j} \leq 2 C^{-1/2}_{\operatorname{QG}} \bar{\lambda}^{-1/2}_{\operatorname{min}} \sqrt{r_J(u)}.
\end{equation*}
We can transfer this estimate to all of $\A^j_u$. Indeed, fix $j$ as well as
\begin{equation*}
    x^{\operatorname{min}}_j \in \argmin_{x \in \A^j_u } \norm{x-\bar x_j},
\end{equation*}
where we drop the superscript $u$ for the sake of readability. Using quadratic growth of $\bar p$ around $\bar x_j$, we estimate
\begin{align} \label{eq:auxiliarymaxdist}
 \frac{C_{\operatorname{QG}}}{2} \max_{x \in \A^j_u}&\norm{x-\bar x_j}^2 \leq \max_{x \in \A^j_u} \left \lbrack \alpha-|\bar p(x)| \right \rbrack \notag\\
 &=(\alpha-|\bar p(x^{\operatorname{min}}_j)|)+ \max_{x \in \A^j_u} \left \lbrack(|\bar p(x^{\operatorname{min}}_j)|-|p_u(x^{\operatorname{min}}_j)|)-(|\bar p(x)|-| p_u(x)|) \right \rbrack \notag
\\& \leq \frac{C_{\nabla^2  p}}{2} \norm{x^{\operatorname{min}}_j-\bar x_j}^2+ \|p_u-\bar p\|_{\C^1(\D_R)} \max_{x \in \A^j_u}\norm{x-x^{\operatorname{min}}_j} \notag
\\& \leq \frac{2C_{\nabla^2  p}}{C_{\operatorname{QG}} \bar{\lambda}_{\operatorname{min}}}
 r_J(u)+ C_{\Delta_1} \sqrt{r_J(u)} \left( 2 C^{-1/2}_{\operatorname{QG}} \bar{\lambda}^{-1/2}_{\operatorname{min}} \sqrt{r_J(u)}+  \max_{x \in \A^j_u} \norm{x-\bar x_j} \right),
\end{align}
where we exploit $\alpha=|p_u(x^{\operatorname{min}}_j)|=|p_u(x)|$ for $x \in \A^j_u$ in the first equality. For the second inequality, we estimate the first term using Proposition \ref{prop:asymptitcs1} while we use a Taylor estimate for $p_u-\bar p$ to note that
\begin{align*}
(|\bar p(x^{\operatorname{min}}_j)|-|p_u(x^{\operatorname{min}}_j)|)&-(|\bar p(x)|-| p_u(x)|) \\ &= \operatorname{sign}(\bar \lambda_j) \left((\bar p(x^{\operatorname{min}}_j)-p_u(x^{\operatorname{min}}_j))-(\bar p(x)- p_u(x))\right) \\ & \leq \|p_u-\bar p\|_{\C^1(\D_R)} \norm{x-x_{\operatorname{min}}^j} \leq \|p_u-\bar p\|_{\C^1(\D_R)} \left(\norm{x^{\operatorname{min}}_j-\bar x_j}+\norm{x-\bar x_j} \right) 
\end{align*}
for every $x\in \A^j_u$ and then apply Proposition \ref{prop:asymptitcs1} again.
Observing that the constants on the right-hand side of \eqref{eq:auxiliarymaxdist} are independent of $x$, Young's inequality finally yields
\begin{equation*}
\max_{x \in \A^j_u }\norm{x-\bar x_j}= \mathcal{O}( \sqrt{r_J(u)}).
\end{equation*}
The remaining estimate then follows by the triangle inequality, finishing the proof.
\end{proof}

We further provide estimates for the gradient and Hessian of $p_u$ on $\A_u$ and $\J_{\bar N}$ in the vicinity of $\bar z$. Since these follow immediately from Assumption~\ref{ass:dualvariable}, see also the discussion at the beginning of Section~\ref{sect: rnlgcg}, they are presented without proof.

\begin{proposition} \label{prop:asymptotics3}
There is $0<\Delta_3 \leq \Delta_2$ such that for every sparse $u$ with 
\begin{equation*}
 r_J(u) \leq \Delta_3,~~\supp u_\pm \subset \set{x \;|\;p_u(x)=\pm \alpha},   
\end{equation*}
as well as any vector $z_u=(\boldsymbol\lambda^u,\mathbf{x}^u)$ with
\begin{equation*}
    \mathbf{x}^u=\left( x^u_1, \dots, x^u_{\bar N} \right),~~x^u_j \in \A^j_u,~~\Vert z_u-\bar z\Vert\leq\Delta_3
\end{equation*}
it holds
\begin{equation*}
\max_{x \in \A^j_u}\norm{\nabla p_u(x)} \leq C_{\Delta_3} \sqrt{r_J(u)},~~ \norm{\nabla \J_{\bar N}(z_u)} \leq C_{\Delta_3} \|z_u-\bar z\|
\end{equation*}
as well as, for $j\leq\bar N$,
\begin{align*}
    \left(\theta-C_{\Delta_3} \sqrt{r_J(u)}\right) \operatorname{Id}\leq -\operatorname{sign}( \lambda^u_j) \nabla^2  p_u(x^u_j) \leq \left(\|\bar p\|_{\cC^2(\D_R)}+C_{\Delta_3} \sqrt{r_J(u)}\right) \operatorname{Id} \\
    \left(\vartheta-C_{\Delta_3} \|z_u-\bar z \|\right) \operatorname{Id}\leq \nabla^2 \J_{\bar N}(z_u) \leq \left(\|\nabla^2 \J_{\bar N}(\bar z)\|+C_{\Delta_3} \|z_u-\bar z\|\right)\operatorname{Id}
\end{align*}
for $\vartheta>0$ being the smallest eigenvalue of $\nabla^2\J_{\bar N}(\bar z)$.
\end{proposition}
Finally, we use the preceding results to derive useful tools for proving the faster, asymptotic convergence rates of randomized variants of PDAP and NLGCG. We adopt the notation of the respective section in the following.  

\begin{lemma} \label{lem:Newtonresults}
Assume that $u_k$ is obtained from Algorithm \ref{alg: RLPDAP}, $k\geq 2$. Then there is a $\Delta_{4} > 0$ and a $C^{\operatorname{PDAP}}_{\operatorname{Newt}}>0$ such that it holds
\begin{equation} \label{eq:tectrisnewt}
    \operatorname{Newt}_k(x)= x-  \nabla^2 p_k(x)^{-1} \nabla p_k(x)~~\text{for all}~~x \in \A_k
\end{equation}
as well as
\begin{equation*}
\norm{\operatorname{Newt}_k(x)-\bar x^k_j} \leq C^{\operatorname{PDAP}}_{\operatorname{Newt}} \norm{x-\bar x^k_j}^2,~~|p_k(\operatorname{Newt}_k(x))| \geq |p_k(x)|=\alpha  ~~\text{for all}~~x \in \A^j_k
\end{equation*}
whenever $r_J(u_k) \leq \Delta_4$.    
\end{lemma}
\begin{proof}
By construction, we have
\begin{equation}
\supp u^\pm_k \subset \set{x \in \D \;|\;p_k(x)=\pm \alpha}.
\end{equation}
Hence, Propositions \ref{prop:asymptitcs1}, \ref{prop:asymptotics2} and \ref{prop:asymptotics3} apply. Choosing $\Delta_4$ small enough, see Proposition \ref{prop:asymptotics3}, we thus have
\begin{equation*}
x-  \nabla^2 p_k(x)^{-1} \nabla p_k(x) \in B_{R}(x)~~\text{for all}~~x \in \A_k,
\end{equation*}
from which \eqref{eq:tectrisnewt} follows.

After potentially further reducing $\Delta_4$, the remaining statements follow from a standard Newton convergence argument noting that Proposition \ref{prop:asymptotics2} ensures that $\A^j_k$ is contained in a basin of attraction around $\bar x^k_j$, Proposition \ref{prop:asymptotics3} shows that elements of $\A_k$ have small Newton residual and the Hessians $\nabla^2 p_k$ are uniformly invertible, while Proposition \ref{prop:asymptitcs1} controls the Lipschitz constant of $\nabla^2 p_k $ on $B_R(\bar x_j)$.
\end{proof}

For NLGCG, we will rely on a similar result for $\J_{\bar N}$. Since its proof follows by similar arguments, we omit it at this point for the sake of brevity. We only mention, \cite[Theorem~4.41]{dissertationWalter}, that Assumption \ref{ass:functions} ensures local Lipschitz continuity of $\nabla^2 \J_{\bar N}$ around points of differentiability while Assumption~\ref{ass:dualvariable} ensures that $\nabla^2\J_{\bar N}$ is positive definite around $\bar z$.

\begin{lemma} \label{lem:NewtonresultsNewton}
Let $z\in\Zcal^{\bar N}$ and let $\bar z$ be as in \eqref{eq:barz}. Then there are $\Delta_{5}>0$ as well as $C^{\operatorname{NLGCG}}_{r},C^{\operatorname{NLGCG}}_z,C_{\nabla^2 \J_{\bar N}}>0$ such that it holds
\begin{gather} \label{eq:tectrisnewtfornewt}
\operatorname{Newt}(z)=    z-  \nabla^2  \J_{\bar N}(z)^{-1} \nabla \J_{\bar N} (z),~~r_{\J_{\bar N}}(z) \leq \frac{C_{\nabla^2\J_{\bar N}}}{2} \|z-\bar{z}\|^2,\\
\Vert \operatorname{Newt}(z)-\bar z\Vert\leq C^{\operatorname{NLGCG}}_{z}\Vert z-\bar z\Vert^2,~~\text{and}~~r_{\J_{\bar N}}(\operatorname{Newt}(z)) \leq C^{\operatorname{NLGCG}}_{r} r_{\J_{\bar N}}(z)^2\nonumber
\end{gather}
whenever $\|z-\bar z\| \leq \Delta_5$.
\end{lemma}


\section{Parameter choices in the adaptive sampling oracle}
In this section, we briefly argue that the choice of the parameters $\ell$, $\Ncal$, and $\Delta$ according to \eqref{eq:initiallcond1}-\eqref{eq:initiallcond2} is indeed possible under mild assumptions on $V$. In particular, local Lipschitz continuity of $V$ close to $1$ suffices.

\begin{lemma} \label{lemma: sampling well defined}
Let $V_{\operatorname{sup}}=V(1)$ and assume that there exist $c_V>0$, $t_V\in(0,1)$ and $q_V>1/2$ such that, for all $t\in(t_V,1]$, it holds
\begin{equation}\label{eq: growth of V}
    V_{\operatorname{sup}}-V(t) \leq c_V(1-t)^{q_V}.
\end{equation}
Then, the choice of $\ell=\ell(\phi)$, $\Ncal=\Ncal_{\ell(\phi)}$, and $\Delta_\ell=\Delta_{\ell(\phi)}$ in \eqref{eq:initiallcond1}-\eqref{eq:initiallcond2} is well defined and measurable.
\end{lemma}
\begin{proof}
Given an $\ell \in \N$, let $\Ncal^{\min}_\ell \in \N_{\geq2}$ be minimal such that
\begin{equation} \label{eq:Nminimality}
  1-\sqrt[\Ncal^{\min}_\ell-1]{1-\sqrt[\ell]{\Pcal}} \leq V_{\operatorname{sup}},  ~~\text{i.e.,}~~\left(1-V_{\operatorname{sup}} \right)^{\Ncal^{\min}_\ell-1} \leq 1-\sqrt[\ell]{\Pcal}.
\end{equation}
In particular, if $V_{\operatorname{sup}}<1$, it holds $\Ncal_\ell^{\min}=\lceil\Ncal_\ell^{\operatorname{log}}\rceil+1$ for $\Ncal_\ell^{\operatorname{log}}=\log_{(1-V_{\operatorname{sup}})}\left(1-\sqrt[\ell]{\Pcal}\right)$.

By Bernoulli's inequality, we further have
\begin{equation} \label{eq:Bernoulli}
\left(1+ \frac{\Pcal-1}{\ell} \right)^\ell \geq \Pcal,~~\text{i.e.,}~~1-\sqrt[\ell]{\Pcal} \geq \frac{1-\Pcal}{\ell}.
\end{equation}
Finally, due to \eqref{eq: growth of V}, it holds
\begin{equation*}
    V^{-1}(s) \leq 1- \left(\frac{V_{\operatorname{sup}}-s}{c_V}\right)^{1/q_V}~~\text{for all}~~s \in\left[V(t_V),V_{\operatorname{sup}}\right]. 
\end{equation*}

We first derive an upper bound on $\Ncal^{\min}_\ell$ and thus $\Ncal_\ell$. If $V_{\operatorname{sup}}=1$, we have $\Ncal^{\min}_\ell=2$ and $\Ncal_\ell=\max\{2,\Ncal_0\}$ for all $\ell$. Otherwise, if $V_{\sup}<1$, let $\bar{\Ncal}^{\min}_\ell$ be minimal with
 \begin{equation*}
 \left(1-V_{\operatorname{sup}} \right)^{\bar{\Ncal}^{\min}_\ell-1}\leq \frac{1-\Pcal}{\ell}  \leq 1-\sqrt[\ell]{\Pcal}. 
 \end{equation*}
Then there holds
\begin{equation*}
\Ncal^{\min}_\ell= \left\lceil \log_{(1-V_{\sup})}(1-\sqrt[\ell]{\Pcal}) \right \rceil+1,~~\bar\Ncal^{\min}_\ell= \left\lceil \log_{(1-V_{\sup})}\left( \frac{1-\Pcal}{\ell} \right) \right \rceil+1,
\end{equation*}
as well as
\begin{equation*}
    \Ncal^{\min}_\ell \leq \bar{\Ncal}^{\min}_\ell \leq \log_{(1-\V_{\operatorname{sup}})}\left( \frac{1-\Pcal}{\ell} \right)+2= \frac{\ln \left( \frac{1-\Pcal}{\ell} \right)}{\ln\left(1-V_{\operatorname{sup}} \right)}+2=\frac{\ln \left( \frac{\ell}{1-\Pcal} \right)}{\ln\left(\frac{1}{1-V_{\operatorname{sup}}} \right)}+2,
\end{equation*}
where we note that $1-V_{\operatorname{sup}}, 1-\Pcal \in (0,1)$ for the final equality. In particular, we deduce 
 \begin{equation*}
  \Ncal^{\min}_\ell \rightarrow \infty~~\text{with}~~ \Ncal_\ell= \Ncal^{\min}_\ell,~~\Ncal^{\min}_\ell \leq C_{\Ncal} \ln(\ell)   
 \end{equation*}
for some $C_{\Ncal}>0$ and all $\ell$ large enough.

To conclude, assume that there is no $\ell$ such that \eqref{eq:initiallcond1} and \eqref{eq:initiallcond2} hold, i.e., we have
\begin{equation*}
    (\Delta_\ell)^\ell > \frac{\e}{2ML_{p}\rho_\D} \quad  \text{for all}~~\ell \in \N.
\end{equation*}
We lead this to a contradiction and make a case distinction. If $V_{\operatorname{sup}}=1$, we can write
\begin{align*}
    (\Delta_\ell)^\ell&= V^{-1} \left(1- \sqrt[\Ncal_\ell]{1-\sqrt[\ell]{\Pcal}} \right)^{\ell} \leq \left(1-\left(\frac{ \sqrt[\Ncal_\ell]{1-\sqrt[\ell]{\Pcal}}}{c_V}\right)^{1/q_V} \right)^\ell \\ & \leq \left(1-\left(\frac{1-\Pcal}{c^{\Ncal_\ell}_V \ell}\right)^{\frac{1}{q_V\Ncal_\ell}} \right)^\ell \leq \exp \left(-\ell^{\frac{q_V \Ncal_\ell-1}{q_V \Ncal_\ell}} \left(\frac{1-\Pcal}{c^{\Ncal_\ell}_V}\right)^{\frac{1}{q_V \Ncal_\ell}} \right) \xrightarrow{\ell\rightarrow\infty} 0.
\end{align*}
Hence, $(\Delta_\ell)^\ell \rightarrow 0$, leading to a contradiction.

If $V_{\operatorname{sup}}<1$, we can use the same argument after noticing that, for all $\ell$ large enough, it holds that $\sqrt[\Ncal_\ell]{1-\sqrt[\ell]\Pcal}\geq\left(1-V_{\operatorname{sup}}\right)^{\frac{\Ncal_\ell-1}{\Ncal_\ell}}$ and
\begin{align}
    \sqrt[\Ncal_\ell]{1-\sqrt[\ell]\Pcal}-\left(1-V_{\operatorname{sup}}\right)&\geq\left(1-V_{\operatorname{sup}}\right)\left(\frac{1}{\sqrt[\Ncal_\ell]{1-V_{\operatorname{sup}}}}-1\right)\geq\left(1-V_{\operatorname{sup}}\right)\left(\left(1-V_{\operatorname{sup}}\right)^{-\frac{1}{C_\Ncal\ln(\ell)}}-1\right)\\
    &=\left(1-V_{\operatorname{sup}}\right)\left(\operatorname{exp}\left(-\frac{\ln(1-V_{\operatorname{sup}})}{C_\Ncal\ln(\ell)}\right)-1\right)\geq\left(1-V_{\operatorname{sup}}\right)\left(-\frac{\ln\left(1-V_{\operatorname{sup}}\right)}{C_\Ncal\ln(\ell)}\right).
\end{align}
Measurability is immediate by construction.
\end{proof}

\section{Measurable realization of the update steps}\label{section: measurability}

In this section, we provide measurable realizations for the various update steps in the algorithms presented in Section \ref{sec:acceleration}. For this purpose, it will be beneficial and closer to the actual implementation to work with elements
\begin{equation*}
z=\left((\lambda_1,x_1), \dots, (\lambda_N,x_N)  \right) \in \mathcal{Z}^N~~\text{rather than}~~
\mathcal{U}(z)=\sum^N_{j=1} \lambda_j \delta_{x_j}\in\Mm. 
\end{equation*}
Since $N$ changes throughout iterations, we interpret $z$ as an element of the disjoint union $(\mathfrak{Z}, \mathcal{K})$ where
\begin{equation*}
    \mathfrak{Z}= \bigsqcup_{N=0}^{\infty} \mathcal{Z}^N,~~\mathcal{K}=\set{Z \subset \mathfrak{Z}  \mid Z \cap \mathcal{Z}^N \in \mathcal{B}(\mathcal{Z}^N)~~\forall N \in \N },~~\mathcal{Z}^0= \{\emptyset\}.
\end{equation*}
Given another measurable space $(E, \mathcal{E})$ as well as a mapping $\Psi \colon (\mathfrak{Z}, \mathcal{K}) \to (E, \mathcal{E})  $, we note that
\begin{equation} \label{eq:measoneachN}
\Psi~~\text{is}~~\mathcal{K}-\mathcal{E}~~\text{measurable}~\Leftrightarrow~\Psi_{\vert \mathcal{Z}^N}~~\text{is}~~\mathcal{B}(\mathcal{Z}^N)-\mathcal{E}~~\text{measurable}~~\forall N \in \N.
\end{equation}
Similarly, we define
\begin{align*}
    \Lambda= \bigsqcup_{N=0}^{\infty} \R^N,~~\mathcal{K}_{\Lambda}=\set{B \subset \Lambda  \mid B \cap \R^N \in \mathcal{B}(\R^N)~~\forall N \in \N },~~\Lambda^0=\{\emptyset\}, \\
    \mathbf{D}= \bigsqcup_{N=0}^{\infty} \D^N,~~\mathcal{K}_{\mathbf{D}}=\set{B \subset \mathbf{D}  \mid B \cap \D^N \in \mathcal{B}(\D^N)~~\forall N \in \N },~~\D^0=\{\emptyset\}.
\end{align*}
For $N\geq 1$, we equip the appearing Cartesian products with an arbitrary but fixed norm.

Given a mapping $ \Psi$ defined on a disjoint union indexed by $N\in \N$, and whenever there is no confusion, we denote the restriction of $\Psi$ to the $N$-th stratum by $\Psi_N$ for abbreviation. Moreover, we introduce measurable projection and synthesis mappings
\begin{equation*}
P^{\mathbf{D}} \colon \mathfrak{Z} \to \mathbf{D},~~P^{\Lambda} \colon \mathfrak{Z} \to \Lambda,~~\operatorname{Syn} \colon  \Lambda \times \mathbf{D}  \to \mathfrak{Z}
\end{equation*}
via their restrictions
\begin{equation*}
P^{\mathbf{D}}_N (z)= \begin{cases}
(x_1,\dots,x_N) & N \geq 1 \\  \emptyset & N=0       
\end{cases},~~P^{\Lambda}_N (z)= \begin{cases}
(\lambda_1,\dots,\lambda_N) & N \geq 1 \\  \emptyset & N=0       
\end{cases}
\end{equation*}
and
\begin{equation*}
\operatorname{Syn}_N( \boldsymbol{\lambda}, \mathbf{x})= \left((\lambda_1,x_1), \dots, (\lambda_N, x_N) \right).
\end{equation*}
We further introduce the parametrization mapping 
\begin{equation*}
\mathcal{U} \colon \mathfrak{Z} \to \M{\D},~~\mathcal{U}_N(z)=\begin{cases}
    \sum^N_{j=1} \lambda_j \delta_{x_j} & N\geq 1 \\ 0 & N=0
\end{cases}
\end{equation*}
and note that $\mathcal{U}_N$ is strong-to-weak* sequentially continuous for $N \geq 1$.

\subsection{Updating the active set} \label{subsec:updateactive}
Common to both the PDAP and NLGCG variants are the update steps for the active set $\mathcal{A}_k$, i.e., adding the candidate point $x^k_+$ and pruning points from $\A^+_k$, 
\begin{equation*}
\A^+_{k}= \A_k \cup \{x^k_+\},~~\A_{k+1}=\supp u_{k+1}. 
\end{equation*}
Expressed in terms of $z$, the former corresponds to appending a pair $(\lambda,x)\in \mathcal{Z}$ to $z$, i.e., 
\begin{equation} \label{eq:finiteappend}
\operatorname{Append} \colon \mathfrak{Z} \times \mathcal{Z} \to \mathfrak{Z}, \quad \operatorname{Append}_N \left(z,(\lambda,x) \right) \mapsto \left(z,(\lambda,x) \right). 
\end{equation}
For the latter, we note that pruning of the support entails two different effects when expressed in terms of $z$. First, removal of entries with zero coefficients, e.g., 
\begin{equation*}
    \left((0,z_1),(\lambda_2,z_2) \right) \mapsto (\lambda_2,z_2)~~\text{if}~~\lambda_2 \neq 0,
\end{equation*}
and second, replacing all entries with the same position component by a single one, e.g.,
\begin{equation*}
    \left((\lambda_1,z_1),(\lambda_2,z_1) \right) \mapsto (\lambda_1+\lambda_2,z_1).
\end{equation*}
We will refer to these two mappings by
\begin{equation*}
\operatorname{Prune} \colon \mathfrak{Z} \to \mathfrak{Z}~~\text{and}~~\operatorname{Lump} \colon \mathfrak{Z} \to \mathfrak{Z},~~\text{respectively}.
\end{equation*}
For fixed $N$, the restrictions will be defined as piecewise measurable functions on a finite union of disjoint sets. Hence, measurability for every $N$ will follow by construction. For $N=0$, we set
\begin{equation*}
    \operatorname{Prune}_0(\emptyset)=\operatorname{Lump}_0(\emptyset)=\emptyset.
\end{equation*}
For $N\geq 1$, we introduce the set of possible indices as finite, ordered sets
\begin{equation*}
\mathcal{S}_N= \{\emptyset\} \cup \bigcup^N_{k=1} \set{ \left\{j_1,\dots,j_k \right\}\mid 1\leq j_1 <\dots<j_k\leq N}  .
\end{equation*}
Associated to $I \in \mathcal{S}_N$, we further define the measurable coordinate-projection
\begin{equation*}
 P^\emptyset_N z= \emptyset,~~P^I_N z= \left((\lambda_{j_1},x_{j_1}), \dots, (\lambda_{j_k},x_{j_k}) \right)~~\text{if}~~I=\{j_1, \dots,j_k\}\neq \emptyset.
\end{equation*}

For $\operatorname{Prune}_N$, $N \geq 1$ we consider the sets
\begin{equation*}
    Z^I_N= \set{z \in \mathcal{Z}^N \mid \lambda_j \neq 0~~\forall j \in I,~~\lambda_j=0~~\forall j \in \{1, \dots,N\} \setminus I  }~~\text{for all}~~I \in \mathcal{S}_N.
\end{equation*}
Note that these are measurable and satisfy
\begin{equation*}
Z^I_N \neq \emptyset~~\text{for all}~~I \in \mathcal{S}_N,~~Z^{I_1}_N \cap Z^{I_2}_N= \emptyset~~\text{if}~~I_1 \neq I_2,~~\mathcal{Z}^N=\bigcup_{I \in \mathcal{S}_N} Z^I_N. 
\end{equation*}
We now define
\begin{equation} \label{eq:prunefinite}
\operatorname{Prune}_N ( z)= P^I_N z~~\text{if}~~z \in Z^I_N,
\end{equation}
which is measurable. We argue similarly for $\operatorname{Lump}_N$ and introduce the set
\begin{equation}\label{eq:barsn}
\bar{\mathcal{S}}_N= \left\{\{1\}\right\} \cup \bigcup^N_{k=2} \set{ \left\{j_1,\dots,j_k \right\}\mid 1= j_1 <\dots<j_k\leq  N}  
\end{equation}
as well as disjoint, measurable sets
\begin{gather}
\bar{Z}^{\{1\}}_N =\set{z \in \mathcal{Z}^N \mid x_1= \dots = x_N}~~\text{and}~~\\
\bar{Z}^I_N = \set{z \in \mathcal{Z}^N \mid  x_{j_{n}}=\cdots= x_{j_{n+1}-1}<_{\operatorname{lex}}x_{j_{n+1}}~~\forall n\in\{1, \dots,k-1\}~~\text{and}~~x_{j_k}=\cdots=x_N}\\
\text{for all}~~I \in \bar{\mathcal{S}}_N,~k=\#I \geq 2.
\end{gather}
Moreover, we denote by $<_{\operatorname{lex}}$ the lexicographic ordering on $\R^d$ and for $x,y \in \R^d$
\begin{equation*}
x \leq_{\operatorname{lex}} y~~\Leftrightarrow~~ x <_{\operatorname{lex}} y ~~\text{or}~~x=y.
\end{equation*}
Then there exists a measurable mapping
\begin{equation*}
\Pi_N \colon \mathcal{Z}^N \to  \mathcal{Z}^N,~~\Pi_N(z)=\left(\left(\lambda_{\pi(1)},x_{\pi(1)}\right),\dots, \left(\lambda_{\pi(N)},x_{\pi(N)} \right) \right) 
\end{equation*}
such that
\begin{equation*}
x_{\pi(1)} \leq_{\operatorname{lex}} \dots \leq_{\operatorname{lex}} x_{\pi(N)},~~\left\{1, \dots,N\right\}=\left\{\pi(1), \dots,\pi(N)\right\}.
\end{equation*}
We then define the measurable mapping
\begin{equation*}
    \operatorname{LexLump}_N \colon \bigcup_{I \in \bar{\mathcal{S}}_N}\bar{Z}^I_N \to \mathfrak{Z}~~\text{where}~~\operatorname{LexLump}_N(z)=\left(\sum^N_{j=1} \lambda_j, x_1 \right)~~\text{if}~~z \in \bar Z^{\{1\}}_N
\end{equation*}
and 
\begin{equation*}
\operatorname{LexLump}_N(z)=\left(\left(\sum^{j_2-1}_{j=1} \lambda_j , x_1 \right), \dots, \left(\sum^{N}_{j=j_k} \lambda_j , x_{j_k} \right) \right)~~\text{if}~~z \in \bar Z^I_N,~~\# I \geq 2. 
\end{equation*}
Finally, we introduce
\begin{equation} \label{eq:lumpfininite}
\operatorname{Lump}_N(z)=\operatorname{LexLump}_N(\Pi_N(z))~~\text{for}~~z \in \mathcal{Z}^N,
\end{equation}
which is measurable.
\begin{proposition} \label{prop:measappend}
The mappings 
\begin{equation*}
\operatorname{Append} \colon  \mathfrak{Z} \times \mathcal{Z} \to \mathfrak{Z},~~\operatorname{Prune} \colon  \mathfrak{Z} \to \mathfrak{Z},~~\text{and}~~\operatorname{Lump} \colon  \mathfrak{Z} \to \mathfrak{Z}
\end{equation*}
defined via \eqref{eq:finiteappend}, \eqref{eq:prunefinite}, and \eqref{eq:lumpfininite} are $(\mathcal{K} \otimes \mathcal{B}(\mathcal{Z}))-\mathcal{K}$ and $\mathcal{K}- \mathcal{K}$ measurable, respectively.    
\end{proposition}
\begin{proof}
Measurability of $\operatorname{Append}_{\lvert \mathcal{Z}^N }$ is immediate. Mutatis mutandis, we can thus rely on \eqref{eq:measoneachN} to conclude the claimed statement.
\end{proof}

\subsection{Measurability in randomized PDAP} \label{subsec:measpdap}

For Algorithm~\ref{alg: RLPDAP}, it remains to argue that the selection of $x^k_+$ via the Newton correction and of $u_{k+1}$ via exact coefficient minimization can be realized in a measurable way. With a slight abuse of notation, we introduce the measurable mapping
\begin{equation*}
\operatorname{Dual} \colon \mathfrak{Z} \to C^2(\D),~~\operatorname{Dual}(z)=-K_* \nabla F(K \mathcal{U}(z)).
\end{equation*}
We first note that the choice of the maximizers in lines~\ref{line: pdap newt} and \ref{line: pdap x+}, respectively, can be realized in a measurable fashion by introducing tie-breaker rules. For example, in line~\ref{line: pdap newt}, we always take the maximizer with the smallest index in $\mathbf{x}_k$, while we always choose $x_{\operatorname{Newt}}^k$ in line~\ref{line: pdap x+} if possible. For abbreviation, and given $z\in \mathcal{Z}^N$, $N\geq 1$, we denote
\begin{equation*}
p_z=\operatorname{Dual}(z) ,~~ \mathbf{x}^z=\left(x^z_1, \dots, x^z_N \right)=P^{\mathbf{D}}z
\end{equation*}
and note that the mapping 
\begin{equation} \label{eq}
z \to \left(\nabla_x p_z(x^z_j),~~\nabla^2_{xx} p_z(x^z_j) \right)    
\end{equation}
is continuous on $\mathcal{Z}^N$ for every $1\leq j \leq N$, where $\nabla_x p_z$ and $\nabla^2_{xx} p_z$ denote the gradient and Hessian of $p_z$ with respect to $x\in \D$, respectively.

Concerning the Newton step on the dual variable, we introduce, with a slight abuse of notation, 
\begin{equation*}
\operatorname{Newt} \colon \mathfrak{Z} \times \D \to \mathbf{D}~~\text{via}~~\operatorname{Newt}_0(z,x)=x 
\end{equation*}
as well as $\operatorname{Newt}_N(z,x)\in \D^N$, $N\geq 1$, with
\begin{align*}
    \lbrack\operatorname{Newt}_N &(z, x)\rbrack_j \\ &= \begin{cases}
     x^z_j- \nabla^2_{xx} p_z(x^z_j)^{-1} \nabla_x p_z(x^z_j)  &\operatorname{det}(\nabla^2_{xx} p_z(x^z_j)) \neq 0 , x^z_j- \nabla^2 p_z(x^z_j)^{-1} \nabla_x p_z(x^z_j) \in \D \\ x^z_j & \text{else}
     \end{cases}
\end{align*}
for all $1 \leq j \leq N$. From the previous observations, $\lbrack\operatorname{Newt}_N (z, x)\rbrack_j$ is continuous on the Borel measurable set 
\begin{equation*}
    \set{z \in \mathcal{Z}^N \mid \operatorname{det}(\nabla^2_{xx} p_z(x^z_j)) \neq 0 , x^z_j- \nabla^2 p_z(x^z_j)^{-1} \nabla_x p_z(x^z_j) \in \D }\times \D
\end{equation*}
for all $1 \leq j \leq N$. Hence, $\operatorname{Newt}_N$, $N\in \N$, and thus $\operatorname{Newt}$, is measurable.

Finally, we encode the coefficient minimization update in terms of $z$ by a mapping $\bar{\mathcal{U}} \colon \mathbf{D} \to \Lambda $ with 
\begin{equation*}
\bar{\mathcal{U}}_0(\mathbf{x})=\emptyset,~~\bar{\mathcal{U}}_N(\mathbf{x})=\argmin\set{\norm{\bar{\boldsymbol{\lambda}}}_2\st \bar{\boldsymbol{\lambda}} \in \argmin_{\boldsymbol{\lambda} \in \R^N} \J_N\left((\lambda_1,x_1),\cdots,(\lambda_N,x_N)\right)}~~\text{if}~~N \geq 1.
\end{equation*}
By standard arguments, $\bar{\mathcal{U}}_N$, $N\geq 1$, is well-defined and the pointwise limit of the continuous mapping
\begin{equation*}
\bar{\mathcal{U}}^\tau_N(\mathbf{x})=\argmin_{\boldsymbol{\lambda} \in \R^N} \left \lbrack \J_N\left((\lambda_1,x_1),\cdots,(\lambda_N,x_N) \right)+ \frac{\tau}{2} \norm{\boldsymbol{\lambda}}^2_2 \right \rbrack
\end{equation*}
as $\tau \searrow 0$. Hence, $\bar{\mathcal{U}}_N$ is measurable.

Recall that $u_1$ is sparse and deterministic. Let $z_1 \in \mathfrak{Z}$ be such that $u_1=\mathcal{U}(z_1)$ and $\mnorm{u_1} \leq M$.
Assuming that $z_k$ and $u_k= \mathcal{U}(z_k)$ are $\mathcal{F}_k- \mathcal{K} $ and $\F_k-\W^*_M$-measurable, respectively, we argue as follows:
\begin{itemize}
    \item We first obtain that $x^k_+$ is $\F_{k+1}$-measurable, assuming measurable choices of maximizers in lines~\ref{line: pdap newt} and \ref{line: pdap x+}, as well as noting that the Newton update in line~\ref{line: pdap newt} corresponds to the $\F_{k+1}-\mathcal{K}_{\mathbf{D}}$-measurable update 
\begin{equation*}
    \mathbf{x}_{\operatorname{Newt}}^k= \operatorname{Newt}(z_k,x^k_{\operatorname{O}})
\end{equation*} 
     \item Subsequently, we update the active set setting
\begin{equation*}
    z^+_k= \operatorname{Append} \left( z_k, \left( \operatorname{sign}(\operatorname{Dual}(z_k)(x^k_+)), x^k_+\right) \right),
\end{equation*}
i.e., we assign the sign of $p_k$ as coefficient of $\delta_{x^k_+}$. This is $\F_{k+1}-\mathcal{K}$-measurable.
\item Finally, we obtain
\begin{equation*}
u_{k+1}= \mathcal{U}(z_{k+1})~~\text{where}~~z_{k+1}=\operatorname{Prune}\left(\operatorname{Lump}\left( \operatorname{Syn}(\bar{\mathcal{U}}(\mathbf{x}^+_k),\mathbf{x}^+_k) \right) \right),~~\mathbf{x}_+^k =P^{\mathbf{D}}z_+^k,
\end{equation*}
which combines the coefficient update as well as the pruning of the active set. By construction, the algorithm is a descent method, i.e., $\mnorm{u_{k+1}}\leq M$. $\F_{k+1}-\W^*_M$ measurability of $u_{k+1}$ follows.
\end{itemize}

\subsection{Measurability in NLGCG} \label{subsec:measnlgcg}

Finally, for NLGCG, we mention that the measurability of the Newton steps on $\mathcal{J}_N$ can be treated analogously to Section \ref{subsec:measpdap}. Thus, we only discuss the measurable realization of the local merging step.

For this purpose, we recall the definition of the set of index sets $\bar{\mathcal{S}}_N$ from \eqref{eq:barsn} and define, for $N\geq 1$,
\begin{gather}
I^c= \{1, \dots, N\} \setminus I,\\
\widehat{Z}^I_N = \set{z \in \mathcal{Z}^N \st\norm{x_1-x_j}\leq 2R~~\forall j\in I,~~\norm{x_1-x_j}> 2R~~\forall j \in I^c}~~\text{for all}~~I \in \bar{\mathcal{S}}_N,
\end{gather}
where we note that each $\widehat{Z}^I_N$ is Borel measurable and
\begin{equation*}
\widehat{Z}^I_N \neq \emptyset~~\text{for all}~~I \in \bar{\mathcal{S}}_N,~~\widehat{Z}^{I_1}_N \cap \widehat{Z}^{I_2}_N= \emptyset~~\text{if}~~I_1 \neq I_2,~~\mathcal{Z}^N=\bigcup_{I \in \bar{\mathcal{S}}_N} \widehat{Z}^I_N. 
\end{equation*}
Using these, we introduce mappings
\begin{equation*}
\operatorname{Merge} \colon \mathfrak{Z}  \to \mathfrak{Z}~~\text{and}~~\operatorname{Rest} \colon \mathfrak{Z}  \to \mathfrak{Z}~~\text{via}~~\operatorname{Merge}_0(z)=\operatorname{Rest}_0(z)= \emptyset,
\end{equation*}
as well as
\begin{equation*}
\operatorname{Merge}_N(z)=\left( \sum_{j \in I} \lambda_j ,x_1 \right)~~\text{and}~~\operatorname{Rest}_N(z)=P^{I^c} z~~\text{if}~~z \in \widehat{Z}^I_N
\end{equation*}
and $N\geq 1$.
Hence both $\operatorname{Merge}$ and $\operatorname{Rest}$ are measurable. Finally, we define
\begin{equation*}
\operatorname{LocalMerging} \colon \mathfrak{Z}  \to \mathfrak{Z}~~\text{with}~~\operatorname{LocalMerging}_0(z)=\emptyset 
\end{equation*}
and obtain
\begin{equation*}
\operatorname{LocalMerging}_{N}(z)=\operatorname{Prune}(z^{\operatorname{merge}}_N)~~\text{for}~~N \geq 1
\end{equation*}
by iterating
\begin{equation*}
z^{\operatorname{merge}}_{n+1}=\begin{cases}\operatorname{Append}\left(z^{\operatorname{merge}}_{n}, \operatorname{Merge}(z^{\operatorname{rest}}_n)\right) & z^{\operatorname{rest}}_n \neq \emptyset \\ z^{\operatorname{merge}}_{n} & \text{else}   \end{cases},~~z^{\operatorname{rest}}_{n+1}=\operatorname{Rest}(z^{\operatorname{rest}}_n)    
\end{equation*}
with $z^{\operatorname{rest}}_0=z$ and $z^{\operatorname{merge}}_{0}=\emptyset$.

Now, we argue similarly to Section \ref{subsec:measpdap}.
\begin{itemize}
    \item We obtain $\F_{k+1}-\mathcal{K}$-measurable random variables
\begin{equation*}
z^{\operatorname{coef}}_k,~~z^{\operatorname{merge}}_k,~~z^{\operatorname{Newt}}_k~~\text{with}~~u^{\operatorname{coef}}_k=\mathcal{U}(z^{\operatorname{coef}}_k),~~u^{\operatorname{merge}}_k=\mathcal{U}(z^{\operatorname{merge}}_k),~~u^{\operatorname{Newt}}_k=\mathcal{U}(z^{\operatorname{Newt}}_k).
\end{equation*}
    \item Next, recalling that $\mathcal{U}_N$ is strong-to-weak* sequentially continuous, $N \geq 1$, we ensure a measurable selection
\begin{equation*}
 u^{+}_k =\mathcal{U}(z^{+}_k),~~ z^{+}_k \in \argmin_{z \in \{z^{\operatorname{coef}}_k, z^{\operatorname{Newt}}_k\} } J(\mathcal{U}(z))
\end{equation*}
via a tie-breaking rule. 
\item Finally, we obtain measurability of $z_{k+1}$ and $u_{k+1}=\mathcal{U}(z_{k+1})$ analogously to Section \ref{subsec:measpdap}.
\end{itemize}

\subsection*{Use of AI tools}
All scientific content of this article was derived and written by the authors. ChatGPT 6.2 Sol was used to proofread a final version of the manuscript. During this check, ChatGPT 6.2 Sol proposed a more direct proof of Proposition~\ref{prop:PLKharder} without relying on the P\PolishL{}K inequality of Proposition~\ref{prop:PLKeasy}. However, we feel that the connection between the two is valuable and thus kept our proof in the final version.

\section*{Acknowledgments}
Both authors acknowledge funding by the Deutsche Forschungsgemeinschaft (DFG, German Research
Foundation) under Germany's Excellence Strategy – The Berlin Mathematics
Research Center MATH+ (EXC-2046/1, project ID: 390685689), sub-project AA4-14 ``Data-Driven Prediction of the Band-Gap for Perovskites''.

\bibliographystyle{plainurl}
\bibliography{bib}

@article{Trautmann02062024,
author = {Trautmann, Philip and Walter, Daniel},
title = {A fast primal-dual-active-jump method for minimization in BV((0,T) {$\mathbb{R}$}d)},
journal = {Optimization},
volume = {73},
number = {6},
pages = {1851--1895},
year = {2024},
publisher = {Taylor \& Francis},
doi = {10.1080/02331934.2023.2181079},
URL = {https://doi.org/10.1080/02331934.2023.2181079},
eprint = { https://doi.org/10.1080/02331934.2023.2181079}
}

@misc{wachsmuth2025proximalgradientmethodsbanach,
      title={Proximal gradient methods in Banach spaces}, 
      author={Gerd Wachsmuth and Daniel Walter},
      year={2025},
      eprint={2509.24685},
      archivePrefix={arXiv},
      primaryClass={math.OC},
      url={https://arxiv.org/abs/2509.24685}, 
}

@article{XuXu25,
 author = {Xu, Jinchao and Xu, Xiaofeng},
 title = {Randomized greedy algorithms for neural network optimization in solving partial differential equations},
 fjournal = {Journal of Scientific Computing},
 journal = {J. Sci. Comput.},
 issn = {0885-7474},
 volume = {105},
 number = {1},
 pages = {35},
 note = {Id/No 26},
 year = {2025},
 language = {English},
 doi = {10.1007/s10915-025-03050-5},
 zbMATH = {8100844},
 Zbl = {1589.90157}
}

@InProceedings{kerdreux2018frank,
  title = 	 {Frank-{W}olfe with Subsampling Oracle},
  author =       {Kerdreux, Thomas and Pedregosa, Fabian and d'Aspremont, Alexandre},
  booktitle = 	 {Proceedings of the 35th International Conference on Machine Learning},
  pages = 	 {2591--2600},
  year = 	 {2018},
  editor = 	 {Dy, Jennifer and Krause, Andreas},
  volume = 	 {80},
  series = 	 {Proceedings of Machine Learning Research},
  month = 	 {10--15 Jul},
  publisher =    {PMLR},
  url = 	 {https://proceedings.mlr.press/v80/kerdreux18a.html}
}

@article {Hille21,
    AUTHOR = {Hille, Sander C. and Szarek, Tomasz and Worm, Daniel T. H. and
              Ziemla\'nska, Maria A.},
     TITLE = {Equivalence of equicontinuity concepts for {M}arkov operators
              derived from a {S}chur-like property for spaces of measures},
   JOURNAL = {Statist. Probab. Lett.},
  FJOURNAL = {Statistics \& Probability Letters},
    VOLUME = {169},
      YEAR = {2021},
     PAGES = {Paper No. 108964, 7},
      ISSN = {0167-7152,1879-2103},
   MRCLASS = {46E27 (37A30 37B05 46N30 60B10)},
  MRNUMBER = {4168323},
       DOI = {10.1016/j.spl.2020.108964},
       URL = {https://doi.org/10.1016/j.spl.2020.108964},
}

@article {BraunGabor2016LCGA,
    AUTHOR = {Braun, G\'abor and Pokutta, Sebastian and Zink, Daniel},
     TITLE = {Lazifying conditional gradient algorithms},
   JOURNAL = {J. Mach. Learn. Res.},
  FJOURNAL = {Journal of Machine Learning Research (JMLR)},
    VOLUME = {20},
      YEAR = {2019},
     PAGES = {Paper No. 71, 42},
      ISSN = {1532-4435,1533-7928},
   MRCLASS = {90C25 (90C56)},
  MRNUMBER = {3960925},
}

@article{haskell2020,
 author = {Wei, Bo and Haskell, William B. and Zhao, Sixiang},
 title = {The {CoMirror} algorithm with random constraint sampling for convex semi-infinite programming},
 fjournal = {Annals of Operations Research},
 journal = {Ann. Oper. Res.},
 issn = {0254-5330},
 volume = {295},
 number = {2},
 pages = {809--841},
 year = {2020},
 language = {English},
 doi = {10.1007/s10479-020-03766-7},
 zbMATH = {7344054},
 Zbl = {1467.90081}
}

@misc{Polyakbook,
 author = {Polyak, B. T.},
 title = {Introduction to optimization. ({Vvedenie} v optimizatsiyu)},
 year = {1983},
 language = {Russian},
 howpublished = {Moskva: {Nauka}. 384 p. {R}. 2.40 (1983).},
 zbMATH = {4063877},
 Zbl = {0652.49002}
}

@article{Souvik22,
 author = {Das, Souvik and Aravind, Ashwin and Cherukuri, Ashish and Chatterjee, Debasish},
 title = {Near-optimal solutions of convex semi-infinite programs via targeted sampling},
 fjournal = {Annals of Operations Research},
 journal = {Ann. Oper. Res.},
 issn = {0254-5330},
 volume = {318},
 number = {1},
 pages = {129--146},
 year = {2022},
 language = {English},
 doi = {10.1007/s10479-022-04810-4},
 url = {research.rug.nl/en/publications/07dc448b-ddc9-42a6-aed4-ac14f25b781a},
 zbMATH = {7617078},
 Zbl = {1507.90180}
}

@article{calafiore,
 author = {Calafiore, Giuseppe and Campi, M. C.},
 title = {Uncertain convex programs: randomized solutions and confidence levels},
 fjournal = {Mathematical Programming. Series A. Series B},
 journal = {Math. Program.},
 issn = {0025-5610},
 volume = {102},
 number = {1 (A)},
 pages = {25--46},
 year = {2005},
 language = {English},
 doi = {10.1007/s10107-003-0499-y},
 zbMATH = {2146826},
 Zbl = {1177.90317}
}

@article{Bach17,
 author = {Bach, Francis},
 title = {Breaking the curse of dimensionality with convex neural networks},
 fjournal = {Journal of Machine Learning Research (JMLR)},
 journal = {J. Mach. Learn. Res.},
 issn = {1532-4435},
 volume = {18},
 pages = {53},
 note = {Id/No 19},
 year = {2017},
 language = {English},
 url = {jmlr.csail.mit.edu/papers/v18/14-546.html},
 zbMATH = {6781340},
 Zbl = {1433.68390}
}

@InProceedings{thekumparampil2024comparingrankmanyactive,
  title = 	 {Comparing Few to Rank Many: Active Human Preference Learning Using Randomized Frank-{W}olfe Method},
  author =       {Thekumparampil, Kiran Koshy and Hiranandani, Gaurush and Kalantari, Kousha and Sabach, Shoham and Kveton, Branislav},
  booktitle = 	 {Proceedings of the 42nd International Conference on Machine Learning},
  pages = 	 {59355--59376},
  year = 	 {2025},
  editor = 	 {Singh, Aarti and Fazel, Maryam and Hsu, Daniel and Lacoste-Julien, Simon and Berkenkamp, Felix and Maharaj, Tegan and Wagstaff, Kiri and Zhu, Jerry},
  volume = 	 {267},
  series = 	 {Proceedings of Machine Learning Research},
  month = 	 {13--19 Jul},
  publisher =    {PMLR},
  url = 	 {https://proceedings.mlr.press/v267/thekumparampil25a.html}
}

@article {PieperKonstantin2021Lcoa,
    AUTHOR = {Pieper, Konstantin and Walter, Daniel},
     TITLE = {Linear convergence of accelerated conditional gradient
              algorithms in spaces of measures},
   JOURNAL = {ESAIM Control Optim. Calc. Var.},
  FJOURNAL = {ESAIM. Control, Optimisation and Calculus of Variations},
    VOLUME = {27},
      YEAR = {2021},
     PAGES = {Paper No. 38, 37},
      ISSN = {1292-8119,1262-3377},
   MRCLASS = {65J22 (46N10 49J27 49M05 65K05 90C25 90C48)},
  MRNUMBER = {4251314},
       DOI = {10.1051/cocv/2021042},
       URL = {https://doi.org/10.1051/cocv/2021042},
}

@article {BrediesCarioniFanzonWalter,
    AUTHOR = {Bredies, Kristian and Carioni, Marcello and Fanzon, Silvio and
              Walter, Daniel},
     TITLE = {Asymptotic linear convergence of fully-corrective generalized conditional gradient methods},
   JOURNAL = {Math. Program.},
  FJOURNAL = {Mathematical Programming},
    VOLUME = {205},
      YEAR = {2024},
    NUMBER = {1-2},
     PAGES = {135--202},
      ISSN = {0025-5610,1436-4646},
   MRCLASS = {90C52 (46A55 46G12 52A41 65J22 65K05 90C48)},
  MRNUMBER = {4728877},
MRREVIEWER = {Jun\ Yang},
       DOI = {10.1007/s10107-023-01975-z},
       URL = {https://doi.org/10.1007/s10107-023-01975-z},
}

@article {DenoyelleQuentin2020TsFa,
    AUTHOR = {Denoyelle, Quentin and Duval, Vincent and Peyr\'e, Gabriel and
              Soubies, Emmanuel},
     TITLE = {The sliding {F}rank-{W}olfe algorithm and its application to
              super-resolution microscopy},
   JOURNAL = {Inverse Problems},
  FJOURNAL = {Inverse Problems. An International Journal on the Theory and
              Practice of Inverse Problems, Inverse Methods and Computerized
              Inversion of Data},
    VOLUME = {36},
      YEAR = {2020},
    NUMBER = {1},
     PAGES = {014001, 42},
      ISSN = {0266-5611,1361-6420},
   MRCLASS = {65K10 (65R10)},
  MRNUMBER = {4040984},
       DOI = {10.1088/1361-6420/ab2a29},
       URL = {https://doi.org/10.1088/1361-6420/ab2a29},
}

@article {LeykekhmanDmitriy2020Naos,
    AUTHOR = {Leykekhman, Dmitriy and Vexler, Boris and Walter, Daniel},
     TITLE = {Numerical analysis of sparse initial data identification for
              parabolic problems},
   JOURNAL = {ESAIM Math. Model. Numer. Anal.},
  FJOURNAL = {ESAIM. Mathematical Modelling and Numerical Analysis},
    VOLUME = {54},
      YEAR = {2020},
    NUMBER = {4},
     PAGES = {1139--1180},
      ISSN = {2822-7840,2804-7214},
   MRCLASS = {65M32 (35K20 65M15 65M60)},
  MRNUMBER = {4099209},
MRREVIEWER = {Jorge\ Mario\ Cruz-Duarte},
       DOI = {10.1051/m2an/2019083},
       URL = {https://doi.org/10.1051/m2an/2019083},
}

@article {BrediesKristian2009Agcg,
    AUTHOR = {Bredies, Kristian and Lorenz, Dirk A. and Maass, Peter},
     TITLE = {A generalized conditional gradient method and its connection to an iterative shrinkage method},
   JOURNAL = {Comput. Optim. Appl.},
  FJOURNAL = {Computational Optimization and Applications. An International
              Journal},
    VOLUME = {42},
      YEAR = {2009},
    NUMBER = {2},
     PAGES = {173--193},
      ISSN = {0926-6003,1573-2894},
   MRCLASS = {90C48 (15A29 49M15 90C52)},
  MRNUMBER = {2471395},
MRREVIEWER = {Jonas\ Koko},
       DOI = {10.1007/s10589-007-9083-3},
       URL = {https://doi.org/10.1007/s10589-007-9083-3},
}

@article {BrediesInverseroblems,
    AUTHOR = {Bredies, Kristian and Pikkarainen, Hanna Katriina},
     TITLE = {Inverse problems in spaces of measures},
   JOURNAL = {ESAIM Control Optim. Calc. Var.},
  FJOURNAL = {ESAIM. Control, Optimisation and Calculus of Variations},
    VOLUME = {19},
      YEAR = {2013},
    NUMBER = {1},
     PAGES = {190--218},
      ISSN = {1292-8119,1262-3377},
   MRCLASS = {65J20 (49N45)},
  MRNUMBER = {3023066},
       DOI = {10.1051/cocv/2011205},
       URL = {https://doi.org/10.1051/cocv/2011205},
}

@misc{hnatiuk2025lazifyingpointinsertionalgorithms,
      title={Lazifying point insertion algorithms in spaces of measures}, 
      author={Arsen Hnatiuk and Daniel Walter},
      year={2025},
      eprint={2508.03459},
      archivePrefix={arXiv},
      primaryClass={math.OC},
      url={https://arxiv.org/abs/2508.03459}, 
}

@phdthesis{dissertationWalter,
	author = {Walter, Daniel},
	title = {On sparse sensor placement for parameter identification problems with partial differential equations},
	year = {2019},
	school = {Technische Universität München},
	pages = {337},
	language = {en},
	note = {},
	url = {https://mediatum.ub.tum.de/1456274},
}

@misc{KK21,
 author = {Karl Kunisch and Daniel Walter},
 title = {On fast convergence rates for generalized conditional gradient methods with backtracking stepsize},
 year = {2021},
 howpublished = {Preprint, {arXiv}:2109.15217 [math.{OC}] (2021)},
 url = {https://arxiv.org/abs/2109.15217},
 arXiv = {arXiv:2109.15217}
}

@article{Mine81,
 author = {Mine, H. and Fukushima, M.},
 title = {A minimization method for the sum of a convex function and a continuously differentiable function},
 fjournal = {Journal of Optimization Theory and Applications},
 journal = {J. Optim. Theory Appl.},
 issn = {0022-3239},
 volume = {33},
 pages = {9--23},
 year = {1981},
 language = {English},
 doi = {10.1007/BF00935173},
 zbMATH = {3657451},
 Zbl = {0422.90070}
}

@article {ChizatLenaic2022Soom,
    AUTHOR = {Chizat, L\'ena\"ic},
     TITLE = {Sparse optimization on measures with over-parameterized
              gradient descent},
   JOURNAL = {Math. Program.},
  FJOURNAL = {Mathematical Programming},
    VOLUME = {194},
      YEAR = {2022},
    NUMBER = {1-2},
     PAGES = {487--532},
      ISSN = {0025-5610,1436-4646},
   MRCLASS = {49J27 (49M25 49M37 65K10 90C26 90C48)},
  MRNUMBER = {4445462},
MRREVIEWER = {P\'al\ Burai},
       DOI = {10.1007/s10107-021-01636-z},
       URL = {https://doi.org/10.1007/s10107-021-01636-z},
}

@InProceedings{Rotskoff19,
  title = 	 {Neuron birth-death dynamics accelerates gradient descent and converges asymptotically},
  author =       {Rotskoff, Grant and Jelassi, Samy and Bruna, Joan and Vanden-Eijnden, Eric},
  booktitle = 	 {Proceedings of the 36th International Conference on Machine Learning},
  pages = 	 {5508--5517},
  year = 	 {2019},
  editor = 	 {Chaudhuri, Kamalika and Salakhutdinov, Ruslan},
  volume = 	 {97},
  series = 	 {Proceedings of Machine Learning Research},
  month = 	 {09--15 Jun},
  publisher =    {PMLR},
  url = 	 {https://proceedings.mlr.press/v97/rotskoff19a.html}
}

@phdthesis{Pieperdissertation,
	author = {Pieper, Konstantin},
	title = {Finite element discretization and efficient numerical solution of elliptic and parabolic sparse control problems},
	year = {2015},
	school = {Technische Universität München},
	pages = {183},
	language = {en},
	note = {},
	url = {https://mediatum.ub.tum.de/1241413},
}

@article {Flinth,
    AUTHOR = {Flinth, Axel and de Gournay, Fr\'ed\'eric and Weiss, Pierre},
     TITLE = {On the linear convergence rates of exchange and continuous methods for total variation minimization},
   JOURNAL = {Math. Program.},
  FJOURNAL = {Mathematical Programming},
    VOLUME = {190},
      YEAR = {2021},
    NUMBER = {1-2},
     PAGES = {221--257},
      ISSN = {0025-5610,1436-4646},
   MRCLASS = {49M25 (49M29 65K05 90C34)},
  MRNUMBER = {4322642},
       DOI = {10.1007/s10107-020-01530-0},
       URL = {https://doi.org/10.1007/s10107-020-01530-0},
}

@article {Flinth25,
    AUTHOR = {Flinth, Axel and de Gournay, Fr\'ed\'eric and Weiss, Pierre},
     TITLE = {Grid is good. {A}daptive refinement algorithms for
              off-the-grid total variation minimization},
   JOURNAL = {Open J. Math. Optim.},
  FJOURNAL = {Open Journal of Mathematical Optimization (OJMO)},
    VOLUME = {6},
      YEAR = {2025},
     PAGES = {Art. No. 3, 27},
      ISSN = {2777-5860},
   MRCLASS = {49J27 (49K27 49N15 90C30 90C46 90C48)},
  MRNUMBER = {4880351},
}

@InProceedings{pmlr-v28-jaggi13,
  title = 	 {Revisiting {Frank-Wolfe}: Projection-Free Sparse Convex Optimization},
  author = 	 {Jaggi, Martin},
  booktitle = 	 {Proceedings of the 30th International Conference on Machine Learning},
  pages = 	 {427--435},
  year = 	 {2013},
  editor = 	 {Dasgupta, Sanjoy and McAllester, David},
  volume = 	 {28},

  series = 	 {Proceedings of Machine Learning Research},
  address = 	 {Atlanta, Georgia, USA},
  month = 	 {17--19 Jun},
  publisher =    {PMLR},
  url = 	 {https://proceedings.mlr.press/v28/jaggi13.html}
}

@article {Tuomo1,
    AUTHOR = {Valkonen, Tuomo},
     TITLE = {Proximal methods for point source localisation},
   JOURNAL = {J. Nonsmooth Anal. Optim.},
  FJOURNAL = {Journal of Nonsmooth Analysis and Optimization},
    VOLUME = {4},
      YEAR = {2023},
     PAGES = {Paper No. 10433, 36},
      ISSN = {2700-7448},
   MRCLASS = {49M29 (49N45 90C48)},
  MRNUMBER = {4649133},
MRREVIEWER = {Ern\"o\ Robert\ Csetnek},
}

@misc{Tuomo2,
      title={Point source localisation with unbalanced optimal transport}, 
      author={Tuomo Valkonen},
      year={2025},
      eprint={2502.12417},
      archivePrefix={arXiv},
      primaryClass={math.OC},
      url={https://arxiv.org/abs/2502.12417}, 
}

@article {yusparsity,
    AUTHOR = {Yu, Yaoliang and Zhang, Xinhua and Schuurmans, Dale},
     TITLE = {Generalized conditional gradient for sparse estimation},
   JOURNAL = {J. Mach. Learn. Res.},
  FJOURNAL = {Journal of Machine Learning Research (JMLR)},
    VOLUME = {18},
      YEAR = {2017},
     PAGES = {Paper No. 144, 46},
      ISSN = {1532-4435,1533-7928},
   MRCLASS = {62H12 (15A83 62J07 68T05)},
  MRNUMBER = {3763778},
}

@article {Eftekhari,
    AUTHOR = {Eftekhari, Armin and Thompson, Andrew},
     TITLE = {Sparse inverse problems over measures: equivalence of the
              conditional gradient and exchange methods},
   JOURNAL = {SIAM J. Optim.},
  FJOURNAL = {SIAM Journal on Optimization},
    VOLUME = {29},
      YEAR = {2019},
    NUMBER = {2},
     PAGES = {1329--1349},
      ISSN = {1052-6234,1095-7189},
   MRCLASS = {90C25 (49M29 90C34 90C48)},
  MRNUMBER = {3949712},
MRREVIEWER = {Xiang-Kai\ Sun},
       DOI = {10.1137/18M1183388},
       URL = {https://doi.org/10.1137/18M1183388},
}

@article {Schiebinger,
    AUTHOR = {Boyd, Nicholas and Schiebinger, Geoffrey and Recht, Benjamin},
     TITLE = {The alternating descent conditional gradient method for sparse
              inverse problems},
   JOURNAL = {SIAM J. Optim.},
  FJOURNAL = {SIAM Journal on Optimization},
    VOLUME = {27},
      YEAR = {2017},
    NUMBER = {2},
     PAGES = {616--639},
      ISSN = {1052-6234,1095-7189},
   MRCLASS = {90C25 (49M37 65K05 90C34 90C49 90C52 90C90)},
  MRNUMBER = {3634995},
       DOI = {10.1137/15M1035793},
       URL = {https://doi.org/10.1137/15M1035793},
}

@article {hettich,
    AUTHOR = {Hettich, R. and Kortanek, K. O.},
     TITLE = {Semi-infinite programming: theory, methods, and applications},
   JOURNAL = {SIAM Rev.},
  FJOURNAL = {SIAM Review. A Publication of the Society for Industrial and
              Applied Mathematics},
    VOLUME = {35},
      YEAR = {1993},
    NUMBER = {3},
     PAGES = {380--429},
      ISSN = {1095-7200},
   MRCLASS = {90C34 (90-02)},
  MRNUMBER = {1234637},
MRREVIEWER = {Hubertus\ Th.\ Jongen},
       DOI = {10.1137/1035089},
       URL = {https://doi.org/10.1137/1035089},
}

@misc{shao2025solvingnonlinearpdessparse,
      title={Solving Nonlinear PDEs with Sparse Radial Basis Function Networks}, 
      author={Zihan Shao and Konstantin Pieper and Xiaochuan Tian},
      year={2025},
      eprint={2505.07765},
      archivePrefix={arXiv},
      primaryClass={math.NA},
      url={https://arxiv.org/abs/2505.07765}, 
}

@article {SLi2011,
    AUTHOR = {Li, S.},
     TITLE = {Concise formulas for the area and volume of a hyperspherical
              cap},
   JOURNAL = {Asian J. Math. Stat.},
  FJOURNAL = {Asian Journal of Mathematics \& Statistics},
    VOLUME = {4},
      YEAR = {2011},
    NUMBER = {1},
     PAGES = {66--70},
      ISSN = {1994-5418,2077-2068},
   MRCLASS = {99-01},
  MRNUMBER = {2813331},
       DOI = {10.3923/ajms.2011.66.70},
       URL = {https://doi.org/10.3923/ajms.2011.66.70},
}

@book {SetValuedAnalysis,
    AUTHOR = {Aubin, Jean-Pierre and Frankowska, H\'el\`ene},
     TITLE = {Set-valued analysis},
    SERIES = {Systems \& Control: Foundations \& Applications},
    VOLUME = {2},
 PUBLISHER = {Birkh\"auser Boston, Inc., Boston, MA},
      YEAR = {1990},
     PAGES = {xx+461},
      ISBN = {0-8176-3478-9},
   MRCLASS = {49-02 (26-02 28-02 46-02 47H15 49J52 58C06 90C48)},
  MRNUMBER = {1048347},
MRREVIEWER = {Leszek\ Zaremba},
}

@article {supermix,
    AUTHOR = {De Castro, Y. and Gadat, S. and Marteau, C. and
              Maugis-Rabusseau, C.},
     TITLE = {Super{M}ix: sparse regularization for mixtures},
   JOURNAL = {Ann. Statist.},
  FJOURNAL = {The Annals of Statistics},
    VOLUME = {49},
      YEAR = {2021},
    NUMBER = {3},
     PAGES = {1779--1809},
      ISSN = {0090-5364,2168-8966},
   MRCLASS = {62G05 (49M29 62J07 90C25 90C48)},
  MRNUMBER = {4298881},
       DOI = {10.1214/20-aos2022},
       URL = {https://doi.org/10.1214/20-aos2022},
}

@misc{decastro2025fastpartoverparameterizedstochasticgradient,
      title={FastPart: Over-Parameterized Stochastic Gradient Descent for Sparse optimisation on Measures}, 
      author={Yohann De Castro and Sébastien Gadat and Clément Marteau},
      year={2025},
      eprint={2312.05993},
      archivePrefix={arXiv},
      primaryClass={math.OC},
      url={https://arxiv.org/abs/2312.05993}, 
}

@article {wachsmuth2024nogapsecondorderconditionsminimization,
    AUTHOR = {Wachsmuth, Gerd and Walter, Daniel},
     TITLE = {No-gap second-order conditions for minimization problems in
              spaces of measures},
   JOURNAL = {ESAIM Control Optim. Calc. Var.},
  FJOURNAL = {ESAIM. Control, Optimisation and Calculus of Variations},
    VOLUME = {32},
      YEAR = {2026},
     PAGES = {Paper No. 37, 40},
      ISSN = {1292-8119,1262-3377},
   MRCLASS = {49K27 (46E27 49J52 49J53)},
  MRNUMBER = {5063256},
       DOI = {10.1051/cocv/2026011},
       URL = {https://doi.org/10.1051/cocv/2026011},
}

@phdthesis{dissertationMilzarek,
	author = {Milzarek, Andre},
	title = {Numerical methods and second order theory for nonsmooth problems},
	year = {2016},
	school = {Technische Universität München},
	pages = {300},
	language = {en},
	note = {},
	url = {https://mediatum.ub.tum.de/1289514},
}

@article {Huynh,
    AUTHOR = {Huynh, Phuoc-Truong and Pieper, Konstantin and Walter, Daniel},
     TITLE = {Towards optimal sensor placement for inverse problems in
              spaces of measures},
   JOURNAL = {Inverse Problems},
  FJOURNAL = {Inverse Problems. An International Journal on the Theory and
              Practice of Inverse Problems, Inverse Methods and Computerized
              Inversion of Data},
    VOLUME = {40},
      YEAR = {2024},
    NUMBER = {5},
     PAGES = {Paper No. 055007, 43},
      ISSN = {0266-5611,1361-6420},
   MRCLASS = {65J22},
  MRNUMBER = {4723847},
       DOI = {10.1088/1361-6420/ad2cf8},
       URL = {https://doi.org/10.1088/1361-6420/ad2cf8},
}

@article {AdaGridValidation,
    AUTHOR = {Haasdonk, Bernard and Dihlmann, Markus and Ohlberger, Mario},
     TITLE = {A training set and multiple bases generation approach for
              parameterized model reduction based on adaptive grids in
              parameter space},
   JOURNAL = {Math. Comput. Model. Dyn. Syst.},
  FJOURNAL = {Mathematical and Computer Modelling of Dynamical Systems.
              Methods, Tools and Applications in Engineering and Related
              Sciences},
    VOLUME = {17},
      YEAR = {2011},
    NUMBER = {4},
     PAGES = {423--442},
      ISSN = {1387-3954,1744-5051},
   MRCLASS = {65M50},
  MRNUMBER = {2823471},
       DOI = {10.1080/13873954.2011.547674},
       URL = {https://doi.org/10.1080/13873954.2011.547674},
}

@misc{decastro2026fastspawnprunefspglobal,
      title={Fast Spawn\&Prune (FS\&P): Global convergence of stochastic conic particle gradient descent via birth/death process}, 
      author={Yohann De Castro and Sébastien Gadat and Clément Marteau},
      year={2026},
      eprint={2605.19784},
      archivePrefix={arXiv},
      primaryClass={math.OC},
      url={https://arxiv.org/abs/2605.19784}, 
}

@article {GridWithDrop,
    AUTHOR = {Hesthaven, Jan S. and Stamm, Benjamin and Zhang, Shun},
     TITLE = {Efficient greedy algorithms for high-dimensional parameter
              spaces with applications to empirical interpolation and
              reduced basis methods},
   JOURNAL = {ESAIM Math. Model. Numer. Anal.},
  FJOURNAL = {ESAIM. Mathematical Modelling and Numerical Analysis},
    VOLUME = {48},
      YEAR = {2014},
    NUMBER = {1},
     PAGES = {259--283},
      ISSN = {2822-7840,2804-7214},
   MRCLASS = {41A05 (41A46)},
  MRNUMBER = {3177844},
MRREVIEWER = {Hayk\ Aleksanyan},
       DOI = {10.1051/m2an/2013100},
       URL = {https://doi.org/10.1051/m2an/2013100},
}

@article {SubGridCholesky,
    AUTHOR = {Jiang, Jiahua and Chen, Yanlai and Narayan, Akil},
     TITLE = {Offline-enhanced reduced basis method through adaptive
              construction of the surrogate training set},
   JOURNAL = {J. Sci. Comput.},
  FJOURNAL = {Journal of Scientific Computing},
    VOLUME = {73},
      YEAR = {2017},
    NUMBER = {2-3},
     PAGES = {853--875},
      ISSN = {0885-7474,1573-7691},
   MRCLASS = {65N99},
  MRNUMBER = {3719611},
MRREVIEWER = {Carlos\ A.\ de Moura},
       DOI = {10.1007/s10915-017-0551-3},
       URL = {https://doi.org/10.1007/s10915-017-0551-3},
}

@article {PolytopeDivision,
    AUTHOR = {Nielen, Evie and Tse, Oliver and Veroy, Karen},
     TITLE = {Polytope division method: a scalable sampling method for
              problems with high-dimensional parameters},
   JOURNAL = {SIAM J. Sci. Comput.},
  FJOURNAL = {SIAM Journal on Scientific Computing},
    VOLUME = {47},
      YEAR = {2025},
    NUMBER = {6},
     PAGES = {B1424--B1449},
      ISSN = {1064-8275,1095-7197},
   MRCLASS = {65K05 (52B12 90C90)},
  MRNUMBER = {4983489},
       DOI = {10.1137/24M1704506},
       URL = {https://doi.org/10.1137/24M1704506},
}

@article {ConvergenceKolmogorovWidth,
    AUTHOR = {Binev, Peter and Cohen, Albert and Dahmen, Wolfgang and
              DeVore, Ronald and Petrova, Guergana and Wojtaszczyk,
              Przemyslaw},
     TITLE = {Convergence rates for greedy algorithms in reduced basis
              methods},
   JOURNAL = {SIAM J. Math. Anal.},
  FJOURNAL = {SIAM Journal on Mathematical Analysis},
    VOLUME = {43},
      YEAR = {2011},
    NUMBER = {3},
     PAGES = {1457--1472},
      ISSN = {0036-1410,1095-7154},
   MRCLASS = {41A65 (41A60 49M27 65K10)},
  MRNUMBER = {2821591},
MRREVIEWER = {Vladimir\ V.\ Galatenko},
       DOI = {10.1137/100795772},
       URL = {https://doi.org/10.1137/100795772},
}

@article {ConvergenceKolmogorovPoly,
    AUTHOR = {Cohen, Albert and Dahmen, Wolfgang and DeVore, Ronald and
              Nichols, James},
     TITLE = {Reduced basis greedy selection using random training sets},
   JOURNAL = {ESAIM Math. Model. Numer. Anal.},
  FJOURNAL = {ESAIM. Mathematical Modelling and Numerical Analysis},
    VOLUME = {54},
      YEAR = {2020},
    NUMBER = {5},
     PAGES = {1509--1524},
      ISSN = {2822-7840,2804-7214},
   MRCLASS = {62M45 (41A10 65C20 65D05 65Y20)},
  MRNUMBER = {4123669},
       DOI = {10.1051/m2an/2020004},
       URL = {https://doi.org/10.1051/m2an/2020004},
}

@misc{olivertse,
      title={Stochastic convergence of a class of greedy-type algorithms for Configuration Optimization Problems}, 
      author={Evie Nielen and Oliver Tse},
      year={2026},
      eprint={2601.05029},
      archivePrefix={arXiv},
      primaryClass={math.OC},
      url={https://arxiv.org/abs/2601.05029}, 
}

\end{document}